\documentclass[11pt,a4paper]{article}

\usepackage[T1]{fontenc}
\usepackage[utf8]{inputenc}
\usepackage[margin=30mm,top=28mm,bottom=29mm,headheight=14pt,headsep=8mm]{geometry}
\usepackage{amsmath,amsthm,mathtools}
\usepackage{amssymb,mathptmx,tgtermes}
\usepackage{microtype}
\usepackage{enumitem,fancyhdr,booktabs,array,needspace}
\usepackage{xcolor,tikz}
\usetikzlibrary{calc,positioning}
\usepackage[font=small,labelfont=sc,labelsep=period]{caption}
\definecolor{ink}{HTML}{172F3C}
\definecolor{teal}{HTML}{0B5D60}
\definecolor{copper}{HTML}{974B29}
\definecolor{linkink}{HTML}{114863}
\usepackage[unicode,bookmarksnumbered,bookmarksopen,bookmarksopenlevel=1,
  colorlinks=true,linkcolor=linkink,citecolor=linkink,urlcolor=linkink]{hyperref}
\usepackage{bookmark}
\newcommand{\paperauthor}{Shengyu Li and Xingran Xiang}
\author{\paperauthor}
\hypersetup{
  pdftitle={Global dihedral rigidity of compact convex polyhedra in hyperbolic three-space},
  pdfauthor={\paperauthor},pdfsubject={The hyperbolic Stoker conjecture},
  pdfkeywords={hyperbolic polyhedra, dihedral angles, global rigidity,
    polar metric, hyperbolic Stoker conjecture}}

\newtheorem*{maintheorem}{Main Theorem}
\newtheorem{theorem}{Theorem}[section]
\newtheorem{lemma}[theorem]{Lemma}
\newtheorem{proposition}[theorem]{Proposition}
\newtheorem{corollary}[theorem]{Corollary}
\theoremstyle{definition}
\newtheorem{definition}[theorem]{Definition}
\theoremstyle{remark}
\newtheorem{remark}[theorem]{Remark}
\numberwithin{equation}{section}
\newcommand{\RR}{\mathbb{R}}
\newcommand{\HH}{\mathbb{H}}
\newcommand{\dd}{\mathrm{d}}
\DeclareMathOperator{\tr}{tr}
\DeclareMathOperator{\Vol}{Vol}
\DeclareMathOperator{\Area}{Area}
\DeclareMathOperator{\CAT}{CAT}

\DeclareMathOperator{\rank}{rank}
\newcommand{\sect}[1]{Section~\ref{#1}}
\newcolumntype{L}[1]{>{\raggedright\arraybackslash}p{#1}}
\newcommand{\stage}[1]{\par\smallskip\noindent\textit{#1.}\enspace}
\newcommand{\doi}[1]{\href{https://doi.org/#1}{\nolinkurl{doi:#1}}}
\newcommand{\arx}[1]{\href{https://arxiv.org/abs/#1}{\nolinkurl{arXiv:#1}}}

\setlist{topsep=4pt,itemsep=2pt,parsep=0pt,leftmargin=2.25em}
\setlist[enumerate,1]{label=\textup{(\arabic*)},ref=\arabic*}
\setlist[itemize,1]{label=$\bullet$}
\allowdisplaybreaks[1]
\fancypagestyle{first}{\fancyhf{}\fancyfoot[C]{\small\thepage}}

\newcommand{\paperaddress}{School of Mathematics and Statistics, and Hunan Provincial
  University Key Laboratory for Big Data Analysis and Application,
  Hunan First Normal University, Changsha 410205, Hunan, P.~R.~China.}
\newcommand{\authoremail}[1]{\href{mailto:#1}{\nolinkurl{#1}}}
\newcommand{\paperdate}{December 12, 2026}

\begin{document}
\thispagestyle{first}
\pdfbookmark[0]{Global dihedral rigidity of compact convex polyhedra in hyperbolic three-space}{title}
\begin{center}
  {\LARGE\bfseries Global dihedral rigidity of compact convex polyhedra\\
   in hyperbolic three-space\par}
  \medskip
  {\large\paperauthor\par}
  \medskip
  {\small\itshape Preprint\quad\paperdate\par}
\end{center}

\begin{abstract}
Let $P$ and $Q$ be compact convex polyhedra with nonempty interior in
hyperbolic three-space. We prove that every isomorphism of their face
lattices that preserves the dihedral angles is induced by an isometry.
If uniqueness fails, we can choose two incongruent marked realizations
from an open family of counterexamples with triangular facets. We deform
the first realization towards an ideal polyhedron. Along the resulting
path of angles, an edge of the second realization may collapse while its
exterior angle remains positive. We continue the comparison piecewise
on quotient polyhedra. Each collapsed edge imposes a spherical distance
bound in the polar polygon of the merged vertex. A second variation
determines on which side of the critical hypersurface the vertex splits.
At finite times with positive limiting exterior angles, comparison with
the compact reference polyhedron excludes ideal vertices in
full-dimensional quotient limits. We treat a single flat diagonal
separately. Near the ideal endpoint, strict cut inequalities force
all vertices to separate. The marked realizations remain incongruent,
yet after normalization they have a common subsequential limit.
Local injectivity of the angle map there forces congruence at a
finite time, a contradiction.
\end{abstract}

\begingroup\small
\par
\endgroup

\section{Introduction}\label{sec:intro}

\subsection{The hyperbolic Stoker problem}

Stoker~\cite{Stoker} asked whether the combinatorics and dihedral angles
of a convex Euclidean polyhedron determine its face angles. In hyperbolic
space one can ask whether the same data determine the polyhedron up to
isometry~\cite[Question~1]{Schlenker}. We prove this form of the
hyperbolic Stoker conjecture with the correspondence of faces
prescribed.

We normalize the sectional curvature of $\HH^3$ to be $-1$ and write
$\theta_e(P)$ for the interior dihedral angle of $P$ at the edge $e$.

\begin{maintheorem}
Let $P,Q\subset\HH^3$ be compact convex polyhedra with nonempty interior,
and let $\varphi$ be an isomorphism from the face lattice of $P$ to that
of $Q$. Suppose that for every edge $e$ of $P$,
\[
                   \theta_e(P)=\theta_{\varphi(e)}(Q).
\]
Then there is an isometry $g$ of $\HH^3$ with $g(F)=\varphi(F)$ for
every vertex, edge and facet $F$ of~$P$.
\end{maintheorem}

We allow orientation-reversing isometries. The isometry inducing
$\varphi$ is unique, since the hyperboloid vectors of four affinely
independent Klein vertices form a basis of $\RR^{3,1}$. In particular,
every angle-preserving automorphism of the face lattice is induced by
a symmetry of the polyhedron. We address only the uniqueness of a
realization for prescribed data.

At each vertex the outward normals to the supporting planes form a
spherical polygon, its \emph{polar face}. The side lengths are the
exterior angles $\beta_e=\pi-\theta_e$ at the incident edges. Consider
a compact convex hyperbolic octahedron. The four side lengths of a
single polar quadrilateral generally leave a degree of freedom. The
Main Theorem implies that the twelve marked dihedral angles determine
both diagonals of each of the six quadrilaterals.

\subsection{From local to global rigidity}

Andreev's theorem gives uniqueness when all the interior dihedral
angles are nonobtuse~\cite{Andreev,RHD}. For any trivalent polyhedron
the polar faces are triangles. Their side lengths determine the glued
polar metric, so uniqueness follows from the polar metric theorem of
Hodgson and Rivin~\cite{RH}. The octahedron illustrates the difficulty
at vertices of higher valence, even when all facets are triangles.

Mazzeo and Montcouquiol~\cite[Theorem~1]{MM} proved infinitesimal
rigidity with respect to the dihedral angles. For a fixed combinatorial
type, Montcouquiol~\cite[Theorem~2]{Mont} proved that the angles are
local coordinates. Thus any two distinct marked realizations of the
same angles would be isolated points of one fiber. A natural strategy
is to continue both local inverses towards angle data for which
uniqueness is known. Even the choice of a path requires care.
D\'iaz~\cite{Diaz} showed that the set of realizable angles for a
fixed combinatorial type need not be convex.

We choose the path by moving the vertices of one realization.
If uniqueness fails, Corollary~\ref{cor:open} gives an open family
of counterexamples with triangular facets. We choose a pair from
this family and deform the first realization, the \emph{reference
polyhedron} $P(u)$, towards an ideal polyhedron. The second realization
initially follows the same path of angles by local inversion. This
lift may stop at a finite time. An edge may shrink to a point while
its exterior angle stays positive and all the vertices of $P(u)$
remain distinct. How can we continue the comparison once the two
endpoints have merged?

\subsection{Collapsing edges and spherical distance bounds}

Consider first two vertices that coalesce at a finite point $x$.
The limiting normals of the two triangles incident to their common
edge mark two points on the boundary of the polar face at $x$. Write
$\delta$ for the spherical distance between these points and $\beta$
for the prescribed exterior angle of the collapsing edge. At the
collision $\beta=\delta$. Suppose that the short arc between the
points meets the sides of the polygon transversely at both ends
and gives the single-arc model of \sect{sec:opening}. Fix the other
segment angles on the chosen branch of the merged polyhedron. Close
to equality the two possibilities are
\[
 \begin{array}{ll}
 \beta>\delta & \text{the merged vertex satisfies the strict distance bound},\\
 \beta<\delta & \text{the vertex splits into two distinct vertices}.
 \end{array}
\]
The first assertion follows from the definition of the bound.
The second requires the sign of a derivative. If $s$ is the signed
scale of the new edge, oriented so that $s>0$ gives a convex split,
then $s(\delta)=0$ and $s'(\delta)<0$.

When several labels coalesce, we put them in one block and replace
the block by a vertex of a quotient polyhedron. Each internal edge
of the block imposes a distance bound in the polar face at that
vertex. We retain the partition and the marked quotient as long as
all the bounds can be made strict simultaneously. At a critical
configuration a nonnegative equilibrium stress selects the constraints
responsible for the loss of strict feasibility. In codimension one
its positive support either subdivides the polar face or follows one
of its sides. The first case leads to a split. In the second, some
labels pass to a neighboring block.

Two different local questions arise. Given a critical network, which
change of partition allows the comparison to continue?
Proposition~\ref{prop:network} gives the alternatives, and
Theorem~\ref{thm:opening} determines the side on which the split is
convex. Conversely, when vertices of an actual quotient coalesce,
why must the incoming realizations belong to the branch just
constructed? Proposition~\ref{prop:collapse} proves this outside a set
of codimension at least two in the space of the original angles,
without assuming comparable rates of collapse.

\subsection{The main geometric ideas}

Montcouquiol and Wei{\ss}~\cite[Section~4.4]{MW} describe splittings
using the old angles and the lengths of the new edges. In our problem
only angles are prescribed. The equilibrium stress determines the
limiting ratios of the new lengths. With the other angles fixed,
increasing the bounds on all the internal arcs decreases the signed
scale near the critical configuration. The sign of this derivative
comes from a second variation summed over the entire polyhedron.
Theorem~\ref{thm:opening} also shows that on the convex side no
placement of the interior nodes with the leaves fixed can satisfy
all the bounds, even weakly.

There is also a compactness problem. We choose the motion of $P(u)$
so that its angle velocity pairs nonnegatively with every pseudometric
on the labels. The Schl\"afli formula~\eqref{eq:schlafli} then gives
strict increase of the volume of each quotient on an interval with
fixed partition and triangulation. This prevents loss of dimension.
Belletti's criterion~\cite[Theorem~2.5]{Belletti} reduces rigidity to
equality of volumes for all pairs with the same angles. Here we use
a volume bound on each branch separately.

A full-dimensional limit can still have ideal vertices. Suppose that
the prescribed exterior angles tend to positive limits realized by
a compact reference polyhedron on the original triangulation. If the
internal bounds remain weakly feasible, Theorem~\ref{thm:noescape}
excludes ideal vertices in any full-dimensional limit of the
quotients. An escaping group would give a cycle of length $2\pi$ on
the reference polar surface. We compare distances on this surface
with distances on an equator obtained from the degenerating quotients.
The resulting boundary inequalities are incompatible. A single zero
angle requires a separate argument in Proposition~\ref{prop:flip}.

\subsection{Outline of the proof}

After the reduction to triangular facets in \sect{sec:prelim},
we construct the reference deformation in \sect{sec:radial} and
define the states of the comparison in \sect{sec:states}.
Section~\ref{sec:guide} explains how the local results of
Sections~\ref{sec:hessian}--\ref{sec:flip} fit together.
Theorem~\ref{thm:continuation} gives a single choice of initial data
for which the comparison continues piecewise with only finitely many
exceptional times.

The point of this construction is to recover two \emph{distinct}
ordinary realizations near the ideal endpoint. Each time a split
restores the singleton partition, two labels have just separated.
Their distance tends to zero at the split, while the same labels
remain a positive distance apart on $P(u)$. Local uniqueness keeps
the realizations distinct on the ensuing interval.

On the last interval, strict cut inequalities at the ideal endpoint
force every block to be a singleton. In \sect{sec:endpoint} we show
that, after normalization and passage to a subsequence, both marked
configurations converge to the same ideal polyhedron. Local
injectivity of the angle map near this limit forces congruence for
all sufficiently large indices. Each index corresponds to a finite
time, contradicting the separation just described.

\section{Markings, polar metrics and angle coordinates}\label{sec:prelim}

We use the same local coordinates twice. Opening flat diagonals turns
a hypothetical counterexample into an open family with triangular
facets (Corollary~\ref{cor:open}). Later, when a reference edge
flattens, these coordinates allow us to change the diagonal of a
quadrilateral (\sect{sec:flip}). We begin with the conventions for
the two spherical metrics that enter these arguments.

\subsection{The two spheres and their metrics}

Facets are maximal two-dimensional faces. We reserve the term
\emph{genuine} for a vertex, edge or facet of the convex hull itself.
In a subdivision, for instance, a flat diagonal is an edge of the
triangulation but not a genuine edge of the hull.
Equip $\RR^{3,1}$ with the Lorentzian inner product
$\langle X,Y\rangle=-X_0Y_0+\sum_{\alpha=1}^3 X_\alpha Y_\alpha$.
We write $\HH^3=\{X:\langle X,X\rangle=-1,\ X_0>0\}$.
A point $p$ of the Klein ball corresponds to
$X=(1,p)/\sqrt{1-|p|^2}$. The sphere $|p|=1$ is the sphere at infinity.
A convex hull in the closed ball is full-dimensional if it has nonempty
interior in the open ball. We call a full-dimensional compact convex
polyhedron with all its vertices in the open ball an \emph{ordinary
polyhedron}. The outward unit normal $N_f$ to a facet $f$ is spacelike,
and the inner half-space is given by $\langle X,N_f\rangle\le 0$.
We use the exterior dihedral angles
\[
 \beta_e=\pi-\theta_e,\qquad
 \cos\beta_e=\langle N_f,N_g\rangle\qquad(e=f\cap g).
\]
The vertex set $V$ is labeled, and $n=|V|$. The original graph $G$ is
the edge graph with its embedding in the boundary sphere. We sometimes
triangulate the facets, assigning exterior angle zero to the added flat
diagonals. We also set the angles of all nonedges equal to zero.
For disjoint sets of labels $A,B$, put
\[
 b(A,B)=\sum_{i\in A,\,j\in B}\beta_{ij},\qquad
 b(A)=b(A,V\setminus A),\qquad b_i=b(\{i\}).
\]
We consider only cuts defined by nonempty proper subsets of $V$. A cut is
a \emph{nonsingleton cut} if each side contains at least two labels.

At a vertex $X$, the outward unit normals to supporting planes form a
convex spherical polygon $K_X$ in the unit sphere of $X^\perp$. This
polygon lies in an open hemisphere, since a tangent vector pointing
toward an interior point has strictly negative inner product with each
of these normals. We call $K_X$ the \emph{polar face} at $X$. Its side
lengths are the exterior angles at the incident edges, and its interior
angles are supplementary to the corresponding face angles.
Gluing the polar faces isometrically along equally labeled sides gives
a topological sphere $\Sigma_P$ with its intrinsic length metric, the
\emph{polar surface}. Its graph is the dual graph $G^*$. The total
angle at the polar vertex corresponding to a facet $f$ is
$2\pi+\Area(f)$ by the angle sum formula for hyperbolic polygons.

The polar metric theorem of Hodgson and Rivin~\cite{RH} implies that
$\Sigma_P$ is globally $\CAT(1)$, as stated in~\cite[Theorem~9.9]{BLP}.
In particular, a local geodesic of length less than $\pi$ is the
unique shortest arc between its endpoints, and triangles of perimeter
less than $2\pi$ satisfy comparison with the unit sphere. A short
geodesic chord of a single polar face is thus minimizing on the
polar surface as well.

At a finite vertex $i$ we have $b_i<2\pi$. Indeed, a uniformly random
great circle on the unit sphere meets an arc of length $\ell<\pi$ with
probability $\ell/\pi$. A generic great circle meets the boundary of a
convex polar face at most twice, and a set of great circles of positive
measure misses the face altogether. At an ideal vertex $i$ of a
full-dimensional convex hull, $b_i=2\pi$, since the exterior dihedral
angles are the exterior turning angles of a Euclidean horospherical
section at $i$.

To relate the polar surface to the Euclidean model, choose an interior
point as the Klein origin. The Euclidean polar body $P^\circ$ has a
vertex $y_f$ for each supporting plane $y_f\cdot p=1$ of a facet.
The map from the corresponding face of $P^\circ$ to $K_X$ sends
$y_f$ to the positive unit normalization of $(1,y_f)$ and extends
by the same formula to the entire face. It takes line
segments to short great-circle arcs. We distinguish Euclidean lengths
in the first face from spherical lengths in the second.

\subsection{Flat diagonals and local inversion of the angle map}

Belletti~\cite[Definition~2.7 and Theorem~2.13]{Belletti} gives local
angle coordinates for a weak $1$-skeleton in which one prescribed edge
may lie in a facet. Here several facets may be triangulated at once.
We allow their diagonals to fold in either direction and use signed
angles on an open set of vertex positions. Requiring convex folds then
selects an orthant. Its interior gives the perturbation needed below,
and a common wall of two such coordinate systems describes a change
of diagonal.

\begin{lemma}\label{lem:local}
Triangulate every facet of an ordinary polyhedron without adding vertices,
and let $G$ be the resulting triangulation of the sphere. Let the labeled
Klein points vary independently, modulo isometries. With the sign chosen
so that a convex fold is positive, the $m=3n-6$ exterior angles of $G$
are local real-analytic coordinates near the given configuration.
Nonnegative fold angles in this neighborhood give convex polyhedra.
The diagonals with zero angle are precisely those across which the
triangles merge into facets.
\end{lemma}

\begin{proof}
The oriented unit normals to the triangles depend analytically on the
vertex positions. In the orthogonal complement of the span of the two
hyperboloid vectors at the endpoints of an edge, let $\nu$ be the unit
vector orthogonal to $N_f$ pointing out of the triangle $f$ across the
edge. In this positive definite two-plane we have
\[
 N_g=\cos\beta\,N_f+\sin\beta\,\nu .
\]
The two coefficients determine a local analytic branch of the angle.
At a flat diagonal it vanishes, and differentiation there gives
$\dot N_g-\dot N_f=\dot\beta\,\nu$.
Thus if all angle derivatives vanish, the derivatives of the normals
to all triangles in any one original facet coincide.

To apply infinitesimal rigidity for the original face lattice, we show
that the first-order coplanarity conditions are integrable. Take the
vertices $p_v$ and the vectors $y_f$ of the original facets as variables.
Their incidence equations are
\begin{equation}\label{eq:incidence}
                  y_f\cdot p_v=1\qquad (v\in f).
\end{equation}
Suppose that the differentials of these equations satisfy a nontrivial
linear relation. Consider the bipartite incidence graph supported on the
nonzero coefficients. At each node the corresponding linear combination
of the neighboring vectors vanishes. The plane of a facet misses the
origin and no three vertices of the facet are collinear. Hence any set
of at most three neighboring vertex vectors is linearly independent.
For nodes of the other type the same argument applies to the Euclidean
polar body. The nonempty support graph would have minimum degree at least
four, contrary to the edge bound for simple planar bipartite graphs.

It follows that~\eqref{eq:incidence} cuts out a smooth manifold.
The strict supporting inequalities for nonincident pairs and the convex
cyclic order in each facet persist locally, so nearby points of this
manifold give convex polyhedra of the same type. The common normal
derivatives above give a first-order solution of the incidence equations,
which is therefore tangent to an actual curve of that type. By the
infinitesimal rigidity theorem of Mazzeo and Montcouquiol
\cite[Theorem~1]{MM}, the motion is induced by an infinitesimal ambient
isometry. Four affinely independent labels show that the isometry orbit
has dimension six. The quotient of the free position space has dimension
$3n-6$, the number of edges of the triangulation. The inverse function
theorem gives the asserted angle coordinates.

Finally, project the nearby triangles of each original facet back onto
its original plane. They still form the same planar triangulation of a
convex polygon. Measure Euclidean height in the outward normal direction.
A nonnegative fold makes the slope along a generic line nonincreasing as
the line crosses the diagonal. The piecewise affine height function is
therefore concave, and the plane of each triangle supports all the
vertices of the original facet. All other vertices remain strictly on
the inner side by continuity. Thus every triangle is supporting, with
adjacent triangles coplanar at a zero fold and distinct facet planes
at a positive fold.
\end{proof}

\Needspace{7\baselineskip}
We now open corresponding diagonals in the two realizations.

\begin{corollary}\label{cor:open}
If the Main Theorem fails, there are a triangulation $G$ of the sphere
and a nonempty open set $\Omega$ of labeled vertex configurations
with the following property. Each configuration in $\Omega$ realizes
an ordinary polyhedron with graph $G$ and admits a second realization
with the same graph and angles, incongruent to the first as a marked
polyhedron.
\end{corollary}
\begin{proof}
Choose the same triangulation on the two noncongruent realizations and
give the new diagonals sufficiently small positive angles simultaneously.
Lemma~\ref{lem:local} gives two branches over a common angle neighborhood.
Two labeled configurations fail to be congruent precisely when at least
one pair of labels has different distances in the two configurations.
Indeed, the distances determine the Gram matrix of the hyperboloid
vectors, which span $\RR^{3,1}$ by full dimensionality. A difference in
distances persists under small perturbations. Pulling the common angle
neighborhood back to the free position space along the first branch
gives the required open set.
\end{proof}

\subsection{Finiteness at fixed angles and dimension conventions}\label{sec:dimension}
For a fixed face lattice and prescribed exterior angles there are at most
finitely many ordinary realizations up to isometry. To see this, use the
hyperbolic cosines of all pairwise distances as invariants of the
isometry class. The incidence, convexity and angle conditions are
semialgebraic in the Klein positions and unit normals. By the projection
theorem the set of possible invariants is semialgebraic. Near any
full-dimensional configuration, choose four independent hyperboloid
vectors as a basis, recover a frame continuously from their Gram matrix,
and recover the other vectors from their inner products with this
frame. Lemma~\ref{lem:local} then implies that the image is discrete
and hence finite. At this stage there may be several isolated realizations.

We use circle coordinates $(\cos\beta_e,\sin\beta_e)$ for dimension
arguments. On each local branch they are smoothly equivalent to the
angles. Products of rotation matrices represent sums of angles.
For a fixed finite sum, the successive partial sums cross any chosen
cut of the circle only a bounded number of times. Recording the
crossings by interval conditions distinguishes the finitely many
possible winding numbers. This also treats the signed sums with
integer coefficients used below.

We record two consequences of the dimension theorem for semialgebraic
maps~\cite[Chapter~2]{BCR}. Suppose that $A$ is a semialgebraic set
of $m$-tuples of angles. For a fixed set $I$ of coordinates, let
$\pi_I$ forget the coordinates in $I$. Then
\begin{equation}\label{eq:forget}
 \text{if }\pi_I|_A\text{ has finite fibers,}\qquad
 \dim A=\dim\pi_I(A)\le m-|I|.
\end{equation}
In this application $A$ is often the projection of a set of geometric
configurations onto the angle variables. Only the number of completions
of an angle vector in $A$ needs to be finite. One may first separate
finitely many combinatorial cases and choose $I$ differently in each.

Second, summing angles over pairwise disjoint nonempty groups gives a
map of full row rank. A set of codimension at least $c$ in the space
of sums pulls back to a set of codimension at least $c$ in the full
angle space. This remains true on a coordinate hyperplane after
deleting the fixed coordinate from every group and discarding any
resulting empty group.

\section{A radial deformation preserving all vertices}\label{sec:radial}

The reference deformation must preserve all vertices and depend
locally invertibly on the initial positions. It must also control
the volume along the second branch. We do not know in advance which
labels will merge on that branch. The angle velocity must therefore
work for every quotient at once. The distances between the images
of the original labels in any quotient form a pseudometric, so it
suffices for the volume estimate to test the velocity against all
such pseudometrics.

Let $E_{ij}$ be the coordinate vector indexed by the unordered pair
of labels $ij$. For three distinct labels put
\[
 c_{i;jk}=E_{ij}+E_{ik}-E_{jk}.
\]
This vector pairs with a pseudometric $d$ by a triangle inequality,
\[
  \langle d,c_{i;jk}\rangle=d_{ij}+d_{ik}-d_{jk}\geq0 .
\]
For the pseudometric of a cut the pairing is two if the cut separates
$i$ from both $j$ and $k$, and zero otherwise. We decompose the angle
velocity into a positive combination of these vectors. Individual
angles may decrease. A single nondegenerate quotient triangle will
supply the strict inequality in Lemma~\ref{lem:inball}.

\begin{proposition}\label{prop:radial}
Let an ordinary polyhedron with triangular facets and an interior point
$o$ be given. One can choose a family of deformations, parametrized by
$1\le u<\infty$, uniformly in a neighborhood of the initial configuration,
with the following properties.
\begin{enumerate}
 \item At every finite time the labels remain distinct finite vertices
 of the convex hull, and $o$ remains in its interior. The positions are
 $C^1$ and piecewise semialgebraic in the initial data and the parameter.
 For fixed $u$ the differential with respect to the initial data is invertible.
 \item On every open interval on which the graph of genuine edges is a
 fixed triangulation, the exterior angle velocity is a linear combination
 of the three vectors $c_{i;jk}$ for each facet, with all coefficients
 strictly positive. The angle vector indexed by all pairs of labels, with
 zeros at nonedges, is continuous across changes of triangulation.
 \item As $u\to\infty$, the vertices converge to distinct ideal points
 whose convex hull is full-dimensional. Within the open set of initial
 data one may further require that no four limiting points be coplanar.
\end{enumerate}
\end{proposition}

\begin{proof}
Move $o$ to the center of the ball and write $R_i=d(o,X_i)$.
Use $\tau=\log u$ as time and let a dot denote differentiation with
respect to $\tau$. For a sufficiently large positive integer $K_0$, set
\begin{equation}\label{eq:slow}
 \dot X_i=\mu_i(\cosh R_i\,X_i-o),\qquad
 \mu_i=\min(1,K_0 e^{-R_i}).
\end{equation}
This vector field preserves the radial directions and gives
$\dot R_i=\mu_i\sinh R_i$. Write $r_i=\tanh(R_i(0)/2)$ for the initial
Poincar\'e radius, take $K_0>\max_i e^{R_i(0)}$, and put
$u_i=(K_0-1)/((K_0+1)r_i)$.
For $u\le u_i$ the Poincar\'e radius is $u r_i$.
For $u\ge u_i$ the variable $Y_i=e^{2R_i}$ satisfies
$\dot Y_i=K_0(Y_i-1)$, so
\[
             Y_i=1+(K_0^2-1)(u/u_i)^{K_0}.
\]
The Klein radius is $\tanh R_i$. The values and first derivatives
agree at the threshold, and the derivative of the radius with respect
to its initial value is strictly positive. Since the directions are
fixed, the radial map is a local $C^1$ diffeomorphism. The integrality
of $K_0$ makes the positions piecewise semialgebraic in $u$. The directions
are distinct and positively span $\RR^3$, so $o$ stays in the interior.

\stage{Preservation of vertices}
First consider a comparison path with Poincar\'e radii $\min(u r_i,1)$.
The Klein velocity is $\dot p=w(p)p$, where
$w(p)=\sqrt{1-|p|^2}$, including the zero velocity on the sphere.
At the first time at which a label ceases to be an extreme point,
its position $p$ must lie in the open ball and be a nontrivial convex
combination $p=\sum_j a_j p_j$ of the other positions.
Going back by time $\epsilon$ multiplies the respective positions
by $s=1-\epsilon w(p)+o(\epsilon)$ and
$s_j=1-\epsilon w(p_j)+o(\epsilon)$. Strict concavity of $w$ gives
\[
 \sum_j a_j\frac{s}{s_j}
 =1-\epsilon\Big(w(p)-\sum_j a_j w(p_j)\Big)+o(\epsilon)<1 .
\]
Assigning the remaining weight to the interior point $o$ shows that
$p$ had already ceased to be extreme, a contradiction.

Compactify the parameter by taking $1/u\in[0,1]$. Along the comparison
path, the distance of each point from the convex hull of the others,
the area of each triangle on three labels and each pairwise distance
have positive lower bounds in Euclidean coordinates. The midpoints
of chords joining distinct labels likewise stay a positive distance
from the sphere at infinity. The actual path differs from the
comparison path in Klein coordinates by at most $2/(K_0^2+1)$, since the
slowdown begins at Klein radius $(K_0^2-1)/(K_0^2+1)$. For all sufficiently large $K_0$, we can therefore choose
positive lower bounds independent of $K_0$ throughout a small closed
neighborhood of the initial configuration. Taking the convex hull at each time, we obtain only
finitely many intervals of constant combinatorial type by
semialgebraicity. The limiting hull of the ideal endpoints of the rays
is full-dimensional. Perturbing the directions avoids the finitely many
coplanarity conditions on quadruples of endpoints.

\stage{Decomposition of the angle velocity}
On an open interval with fixed triangulation, take a facet $f=ABC$.
Use $A,B,C$ also for its angles and $a,b,c$ for the opposite side
lengths. Put $t_f=-\langle N_f,o\rangle>0$ and $W=\dot N_f/t_f$.
The incidence equations and~\eqref{eq:slow} give
$\langle W,X_i\rangle=-\mu_i$ at its vertices.
Let $\eta_c$ be the outward unit conormal to the side $c$ in $f$, and
let $g_c=-\langle W,\eta_c\rangle$. The derivative of the exterior
angle at a common edge is the sum of the two contributions $t_fg_c$
from its adjacent facets. Indeed, differentiate
$\cos\beta=\langle N_f,N_g\rangle$ and use
$\eta_c=(N_g-\cos\beta\,N_f)/\sin\beta$.

Choose coordinates in the Lorentzian three-space of the facet so that
\[
 X_A=(C_0,S_0,0),\quad X_B=(C_0,-S_0,0),\quad X_C=(x,y,z),
 \qquad z>0,
\]
where $C_0=\cosh(c/2)$ and $S_0=\sinh(c/2)$. Then
\[
 x=\frac{\cosh a+\cosh b}{2C_0},\qquad y=\frac{\cosh a-\cosh b}{2S_0},
 \qquad W_0=\frac{\mu_A+\mu_B}{2C_0},\quad W_1=\frac{\mu_B-\mu_A}{2S_0}.
\]
Using $g_c=(xW_0-yW_1-\mu_C)/z$ and the hyperbolic cosine law, we
obtain, with $\Delta=z\sinh c$,
\[
 \Delta g_c=\mu_A\sinh a\cos B+\mu_B\sinh b\cos A-\mu_C\sinh c.
\]
Here $\Delta$ is the absolute determinant of the three hyperboloid
vectors and hence is unchanged by cyclic relabeling. Thus
\begin{equation}\label{eq:sumg}
\begin{aligned}
 \Delta(g_b+g_c)
 &=\mu_A\sinh a(\cos B+\cos C)\\
 &\quad -(1-\cos A)(\mu_B\sinh b+\mu_C\sinh c).
\end{aligned}
\end{equation}
Since $\mu_B,\mu_C\le1$, the sine law shows that a sufficient condition
for the right-hand side to be positive is
\[
 \mu_A> k_A=\tan\frac A2\tan\frac{B+C}{2}.
\]
The angle sum is less than $\pi$, so $k_A<1$. We need a uniform estimate
after the slowdown. The Klein metric dominates the Euclidean metric in
every direction. The lower bound for the Euclidean areas therefore gives
a common lower bound $\eta>0$ for the hyperbolic areas. From
$A+B+C\le\pi-\eta$ we obtain
\[
 k_A\le \frac{\cot(\eta/2)}{1-\cos\eta}\sin A.
\]
Here we used $\tan(A/2)=\sin A/(1+\cos A)$ and
$1+\cos A\ge 1-\cos\eta$. Let $D_{ij}$ and $D_{ABC}$ be the square
roots of the absolute Lorentzian Gram determinants of the indicated
pairs and triples of vectors $\bar X_i=(1,p_i)$. Rescaling
$\bar X_i$ to $X_i=\cosh R_i\,\bar X_i$ and using
$\Delta=\sinh b\,\sinh c\,\sin A$ gives
\[
 \sin A=\frac{D_{ABC}}{D_{AB}D_{AC}}\operatorname{sech}R_A
       \le C_1 e^{-R_A}.
\]
The denominator is uniformly bounded away from zero on the compact
set above. Indeed, the two homogeneous vectors of each pair are
independent and their span contains a timelike vector throughout.
The numerator is bounded. Choose $K_0$ larger than
$C_1\cot(\eta/2)/(1-\cos\eta)$, retaining all the preceding lower
bounds. Then $\mu_A>k_A$ even after the slowdown. Applying
\eqref{eq:sumg} cyclically gives positivity of all three pairwise sums.

Give $c_{A;BC}$ the coefficient $t_f(g_b+g_c)/2$ and use the cyclic
expressions for the other two coefficients. Summation over the incident
facets recovers the angle velocity at each edge. A nontrivial cut
separates the endpoints of some edge, and hence separates one vertex
of an incident triangle from both others. Its angle sum therefore
increases strictly on this interval.

\stage{Changes of triangulation}
Any three labels remain distinct and noncollinear. At a change of
combinatorics, the triangles on either side therefore have nondegenerate
supporting limits. The two triangles adjacent to a persisting genuine
edge lie in its two limiting facets. A disappearing or newly appearing
diagonal has coplanar adjacent triangles at the transition. Thus the
angles of persisting edges vary continuously, and all other changes
occur at angle zero.
\end{proof}

\section{Vertex partitions and continuation states}\label{sec:states}

Fix a labeled simple triangulation $G$ of the sphere and assign
$\beta_e\in(0,\pi)$ to each edge. Along the reference deformation
$\beta_e$ is an exterior dihedral angle. On the second branch the
endpoints of $e$ may coincide. If they are distinct, $\beta_e$
contributes to a quotient angle. If they coincide, $\beta_e$ bounds
a distance in a polar face. We describe how to retain both kinds
of information when several labels occupy a single vertex.

\subsection{The quotient graph and the internal networks}

\begin{figure}[htbp]
 \centering
 \begin{tikzpicture}[x=1cm,y=1cm,>=stealth,
  skel/.style={draw=ink,line width=.78pt,line join=round},
  chord/.style={draw=teal,line width=1pt},
  anchorpt/.style={circle,fill=copper,inner sep=1.65pt},
  labeltxt/.style={font=\small,text=ink}]
 \foreach \s/\k in {0/0,7/1}{
  \begin{scope}[xshift=\s cm]
  \coordinate (top) at (0,1.37); \coordinate (left) at (-1.2,-.685);
  \coordinate (right) at (1.2,-.685);
  \ifnum\k=0
   \fill[teal!14] (0,0)--(top)--(-.8,1.37)--(-1.6,0)--(left)--cycle;
   \fill[ink!7] (0,0)--(right)--(.8,-1.37)--(-.8,-1.37)--(left)--cycle;
   \fill[copper!12] (0,0)--(top)--(.8,1.37)--(1.6,0)--(right)--cycle;
   \draw[chord] (left)--(0,0)--(top) (right)--(0,0);
   \fill[teal] (0,0) circle(1.35pt);
   \node[labeltxt] at (-.77,.44) {$A_1$};
   \node[labeltxt] at (.77,.44) {$A_2$};
   \node[labeltxt] at (0,-.85) {$A_3$};
  \else
   \fill[teal!6] (1.6,0)--(.8,1.37)--(-.8,1.37)--(-1.6,0)--(-.8,-1.37)--(.8,-1.37)--cycle;
   \draw[chord,dashed] (left)--(.23,-.12)--(top) (.23,-.12)--(right);
   \fill[teal] (.23,-.12) circle(1.55pt) node[above right,text=ink] {$q$};
   \node[labeltxt] at (-.67,.48) {$K_A$};
  \fi
  \draw[skel] (1.6,0)--(.8,1.37)--(-.8,1.37)--(-1.6,0)--(-.8,-1.37)--(.8,-1.37)--cycle;
  \node[anchorpt,label={above:$p_{12}$}] at (top) {};
  \node[anchorpt,label={left:$p_{31}$}] at (left) {};
  \node[anchorpt,label={right:$p_{23}$}] at (right) {};
  \end{scope}
 }
 \draw[->,line width=.8pt,ink] (2.02,.04)--(4.98,.04) node[midway,above=3pt,font=\small] {Merge labels};
 \node[text=ink,font=\small] at (3.5,-.35) {$A=A_1\cup A_2\cup A_3$};
\end{tikzpicture}
 \caption{A block with three original labels on the dual sphere. On the
 left the three cells retain their original adjacencies. On the right only
 the boundary subdivision of the polar face is fixed. The free node $q$
 can move while the three anchors stay fixed. The spherical polygons are
 shown in central projection, so Euclidean segment lengths in the drawing
 do not represent exterior angles.}
 \label{fig:network}
\end{figure}
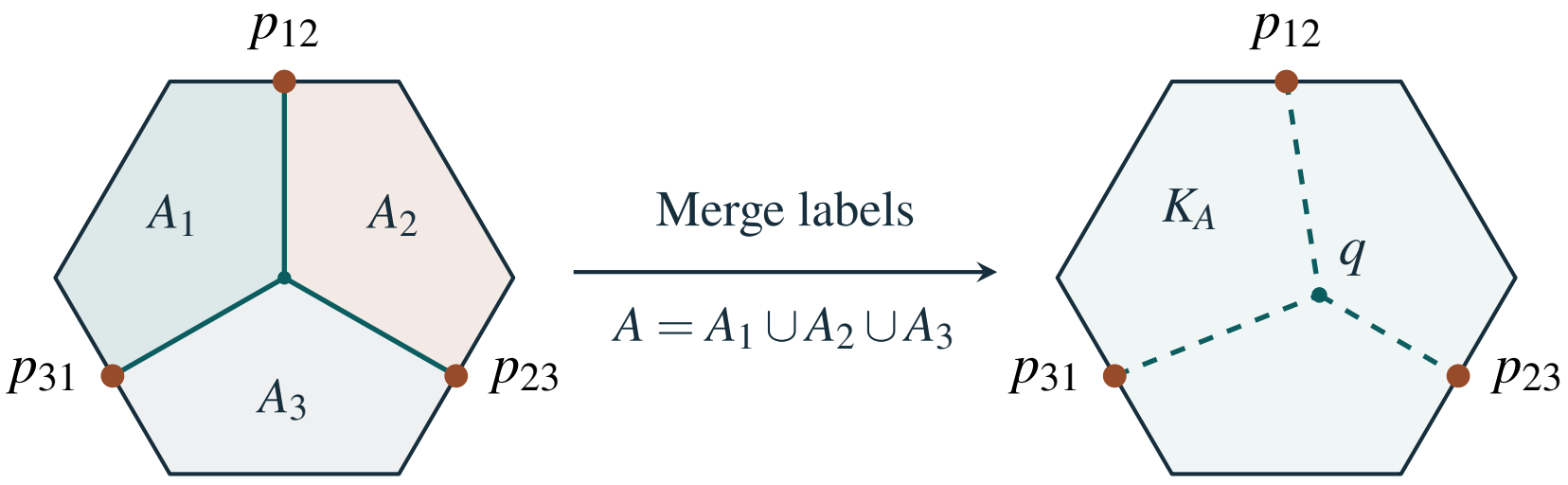

In the dual cell decomposition $G^*$ of the sphere, the two-cells
correspond to the original vertices and the trivalent nodes to the
original triangles (Figure~\ref{fig:network}). We use the same label
for an edge of the original graph and its dual edge. We call the parts
of a partition of the label set \emph{blocks}, and write $[i]$ for
the block containing $i$.

\begin{definition}\label{def:valid}
A partition $\mathcal P$ of the labels is \emph{admissible} if it
satisfies the following conditions.
\begin{enumerate}
 \item Each block induces a connected subgraph of $G$. The union of
 the corresponding closed dual cells is a closed disk bounded by a
 simple cycle.
 \item The edges common to any two distinct blocks form a single arc
 or the empty set.
 \item Delete the dual edges internal to blocks and all isolated nodes,
 and suppress the remaining bivalent subdivision points. The dual of
 the resulting spherical graph is a simple triangulation $G_{\mathcal P}$
 of the sphere with at least four vertices, called the \emph{quotient graph}.
\end{enumerate}
Whenever we suppress the subdivision points on an arc, we retain the
original order of its segments.
\end{definition}

The disk condition alone does not imply the second condition.
A triangle with vertices in three different blocks gives a dual node
that survives the suppression. A triangle meeting just two blocks gives
a bivalent subdivision point on their common arc. To distinguish the
sides of a polar face from the subdivided boundary of a network, we
call the unsubdivided sides of the polar faces of the quotient
\emph{genuine arcs}.

\Needspace{7\baselineskip}
When a block is represented by a single vertex, its internal edges
still impose constraints on the polar face of that vertex. We record
these constraints as bounds on spherical distances.

\begin{definition}\label{def:state}
For an admissible partition $\mathcal P$, let $R$ be an ordinary
realization of the quotient graph whose exterior angle at the edge
joining each adjacent pair of blocks $A,B$ is
\begin{equation}\label{eq:groupangle}
                    \gamma_{AB}=b(A,B).
\end{equation}
We call $R$ a \emph{quotient polyhedron}. In particular, $b(A)$ is the
perimeter of the polar face $K_A$ at the corresponding vertex of $R$.
Subdivide the genuine arcs on $\Sigma_R$ according to the original
angles and the recorded order of the segments. Each block $A$ determines
an \emph{internal network} as follows.
\begin{itemize}
 \item An original triangle with all three vertices in $A$ gives a free node.
 \item An original triangle with exactly two vertices in $A$ gives a fixed
 node, called an \emph{anchor}, at the corresponding subdivision point of
 a genuine arc.
 \item An original edge $e$ with both endpoints in $A$ gives a network
 edge joining the nodes of its two incident triangles, with length bound
 $\beta_e$.
\end{itemize}
The network admits a \emph{strict shortening} if its free nodes can be
placed in $K_A$ so that the spherical distance between the endpoints of
each network edge is strictly less than its bound. A placement satisfying
the corresponding non-strict inequalities is a \emph{weak realization}.
A block is \emph{critical} if it admits a weak realization but no strict
shortening. Free nodes may coincide and edges may cross. A block without
network edges automatically satisfies the strict condition.

A \emph{continuation state} is a pair $(\mathcal P,R)$ consisting
of an admissible partition and a marked quotient polyhedron up to
isometry, such that every internal network admits a strict shortening.
The positions of the free nodes are auxiliary. For the singleton
partition a state is precisely an ordinary marked realization of~$G$.
\end{definition}

Choosing one strict shortening in each block maps all the nodes of
$G^*$ to $\Sigma_R$. Edges between blocks keep their prescribed lengths
on genuine arcs. The endpoints of edges within blocks are strictly
closer than their prescribed bounds. The resulting drawing may have
crossings. In \sect{sec:network} we will have to recover an embedded
subdivision from the edges on which an equilibrium stress is positive.

\stage{A single arc}
Suppose two adjacent labels form a block and their common edge gives
one arc with distinct anchors $a,b$ on the boundary of $K_x$. Fix the
quotient polyhedron on a chosen local branch and fix the segment angles
locating $a,b$. Put $\delta=d_{K_x}(a,b)$ and let $\beta$ be the
exterior angle assigned to the collapsed edge. There are no free nodes.
The network is strictly feasible for $\beta>\delta$, critical for
$\beta=\delta$, and has no weak realization for $\beta<\delta$.

To pass from infeasibility to a geometric split, assume that the arc
at equality meets both sides transversely and defines a splitting
model as in Theorem~\ref{thm:opening}. The theorem gives a signed
scale $s$ as a function of $\beta$ near $\delta$, with
\[
 s(\delta)=0,\qquad s'(\delta)<0 .
\]
Thus the split is convex precisely for $\beta<\delta$ near equality.
For a network of several arcs the equilibrium weights enter the
corresponding differential~\eqref{loc:opening-differential}.

\begin{remark}[Openness and limits]\label{rem:openness}
For a fixed admissible partition and an ordinary quotient polyhedron,
the angle summation map~\eqref{eq:groupangle} has full row rank.
By Lemma~\ref{lem:local}, every small perturbation of the original
angles determines a unique nearby quotient polyhedron. In orthonormal
frames varying continuously with the vertices, the genuine corners of
each nondegenerate polar face and the subdivision points on its sides
vary continuously. Strict shortening is an open condition. Indeed, one
can first move the free nodes slightly into the interiors of their
respective faces while keeping all inequalities strict. Conversely,
suppose that a sequence of marked quotient polyhedra converges to an
ordinary realization of the same quotient graph and that the original
segment angles converge. A subsequential limit of the node positions
in the corresponding network realizations is then a weak realization
for the limiting bounds. These observations also apply when successive
segments of positive length combine into one genuine arc in the limit,
provided that the relevant polar faces and anchors converge.
\end{remark}

\subsection{Volume, inscribed balls and transverse sections}

\begin{lemma}\label{lem:inball}
Fix an admissible partition and an open interval of the deformation in
Proposition~\ref{prop:radial} on which the genuine edges form a fixed
triangulation. Along any continuous lift of the angle path to ordinary
quotient polyhedra the volume increases strictly. On each such lift,
the inradius has a uniform positive lower bound from any given time in
its interval of definition up to the right endpoint of that interval.
\end{lemma}
\begin{proof}
The lift is locally $C^1$ by Lemma~\ref{lem:local}. Put
$d_{ij}=d_R([i],[j])$ for all pairs of original labels. This is a
pseudometric. Write $\ell_{AB}$ for the length of a quotient edge.
In exterior angle conventions the Schl\"afli formula
\cite[Theorem~4.1]{Belletti} and~\eqref{eq:groupangle} give
\begin{equation}\label{eq:schlafli}
 2\frac{\dd}{\dd\tau}\Vol R
      =\sum_{AB\in E(G_{\mathcal P})}\ell_{AB}\dot\gamma_{AB}
      =\sum_{ij\in E(G)}d_{ij}\dot\beta_{ij}.
\end{equation}
By Proposition~\ref{prop:radial}, the last sum is a positive
combination of triangle inequalities for $d$. Every quotient triangle
comes from an original triangle with three distinct blocks. Its three
vertices in $R$ are noncollinear, so the corresponding inequalities are
strict. This proves strict increase.

Write $\rho$ for the inradius. The foot of the perpendicular from an
interior point to a nearest supporting plane lies in the corresponding
facet. Indeed, the ball centered at the point with radius equal to this
distance lies in every supporting half-space. Thus the inward normals
to the facets, followed for a distance at most $\rho$, cover the
polyhedron. Hyperbolic normal coordinates have volume density
$\cosh^2 t$, and the area of each triangle is less than $\pi$. Hence
\begin{equation}\label{eq:volume-ball}
                 \Vol R\le (2n-4)\pi\int_0^\rho \cosh^2 t\,\dd t.
\end{equation}
A positive lower bound on volume gives a positive lower bound on the
inradius.
\end{proof}

We use this bound on one interval at a time. In particular, we will
never need to compare the volumes of states on opposite sides of a
change of partition.

Move the center of an inscribed ball of maximal radius to the Klein
origin by an isometry. Passing to a subsequence in the closed ball,
we obtain simultaneous limits of all quotient labels. The limiting
hull $R_*$ contains a fixed ball and is full-dimensional. Each label
converges to a boundary point, as is seen by taking a limit of Euclidean unit
normals to supporting planes through that label.

\Needspace{7\baselineskip}
Several edges may contribute to the angle of a single limiting edge.
A transverse section determines which angles to add.

\begin{lemma}\label{lem:section}
Let $R_j$ be ordinary polyhedra of fixed combinatorial type converging
in the closed Klein ball to a full-dimensional convex hull $R_*$, with
all vertices and exterior angles convergent. Limiting labels may
coincide, lie in the relative interior of a genuine edge or facet, or
become ideal. Let $p$ be a point in the relative interior of a genuine
edge $L$ of $R_*$ distinct from every limiting label. Then
\begin{equation}\label{eq:fan}
        \sum_{e:\ p\in\operatorname{relint} e_*}\lim_j\beta_e(R_j)=\beta_L(R_*).
\end{equation}
Here $e_*$ is the segment joining the limits of the endpoints of $e$.
In particular, the limiting angle sum across the cut defined by all
labels converging to one genuine vertex $x$ equals the sum at the star
of $x$. It is less than $2\pi$ for a finite vertex and equal to $2\pi$
for an ideal vertex.
\end{lemma}
\begin{proof}
Choose a fixed affine plane through $p$ transverse to $L$, missing all
limiting labels and meeting the interior of the limiting hull. The
sections of the approximating polyhedra by this plane converge to the
limiting section. Indeed, each point of the latter can be approached
from the interior along an open segment toward an interior point of
the section, and the reverse inclusion follows by closedness. Order
the boundaries of the convex sections by polar angle about a common
interior point. The section vertices converging to $p$ are consecutive
and correspond exactly to the edges on the left of~\eqref{eq:fan}.
Their supporting lines turn in order. The lines of the two adjacent
nonvanishing sides converge to the lines of the two sides at $p$ in
the limiting section.

The corresponding limiting planes support the hull at $p$ and therefore
contain $L$. Restriction to the transverse plane maps the fan of
supporting planes through $L$ continuously and injectively to the fan
of supporting lines. Reading the same fan in the plane through $p$
hyperbolically orthogonal to $L$ preserves the order up to reversal.
In this last plane the angles that add are precisely the exterior
dihedral angles. All limiting supporting planes pass through the point
$p$ in the open ball, so their normals can be normalized continuously.
This proves~\eqref{eq:fan}.

If an edge has distinct limiting endpoints and positive limiting exterior
angle, its two adjacent supporting planes have distinct limits. Its
limiting segment thus lies in a genuine edge. On each genuine edge
issuing from $x$, take the transverse section before the first other
limiting label. Every old edge of positive limiting angle leaving $x$
is counted once, and no other edge of positive limiting angle is
counted. Even for an ideal vertex $x$, all the section points used
here are in the open ball.
\end{proof}

We will use the following consequence. Suppose two vertices of an old
triangle have distinct limits and the edge joining them has positive
limiting angle. The limiting normal of the triangle can be recovered
from the genuine facets and the prescribed order in the transverse
section. Starting at one end of the polar arc of the corresponding
genuine edge, lay off the known segment angles in order. This requires
only finitely many possible orderings and no knowledge of the exact
positions of labels in the interior of a genuine edge.

\subsection{A distance comparison with fixed anchors}\label{sec:anchors}

We isolate a fact about spherical networks that enters the proof in
three ways. It detects the side where strict shortening is impossible,
determines the supported part of a critical network and allows us to
recover missing angles in a collapse. The comparison uses only the
endpoints of the arcs, so it applies even when the drawing has crossings.

Consider a finite graph in which each edge joins two distinct nodes.
Designate some nodes as anchors and call the others free nodes.
Distinct nodes may have coincident images. Write $q_i\in\mathbb S^2$ for
the node positions and put $\ell_{ij}=d_{\mathbb S^2}(q_i,q_j)$.
On a set $S$ of edges with $0<\ell_{ij}<\pi$, assign positive weights
$\lambda_{ij}$ and give all other edges weight zero. The weights are
in equilibrium at the free nodes if every free node $i$ satisfies
\begin{equation}\label{net:equilibrium}
 \sum_{j:\,ij\in S}\lambda_{ij}
 \frac{q_j-\cos\ell_{ij}\,q_i}{\sin\ell_{ij}}=0 .
\end{equation}
We call $S$ the positive support. Its components are defined by taking
the transitive closure of adjacency of positive-weight edges at free nodes.
A single edge joining two anchors forms a component of its own.

\begin{lemma}\label{lem:stress}
Suppose $S\ne\varnothing$, the images of its endpoints lie in a common
open hemisphere, and \eqref{net:equilibrium} holds. Then each component of
the positive support meets an anchor. On the nodes incident to $S$,
define a symmetric matrix $L$ by letting each $ij\in S$ contribute
to the block in rows and columns $i,j$ the matrix
\[
 \frac{\lambda_{ij}}{\sin\ell_{ij}}
 \begin{pmatrix}
  \cos\ell_{ij}&-1\\
  -1&\cos\ell_{ij}
 \end{pmatrix}.
\]
The principal submatrix of $L$ on the free nodes
is positive definite. Keep the anchors fixed and place the free nodes
arbitrarily on $\mathbb S^2$. If no distance between the endpoints of an
edge of $S$ increases, then all endpoints of $S$ remain fixed.

In particular, fix the anchors and the support $S$. Among configurations
admitting a positive equilibrium of this kind, the lengths of all but
one edge of $S$ determine at most one value of the missing length and
at most one configuration of the nodes of the support. The two configurations
being compared may use different positive weights.
\end{lemma}

\begin{proof}
Choose a unit vector $z$ such that $h_i=z\cdot q_i>0$ and put $y_i=q_i/h_i$.
Taking the scalar product of \eqref{net:equilibrium} with $z$ and substituting
back into that equation gives
\[
 \sum_{j:\,ij\in S}
 \frac{\lambda_{ij}h_i h_j}{\sin\ell_{ij}}(y_j-y_i)=0 .
\]
Thus, after central projection, each free node incident to a positive-weight
edge is a positively weighted average of its neighbors. If a component
had no anchor, equality at a maximum of any linear functional would
propagate along its edges. The whole component would have the same image,
contrary to positivity of the lengths.

Let $Q$ have row $i$ equal to $q_i^{\mathsf T}$. We have $LQ=0$ and $Lh=0$ on the free
rows. For a real vector $a$ vanishing at the anchors, expansion gives
\begin{equation}\label{net:squares}
 a^{\mathsf T}La=
 \sum_{ij\in S}\frac{\lambda_{ij}h_i h_j}{\sin\ell_{ij}}
 \left(\frac{a_i}{h_i}-\frac{a_j}{h_j}\right)^2 .
\end{equation}
Each undirected edge is counted once. Since each component meets an anchor,
the right-hand side vanishes only for $a=0$.

Let $Q'$ be the row matrix of another configuration with the same anchors,
and set $Z=Q'-Q$. Since $Z$ vanishes at the anchors,
$\tr(Z^{\mathsf T}LQ)=0$. Both matrices have unit rows, so
\begin{equation}\label{net:trace}
 \begin{aligned}
 0\le \tr(Z^{\mathsf T}LZ)
 &=\tr\bigl(L(Q'Q'^{\mathsf T}-QQ^{\mathsf T})\bigr)\\
 &=2\sum_{ij\in S}\frac{\lambda_{ij}}{\sin\ell_{ij}}
       \bigl(\cos\ell_{ij}-q_i'\cdot q_j'\bigr).
 \end{aligned}
\end{equation}
If none of the endpoint distances increases, the last expression is
nonpositive, and positive definiteness gives $Z=0$. If the two sets of
lengths differ on just one edge, take for $Q$ the configuration in which
this edge is longer and use its equilibrium weights. The last expression
is then strictly negative, a contradiction. The argument also applies to
edges with both endpoints anchored.
\end{proof}

\subsection{From local models to global continuation}\label{sec:guide}

Choose two marked realizations as in Corollary~\ref{cor:open}. Move
the first by Proposition~\ref{prop:radial} and take the second as the
initial state with singleton blocks. As long as the triangulation and
partition are fixed, Remark~\ref{rem:openness} gives a local lift at
every ordinary quotient with strictly feasible networks.

Consider a finite limiting parameter at which all original angles
are positive. By Lemma~\ref{lem:inball} we can normalize the incoming
quotients and take a subsequence with a full-dimensional limit.
The compact reference realization at that parameter allows us to
apply Theorem~\ref{thm:noescape} to exclude ideal vertices. We are
left with two local questions.
\begin{enumerate}
 \item Starting with an ordinary quotient, suppose that an internal
 network becomes critical. Which partition gives the next state?
 Proposition~\ref{prop:network} extracts a subdivision or a transfer
 from an equilibrium stress. For a subdivision, the sign in
 Theorem~\ref{thm:opening}, based on Lemma~\ref{lem:hessian}, determines
 when the refined quotient is convex.
 \item Starting with a collapsing quotient, how can we identify the
 incoming branch? Proposition~\ref{prop:collapse} recovers the subdivision
 and the limiting length ratios. It also proves strict feasibility
 inside the old blocks, so the refinement in the first step gives
 back the incoming partition.
\end{enumerate}
Both assertions hold off exceptional sets of codimension at least
two. A vanishing original angle requires Proposition~\ref{prop:flip}.
Theorem~\ref{thm:continuation} selects initial data that work for all
these statements simultaneously.

To see why this suffices, assume Theorem~\ref{thm:continuation}.
The partition is fixed on the last interval. A block $A$ with at
least two labels would give a nonsingleton cut, since the quotient
has at least four vertices. At every finite time $b(A)<2\pi$ by
Definition~\ref{def:state}, since $b(A)$ is the perimeter of a finite
polar face. Yet $b(A)$ tends to a number strictly greater than $2\pi$
by Lemma~\ref{lem:ideal-cuts}. Thus the two realizations are ordinary
on the last interval.

Why are they still distinct? If a split at $u_*$ restores the
singleton partition, choose labels $i,j$ that separate in that split.
Then
\[
 \lim_{u\downarrow u_*}d_{R(u)}(i,j)=0,\qquad
 \lim_{u\downarrow u_*}d_{P(u)}(i,j)=d_{P(u_*)}(i,j)>0.
\]
Local uniqueness keeps the realizations distinct throughout that
interval. A transfer leaves a nonsingleton block on each side, so
a jump in the position of a transferred label cannot invalidate this
argument. Section~\ref{sec:endpoint} shows that local injectivity near
a common ideal limit forces the opposite conclusion at a finite time.

\section{Second variation along diagonals of polar faces}\label{sec:hessian}

Each diagonal of a polar face determines the line of intersection
of two supporting planes. The two triple intersections designated
as endpoints on this line coincide at the original polyhedron.
When the planes move independently, these endpoints may separate.
We compute the first variation of their signed distance as the
diagonal angles vary and the original angles remain fixed.

In~\eqref{loc:interpolated-form} the corner velocities of all the
polar faces come from a single variation of the facet normals. The
sign we need holds for the sum over the entire polyhedron. No sign
for an individual polar face will be used.

\subsection{Facet normals and signed lengths}

Let $P$ be a compact convex hyperbolic polyhedron with nonempty interior and $F$ facets.
Choose an interior point as the origin of the Klein ball and write $P$ as
\[
 P=\{X\in\RR^3:y_i\cdot X\le 1,\ 1\le i\le F\}.
\]
In this section $X$ denotes the three-dimensional Klein coordinate vector, and the
dot and cross products are Euclidean. In the hyperboloid model we write
$\langle\, ,\,\rangle$ for the Lorentz inner product, with the time coordinate first.
Triangulate each face of the Euclidean polar $P^\circ=\operatorname{conv}\{y_i\}$
without adding vertices. Denote the original polar edge set by $E$, the set of
added diagonals by $D$, and the triangulation by $\mathcal T$.
Use the same triangulation on the corresponding spherical polar polygons.
Indeed, at a vertex of the original polyhedron, normalizing the incident homogeneous
normals to lie on the unit tangent sphere takes the projective segments given
by positive linear combinations to short spherical arcs.

For $0<t\le 1$, let $tP$ be the image of $P$ under dilation in Klein coordinates.
Its facet planes and outward unit normals are given by
\[
 y_i\cdot X=t,\qquad
 n_i=\frac{(t,y_i)}{p_i},\qquad p_i=\sqrt{|y_i|^2-t^2}.
\]
Here $|y_i|>1$ since each facet plane meets the open unit ball.
For each fixed $t$, allow the $n_i$ to vary independently on the hypersurface of
unit spacelike vectors. Their time components remain positive locally, so the
$y_i$ in the preceding formula still serve as coordinates. Throughout this
section a dot denotes differentiation with respect to such a variation at fixed $t$.

Give $\mathcal T$ the outward orientation of the polar polyhedron.
For an edge $ij$, write $f=(i,j,k)$ and $g=(j,i,l)$ for the two incident oriented
triangles. Let $X_f$ be the intersection of the three planes corresponding to $f$,
and use the same convention for $g$. Three distinct vertices of the same polar face are
noncollinear, and their plane misses the origin, so the three vectors are linearly
independent. Thus all the $X_f$ depend real analytically on the data in a
neighborhood of the base configuration and remain in the open ball.
The normals $n_i,n_j$ belong to the positive definite tangent space at a common
finite point of the planes and are not proportional. Hence
\[
 \beta_{ij}=\arccos\langle n_i,n_j\rangle\in(0,\pi)
 \qquad(ij\in E\cup D).
\]
At $tP$ the angles indexed by $D$ are the lengths of the added spherical diagonals.

Set $v_{ij}=y_i\times y_j$. Writing $X_f-X_g=\eta_{ij}v_{ij}$, define
\begin{equation}\label{loc:signed-length}
 s_{ij}=\eta_{ij}\int_0^1
 \|v_{ij}\|_{X_g+u\eta_{ij}v_{ij}}\,\dd u ,
\end{equation}
where the norm is taken in the Klein metric. This expression is real analytic
even at $\eta_{ij}=0$. Interchanging $i,j$ reverses both $v_{ij}$ and the order
of the endpoints, so $s_{ji}=s_{ij}$.
For edges in $E$ we have $\det(y_i,y_j,y_k)>0$ and $y_k\cdot X_g<t$ at the base
configuration, whence $s_{ij}>0$. For edges in $D$ the second inequality becomes
an equality, $X_f=X_g$, and hence $s_{ij}=0$.
We continue to use~\eqref{loc:signed-length} even when the perturbed planes
no longer bound a convex polyhedron with graph dual to the chosen triangulation.

\begin{lemma}\label{lem:hessian}
At the normal configuration of each $tP$, the angles $\beta_{E\cup D}$ form
local real-analytic coordinates modulo ambient isometries. With $\beta_E$ fixed,
the matrix
\[
 H_t=\left(\frac{\partial s_d}{\partial\beta_{d'}}\right)_{d,d'\in D}
\]
at this configuration is symmetric and negative definite.
In particular, if $\dot\beta_E=0$, then
\begin{equation}\label{loc:pairing}
 \sum_{d\in D}\dot s_d\,\dot\beta_d\le 0 ,
\end{equation}
with equality if and only if the velocities of all facet normals are induced by
a single infinitesimal isometry. This last assertion also holds when $D=\varnothing$.
\end{lemma}

We first extend the volume differential across configurations with
zero signed lengths. A common velocity space lets us compare the
forms $Q_t$ of~\eqref{loc:scaled-form} at different scales. The
leading term~\eqref{loc:leading} is negative semidefinite, and its
kernel can be nontrivial. For the regular octahedron the kernel has
dimension two for every choice of polar diagonals
(Appendix~\ref{app:oct}, Proposition~\ref{prop:oct-form}). We therefore
compute the coefficient of $t^2$ on this kernel
in~\eqref{loc:kernel-expansion}. Nonsingularity at every positive
scale then propagates the sign from small $t$ to $t=1$.

\subsection{The volume differential at a degenerate configuration}

For each facet $i$, join the corresponding intersection points in the cyclic
order prescribed by the triangulation to form an oriented polygonal chain.
Along $ij$ this chain runs from $X_g$ to $X_f$. Indeed, the Euclidean conormal
in facet $i$ pointing out of the $j$th half-space has the direction of the
projection of $y_j$ onto $y_i^\perp$. Thus the positive boundary tangent points
in the direction of $v_{ij}$. The chain on the adjacent facet traverses the same
edge in the opposite direction. Triangulate each chain by a fan in its plane and
cone all the triangles to a common fixed interior point. Define $V_{\mathcal T}$
as the sum of the signed hyperbolic volumes of the resulting tetrahedra.
At the base configuration it is the volume of the polyhedron. We claim that
\begin{equation}\label{loc:schlafli}
 2\,\dd V_{\mathcal T}
 =\sum_{ij\in E\cup D}s_{ij}\,\dd\beta_{ij},
\end{equation}
where each unoriented edge is counted once.

Represent each tetrahedron by a map $F_u$ from a fixed reference simplex $\sigma$,
affine in Klein coordinates and depending on a parameter $u$.
Let $\omega$ be the hyperbolic volume form. Stokes' theorem on the product of
the parameter interval with $\sigma$ gives
\[
 \frac{\dd}{\dd u}\int_\sigma F_u^*\omega
 =\int_{\partial\sigma}F_u^*(\iota_{\partial_u F_u}\omega).
\]
Here contraction inserts the velocity vector along the map into the first slot.
The identity remains valid when the simplex degenerates at the base configuration.
The images of all the integration domains lie in a single compact subset of the
open ball, and the integrals depend real analytically on the vertices.
On summing, the fluxes through the interior faces cancel in pairs.

Let $q$ denote a point of the facet in the hyperboloid model. Since
$\langle q,n_i\rangle=0$, the normal velocity of facet $i$ is
$-\langle q,\dot n_i\rangle$. On this totally geodesic plane we have
$\Delta q=2q$, since $q''=q$ along every unit-speed geodesic.
Along the line of intersection the unit conormal pointing out of the $j$th
half-space is
\[
 \nu_{ij}=\frac{n_j-\cos\beta_{ij}\,n_i}{\sin\beta_{ij}} .
\]
As an ambient vector it is constant along the line. Applying the divergence
theorem triangle by triangle shows that $2\int q\,\dd A$ on the facet chain
equals $\sum_j s_{ij}\nu_{ij}$. The sign of a reversed edge is already included in $s_{ij}$.
The two sides of $ij$ therefore contribute to $2\dot V_{\mathcal T}$ a total of
\[
 -s_{ij}\bigl(\langle\dot n_i,\nu_{ij}\rangle+
                   \langle\dot n_j,\nu_{ji}\rangle\bigr)
 =-s_{ij}\frac{\partial_u\langle n_i,n_j\rangle}{\sin\beta_{ij}}
 =s_{ij}\dot\beta_{ij}.
\]
This proves~\eqref{loc:schlafli} without any assumption that the polygonal chains
are embedded.

\subsection{A common velocity space for all scales}

We keep the scale $t$ separate from the parameter of a variation of
the normals. The following choice of velocity variables makes the
linear constraints on the variation independent of $t$.

The velocity of a normal can be written uniquely as
\[
 \dot n_i=\frac{(a_i,tz_i)}{p_i},\qquad
 a_i=y_i\cdot z_i,\qquad z_i\in\RR^3 ,
\]
where the second equality is equivalent to $\langle n_i,\dot n_i\rangle=0$.
Let $Y,Z$ have rows $y_i^{\mathsf T},z_i^{\mathsf T}$, respectively, and set $a=(a_i)$.
For each pair of indices put
\[
 D_{ij}(Z)=(y_i-y_j)\cdot(z_i-z_j).
\]
At the base configuration write $X_f=tX$, where $X$ is the corresponding vertex
of $P$. Differentiating the expression for the normal, the inner product of two
normals, and the three plane equations gives, respectively,
\begin{equation}\label{loc:basic-differentials}
 \begin{aligned}
 \dot y_i&=tz_i-\frac{a_i}{t}y_i, &
 \dot\beta_{ij}&=\frac{tD_{ij}(Z)}{p_i p_j\sin\beta_{ij}},\\
 y_i\cdot\dot X_f&=a_i-t^2 X\cdot z_i &&(i\in f).
 \end{aligned}
\end{equation}
For example, $\dot p_i/p_i=-a_i/t$ and $\partial_u\langle n_i,n_j\rangle
=-tD_{ij}(Z)/(p_i p_j)$.
Let $D_E$ and $D_D$ be the maps whose components are these linear functions
on $E$ and $D$, respectively. The space of velocities preserving the original
angles, modulo infinitesimal isometries, is
\[
 \mathcal U=\ker D_E\,\big/\,\{z_i=b+A y_i:\ b\in\RR^3,\ A^{\mathsf T}=-A\}.
\]
Indeed, the velocities in the denominator correspond to the infinitesimal Lorentz
transformations $\left(\begin{smallmatrix}0&b^{\mathsf T}\\ b&tA\end{smallmatrix}\right)$,
and every infinitesimal isometry has this form. The vectors $y_i$ affinely span
three-space, so the denominator has dimension six. This quotient is independent of $t$.

For $d=ij\in D$, let $X(d)$ be the corresponding vertex of $P$.
Since $X_f=X_g=tX(d)$, equation~\eqref{loc:basic-differentials} gives
$\dot X_f-\dot X_g=c_d(t)v_{ij}$, where $c_d(t)$ is affine in $t^2$ and linear in $Z$.
Writing $X=X(d)$ and using $X\times v_{ij}=y_i-y_j$, we obtain
\[
 \begin{aligned}
 (p_i p_j\sin\beta_{ij})^2
 &=|v_{ij}|^2-t^2|y_i-y_j|^2\\
 &=(1-t^2|X|^2)|v_{ij}|^2+t^2(X\cdot v_{ij})^2 .
 \end{aligned}
\]
The positive square root of the right-hand side divided by $1-t^2|X|^2$ is
precisely $\|v_{ij}\|_{tX}$. Substitution of $\dot s_d=c_d(t)\|v_{ij}\|_{tX}$
gives the quadratic form on $\mathcal U$
\begin{equation}\label{loc:scaled-form}
 Q_t(Z)=\frac1t\sum_{d\in D}\dot s_d\,\dot\beta_d
 =\sum_{d\in D}\frac{c_d(t)D_d(Z)}{1-t^2|X(d)|^2}.
\end{equation}
Infinitesimal isometries preserve all angles and signed lengths to first order,
so this expression is independent of the representative. The right-hand side
is analytic at $t=0$ as a function of $t^2$. Only the quadratic form is extended
to zero, and we need no coordinates for the normals at $t=0$.

\subsection{The Euclidean volume matrix}

To determine the inertia at small scale we need the Euclidean volume
Hessian at $P$. We record the normalization, since the support numbers
are measured against the vectors $y_i$ before normalization to unit length.

Introduce an auxiliary family of Euclidean configurations $Y(u)$.
A prime will denote differentiation with respect to $u$ at zero.
For the fixed triangulation $\mathcal T$, let $W_f$ be the intersection of the
planes $y_i\cdot W_f=1$ for $i\in f$. For $i\ne j$ define the matrix entries by
\[
 W_f-W_g=M_{ij}(y_i\times y_j)\quad(ij\in E\cup D),\qquad
 M_{ij}=0\quad(ij\notin E\cup D).
\]
The orientation is the same as in~\eqref{loc:signed-length}, so $M_{ij}=M_{ji}$.
Closure of the facet chains gives $y_i\times\sum_{j\ne i}M_{ij}y_j=0$.
Thus the diagonal entries are uniquely determined by
\[
 MY=0,\qquad
 M_{ii}=-\sum_{j\ne i}M_{ij}\frac{y_i\cdot y_j}{|y_i|^2}.
\]
Set $r_i=|y_i|$, let $A_i$ be the signed area of the $i$th Euclidean facet chain,
and write $\mathbf 1$ for the column vector of ones.
Applying the divergence theorem to the tangential projection of the position vector
in the facet plane, we see that $ij$ contributes $M_{ij}r_i(1-y_i\cdot y_j/r_i^2)$
to $2A_i$. Indeed, the signed length of this edge is $M_{ij}|y_i\times y_j|$,
and its unit conormal in the facet is the normalized projection of $y_j$ onto
$y_i^\perp$. Thus throughout the auxiliary neighborhood we have
\begin{equation}\label{loc:area-rows}
 \lambda=M\mathbf 1,\qquad \lambda_i=2A_i/r_i .
\end{equation}

At the base configuration, $M_{ij}$ is the Euclidean edge length divided by
$|y_i\times y_j|$ on original edges and vanishes on added diagonals.
At this configuration $M$ is the Hessian of the volume function
\[
 h\longmapsto \Vol_{\mathrm{Euc}}\{X:y_i\cdot X\le h_i,\ 1\le i\le F\}
\]
at $h=\mathbf 1$. The first partial derivative is $A_i/r_i$.
Varying $h_j$ for $j\ne i$ gives the off-diagonal entries above,
and translation invariance determines the diagonal. This identification
holds also at nonsimple vertices. Our $M$ is the negative of the
matrix denoted by $M$ in Izmestiev~\cite[Lemma~2.3]{Izmestiev}.
It is the matrix of the form $\Phi$ in his Appendix~A. By
\cite[Lemma~A.9 and Theorem~A.10]{Izmestiev} it has exactly one positive
eigenvalue and $\ker M=\operatorname{im}Y$.
Homogeneity of the volume of degree three gives
$\mathbf 1^{\mathsf T}M\mathbf 1=6\Vol_{\mathrm{Euc}}(P)>0$.
Consequently on $\lambda^\perp$ we have
\begin{equation}\label{loc:inertia}
 b^{\mathsf T}Mb\le 0,\qquad
 b^{\mathsf T}Mb=0\ \Longleftrightarrow\ b\in\operatorname{im}Y .
\end{equation}
We use this inertia statement only at the original convex configuration.

Fix $Z\in\ker D_E$. For any symmetric matrix $B$, expansion gives
\[
 \sum_{i<j}B_{ij}D_{ij}(Z)
 =a^{\mathsf T}B\mathbf 1-\tr(Z^{\mathsf T}BY).
\]
Taking $B=M$ makes the left-hand side zero and gives $a^{\mathsf T}\lambda=0$.
Taking $B=M'$ and using $M'Y=-MY'$ then gives
\begin{equation}\label{loc:auxiliary-matrix}
 \sum_{d\in D}M'_d D_d(Z)
 =a^{\mathsf T}\lambda'+\tr(Z^{\mathsf T}MY').
\end{equation}
Here $a,Y,Z$ are evaluated at the base configuration, and we are still free
to choose the auxiliary variation $Y'$.

\subsection{The leading term at scale zero and its kernel}

First take $y_i(u)=y_i/(1+ua_i)$, which amounts to changing the support parameters
to $1+ua_i$. Then $y_i\cdot W'_f=a_i$. Since $M_d=0$ on the added diagonals,
differentiating the defining equation for $M_d$ and comparing
with~\eqref{loc:basic-differentials} gives $M'_d=c_d(0)$.
Translate facet $i$ by $-u a_i y_i/r_i^2$ to bring it back to its original plane.
In that plane the outward normal velocity of $ij$ is
\[
 \frac{a_j-a_i(y_i\cdot y_j)/r_i^2}
      {|y_j-(y_i\cdot y_j)y_i/r_i^2|}.
\]
Multiplying by the corresponding original Euclidean edge lengths and summing gives
$A_i'=r_i(Ma)_i$. Here we use the first variation of signed area as a boundary
integral, to which an edge contracted to a point contributes zero. We need no
assumption that the perturbed Euclidean convex polyhedron induces the chosen triangulation.
From $r_i'=-a_i r_i$ and~\eqref{loc:area-rows} we get
$\lambda_i'=2(Ma)_i+\lambda_i a_i$. Also $Y'=-\operatorname{diag}(a)Y$, so
\[
 \begin{aligned}
 -\tr(Z^{\mathsf T}MY')
 &=\sum_{i,j}M_{ij}a_j\,z_i\cdot y_j\\
 &=\sum_{i,j}M_{ij}a_j(a_i+a_j-y_i\cdot z_j)\\
 &=a^{\mathsf T}Ma+\sum_i\lambda_i a_i^2 .
 \end{aligned}
\]
The second step uses $D_{ij}(Z)=0$ on the support of $M$, and the last uses $MY=0$.
Combining~\eqref{loc:scaled-form}, \eqref{loc:auxiliary-matrix}, and~\eqref{loc:inertia} yields
\begin{equation}\label{loc:leading}
 Q_0(Z)=a^{\mathsf T}Ma\le 0,\qquad
 Q_0(Z)=0\ \Longleftrightarrow\ a\in\operatorname{im}Y .
\end{equation}

\stage{The first nonzero term on the kernel}
For a class in the kernel of $Q_0$, subtracting a velocity of the form $z_i=b$
gives a representative with $a=0$. For such a representative choose the second
auxiliary variation $Y(u)=Y+uZ$. Now $y_i\cdot W'_f=-X\cdot z_i$, so
$c_d(t)=t^2M'_d$. By~\eqref{loc:scaled-form} and~\eqref{loc:auxiliary-matrix},
\begin{equation}\label{loc:kernel-expansion}
 Q_t(Z)=t^2\tr(Z^{\mathsf T}MZ)+O(t^4)\|Z\|^2 .
\end{equation}
The remainder is uniform on a fixed linear space of representatives, since
all denominators in~\eqref{loc:scaled-form} equal one at zero.

To apply~\eqref{loc:inertia}, we still have to prove $\lambda^{\mathsf T}Z=0$.
Let $m_i=y_i/r_i$ and $w_i=z_i/r_i$. The conditions $a=0$ and $D_E(Z)=0$ give
\[
 w_i\cdot m_i=0,\qquad
 w_i\cdot m_j+w_j\cdot m_i=0\quad(ij\in E).
\]
We obtain the required orthogonality from Winter's divergence argument
on the facets~\cite[Section~3.3]{Winter}. In the present normalization
we must show that the area-weighted sum of the tangential vectors
$w_i$ vanishes.
On the genuine Euclidean facet $F_i$ at the base configuration, apply the divergence
theorem to the tangential field $X_k w_i$ for each coordinate $X_k$. This gives
\[
 A_iw_i=\sum_{j\sim_E i}
 \left(\int_{F_i\cap F_j}X\,\dd l\right)
 \frac{w_i\cdot m_j}{|m_i\times m_j|}.
\]
Summing over the facets, the two contributions of each edge cancel. Hence
$\lambda^{\mathsf T}Z=2\sum_i A_iw_i^{\mathsf T}=0$.
Applying~\eqref{loc:inertia} to each column gives $\tr(Z^{\mathsf T}MZ)\le0$.
Equality forces $z_i=B y_i$ for a single $3\times3$ matrix $B$.
Put $S=B+B^{\mathsf T}$. By $a=0$ and $D_E(Z)=0$,
$y_j^{\mathsf T}S y_i=0$ for $j=i$ and for every original neighbor $j$ of $i$.
The outgoing edge directions of the polar polyhedron at $y_i$ generate its
full-dimensional tangent cone. Thus the corresponding $y_j$ together with $y_i$
span three-space. It follows that $S y_i=0$ for all $i$, whence $S=0$.
The resulting rotation represents zero in the quotient. The coefficient of $t^2$
in~\eqref{loc:kernel-expansion} is therefore negative definite on the kernel of
the leading term in the quotient space.

\subsection{Nonsingularity and persistence of the inertia}

\begin{proof}[Proof of Lemma~\ref{lem:hessian}]
We first prove negative definiteness at small positive scales.
Polarize~\eqref{loc:scaled-form} and decompose $\mathcal U$ as the direct sum of
a complement of the kernel of $Q_0$ and the kernel itself, in that order.
By~\eqref{loc:leading}, \eqref{loc:kernel-expansion}, and analyticity in $t^2$,
the resulting matrix has the form
\[
 \begin{pmatrix}
 R+O(t^2)&O(t^2)\\
 O(t^2)&t^2 S_0+O(t^4)
 \end{pmatrix},
 \qquad R\prec0,\quad S_0\prec0 .
\]
Eliminating the first block changes the lower right block by only $O(t^4)$ in
the Schur complement. If either block is empty, we use the other block alone.
It follows that $Q_t$ is negative definite for all sufficiently small positive $t$.

\stage{Angle coordinates at every scale}
If $Z\in\ker D_E$ and $D_D(Z)=0$, then $Q_t(Z)=0$ for small $t>0$, so $Z$ represents zero in
$\mathcal U$. On the other hand, the edge count for a triangulated sphere gives
$\dim\mathcal U\ge 3F-6-|E|=|D|$.
Thus $D_D\colon\mathcal U\to\RR^D$ is an isomorphism, and $D_E$ has full row rank.
Both maps are independent of $t$, and all proportionality factors in the angle
differentials in~\eqref{loc:basic-differentials} are nonzero for $0<t\le1$.
Taking a local analytic slice transverse to the isometry orbit in the space of
normals, we obtain the asserted angle coordinates by the inverse function theorem.

\stage{Constancy of the inertia}
It now follows from~\eqref{loc:schlafli} that $H_t$ is the Hessian of
$2V_{\mathcal T}$ with the original angles fixed, so it is symmetric.
Let $J_t$ be the isomorphism from $\mathcal U$ to the space of velocities of
the added angles. Then
\[
 (J_t Z)^{\mathsf T} H_t(J_t Z)=t Q_t(Z).
\]
If $H_t$ had a nonzero kernel vector for some $t>0$, we could take that vector
as the velocity of the added angles and set the original angle velocities to zero.
We would then have $\dot s_d=0$ for all $d$. By~\eqref{loc:signed-length}, the two
intersection points at the ends of each added edge would have equal velocities.
Within each original polar face the triangles are connected across diagonals,
so all intersection points corresponding to the same original vertex have a
common velocity. These velocities and the normal velocities satisfy
all the linearizations of~\eqref{eq:incidence}. As shown in the proof
of Lemma~\ref{lem:local}, they are therefore tangent to a deformation
of the original face lattice. Its genuine angle derivatives vanish.
Infinitesimal rigidity~\cite[Theorem~1]{MM} gives an ambient
infinitesimal isometry, which would also fix all diagonal angles to
first order. This contradicts the choice of the kernel vector.
Thus $H_t$ has trivial kernel throughout $0<t\le1$. By the continuity of $J_t$
and $Q_t$, its inertia is constant. Negative definiteness at small positive scales
now gives~\eqref{loc:pairing} and its equality condition.
\end{proof}

The kernel in~\eqref{loc:leading} can be nontrivial.
Proposition~\ref{prop:oct-form} exhibits a two-dimensional kernel for a regular
octahedron and computes $Q_t$ for all $t$.

\section{Splitting a finite vertex in angle coordinates}\label{sec:opening}

Let $x$ be a vertex of an ordinary polyhedron $R$ with triangular
facets. A subdivision of the polar face at $x$ prescribes the
combinatorics and the limiting normals of a possible split. We ask
which nearby angles produce this split.

In the local description of Montcouquiol and
Wei{\ss}~\cite[Section~4.4]{MW}, the parameters include the old
dihedral angles and the lengths of the new edges. Here the data
consist entirely of angles, and the subdivision may introduce new facet
normals. We recover a signed length and the ratios of the other
new lengths to it. The sign decides both whether the split is
convex and whether the internal distance bounds can be satisfied
on the reduced polyhedron.

In this section $x,y,v$ also denote the corresponding future-directed
unit vectors in the hyperboloid model. The scale $s$ is a signed
\emph{Klein} length. The signed hyperbolic lengths $s_{ij}$ of
\sect{sec:hessian} enter only in the variation formula.

\subsection{The subdivision and the positive balance condition}

Let $K=K_x$ be the polar polygon of $x$ on the unit sphere in $x^\perp$.
Consider an embedded edge-to-edge subdivision of $K$ into $r\ge2$ convex
spherical polygons, each of positive area. All arcs are short great-circle
arcs of positive length. At each vertex of degree two where the two arcs
continue straight through, first merge the arcs and add their lengths.
Since $K$ lies in an open hemisphere, a chain that follows one great circle
without backtracking still gives a short arc after merging. If the chain
carries balancing weights, the two weights at each vertex of degree two agree,
and we give the merged arc their common value. In what follows the subdivision,
the angles, and the graph all refer to the data after this compression.

We impose the following conditions on the subdivision.
\begin{enumerate}
 \item Every interior vertex is trivalent, and its three outgoing tangent
 vectors are pairwise noncollinear. Each subdivision point in the relative
 interior of a genuine edge is incident to exactly one interior arc entering
 the disk transversely. We call such a point a leaf. No interior arc meets
 a genuine corner. All vertices are distinct.
 \item Insert the same subdivision points on the common edges of the adjacent
 polar faces of $R$. The dual of the resulting cell decomposition of the
 sphere is a simple triangulation of the sphere. Let $D$ be the set of
 interior arcs and $J$ the set of remaining arcs, including the segments
 of every genuine edge. The arcs in $D$ form a single nonempty component
 under adjacency at interior vertices. This includes the case in which
 $D$ consists of a single arc joining two leaves.
 \item The arcs in $D$ carry a compatible system of strictly positive
 weights $\lambda_{ij}$. More precisely, let $n_i$ be the unit normal at
 polar vertex $i$, let $b_{ij}$ be the length of arc $ij$, and put
 \[
  \tau_{ij}=\frac{n_j-\cos b_{ij}\,n_i}{\sin b_{ij}} .
 \]
 In the tangent plane to the sphere at each interior vertex $i$ we require
 \begin{equation}\label{loc:equilibrium}
  \sum_{j:\,ij\in D}\lambda_{ij}\tau_{ij}=0,\qquad
  \lambda_{ij}=\lambda_{ji}>0 .
 \end{equation}
\end{enumerate}
In particular, even in the presence of cycles, the same weight must be used at
both ends of an arc. At a trivalent interior vertex the three tangent vectors
span a plane, so the ratios of the balancing weights are unique. Propagating
these ratios through the component determines all weights up to a common
positive factor. Fix a reference arc $d_0$ and normalize by $\lambda_{d_0}=1$.

The component must have a leaf. Indeed, choose $a\in x^\perp$ with
$h_i=a\cdot n_i>0$ and project the subdivision centrally onto the plane
$a\cdot q=1$. By~\eqref{loc:equilibrium}, the projection $n_i/h_i$ of each
interior vertex is a weighted average of the projections of its neighbors,
with weights proportional to $\lambda_{ij}h_j/\sin b_{ij}$. In the absence
of leaves, a vertex maximizing a generic linear functional gives a contradiction.

In the dual graph each cell $A$ of the subdivision corresponds to a vertex
arising from the split. At the base configuration all these vertices lie at $x$.
We call the other vertices exterior vertices. Each polar vertex labels a
triangular face, and its unit vector prescribes the limiting outward normal
of that face. We call the labeled reduced polyhedron, subdivision, and normals
together a \emph{splitting model}. Convergence to this model requires convergence
of the vertices and of all the designated face normals to the prescribed values
under a common normalization by isometries.
Write the full angle vector at the base configuration as $\beta^0=(\gamma^0,b_D)$,
where $\gamma^0$ records the segment angles on $J$.

For $\gamma$ near $\gamma^0$, add the segment angles along each genuine polar
edge. By Lemma~\ref{lem:local}, these sums determine the reduced polyhedron
in a local slice at $R$, and the individual segment angles locate the leaves
in their prescribed order. In an orthonormal frame depending analytically on $x$,
let $\xi$ denote the spherical coordinates of all interior vertices and put
\[
 B(\gamma,\xi)=\bigl(\arccos(n_i\cdot n_j)\bigr)_{ij\in D}.
\]
In defining the analytic map $B$ we allow the interior vertices to move freely
without requiring the resulting configuration to be balanced.
Write $\xi^0$ for the coordinates at the base configuration.
Equation~\eqref{loc:equilibrium} is equivalent to $B_\xi^{\mathsf T}\lambda=0$.

\begin{theorem}[A local criterion for a convex split]\label{thm:opening}
Fix the splitting model above, a root cell and a reference arc $d_0$.
In a slice for the isometry action, the incidence and closure equations
of \sect{sec:split-system} have a unique nearby real-analytic solution
for each $\beta=(\gamma,\beta_D)$ near $\beta^0$. Its signed scale
$s=s(\beta)$ is the signed Klein length of the edge dual to $d_0$,
measured with the vertex of the root cell at the origin.
The following assertions hold after restriction to a neighborhood of
the model.
\begin{enumerate}
 \item \emph{Critical hypersurface.} The data with $s=0$ form a
 real-analytic hypersurface. They correspond precisely to nearby
 positively balanced subdivisions of the same combinatorial type.
 At the base configuration,
 \begin{equation}\label{loc:opening-differential}
  \dd s=k\,\lambda^{\mathsf T}(\dd\beta_D-B_\gamma\,\dd\gamma),
  \qquad k<0 .
 \end{equation}
 In particular, with the segment angles on $J$ fixed,
 $\dd s=k\sum_{d\in D}\lambda_d\,\dd\beta_d$.
 \item \emph{Convex realizations.} For $s>0$ the solution gives an
 ordinary polyhedron with the prescribed triangulated boundary.
 For $s<0$ the solution does not realize this graph convexly.
 Every sequence of ordinary realizations of the prescribed graph
 converging to the given splitting model eventually lies on the
 positive-scale branch of this analytic inverse.
 \item \emph{Distance bounds.} Take the reduced polyhedron on the
 local branch through $R$ determined by $\gamma$. Fix the leaves
 at the positions prescribed by $\gamma$ and consider all placements
 of the interior nodes in the polar face of the reduced vertex $x$,
 with length bounds $\beta_D$.
 A simultaneous strict shortening exists if and only if $s<0$.
 For $s=0$ the weak realization is unique. For $s>0$ there is no
 weak realization.
\end{enumerate}
\end{theorem}

Part~\textup{(2)} concerns ordinary realizations approaching the
specified model. In part~\textup{(3)} the competing placements need
not be close to the balanced subdivision. Both quantifiers are
essential in \sect{sec:collapse}.

We first recover the leading displacements and fix their orientation.
Retaining the length ratios as unknowns gives a square system even
at $s=0$. The strict inequality~\eqref{loc:strict-variation} will
exclude a nonzero scale velocity from the kernel of the linearized
system and determine the sign in~\eqref{loc:opening-differential}.

\subsection{Edge directions, cycles and first-order support inequalities}

Fix an orientation of space. In an orientation-preserving Klein chart place $x$
at the origin and identify $x^\perp$ with oriented Euclidean three-space.
For an oriented interior arc $i\to j$, let $A_+,A_-$ be the cells to its left
and right, respectively, and set
\[
 w_{ij}=n_i\times\tau_{ij}
       =\frac{n_i\times n_j}{\sin b_{ij}} .
\]
This vector is perpendicular to the plane of the great circle containing the
arc and points into the left cell. We seek vectors $u_A$ for the cells such that
\begin{equation}\label{loc:edge-jump}
 u_{A_+}-u_{A_-}=\lambda_{ij}w_{ij}.
\end{equation}
Reversing the arc interchanges left and right and gives the same condition.

Let $p,h,d$ denote the numbers of interior vertices, leaves, and interior arcs,
respectively. Euler's formula for the disk and a count of the endpoints of
the interior arcs give
\begin{equation}\label{loc:counts}
 d=r-1+p,\qquad 2d=3p+h,\qquad h+p=2r-2 .
\end{equation}
The cell adjacency graph is connected and its cycle space has dimension
$d-r+1=p$. Each interior vertex gives a triangular cycle traversed counterclockwise.
In a vanishing linear combination of these cycles, each arc with two interior
endpoints forces the coefficients at its endpoints to agree, and each arc
with one interior endpoint forces the coefficient at that endpoint to vanish.
By connectedness and the existence of leaves, all coefficients vanish.
Thus the triangular cycles form a basis of the cycle space.
When we go counterclockwise around $i$, we cross each outgoing arc from the
right cell to the left cell. Applying $n_i\times$ to~\eqref{loc:equilibrium}
therefore gives the closure condition for~\eqref{loc:edge-jump} around this cycle.
Hence, after setting $u_A=0$ for one root cell, equation~\eqref{loc:edge-jump}
determines all $u_A$ uniquely. For a single arc there are no cycles and
the same conclusion holds.

On the plane of central projection set $F(q)=q\cdot u_A$ in each projected cell.
By~\eqref{loc:edge-jump}, the affine functions of adjacent cells agree on their
common edge. On crossing the edge, the affine function of the cell we enter
strictly exceeds the continuation of the previous one. Thus the slope along a
generic segment increases strictly at each crossing. By continuity, $F$ is
convex on the entire projected polygon and hence is the maximum of these
affine functions. The set where an affine function attains this maximum is
precisely its closed cell. Indeed, if equality also held at a point outside the
cell, convexity would give equality along the entire segment from an interior
point of the cell to that point. A generic choice of the interior point makes
the segment first leave the cell through the relative interior of an interior
edge, contradicting the strict increase in slope. In particular, the $u_A$
are pairwise distinct, and at each vertex $i$, if $C$ is incident to $i$
and $A$ is not, then
\begin{equation}\label{loc:strict-support}
 n_i\cdot(u_C-u_A)>0.
\end{equation}

We next check the orientations of the two types of collapsing triangular faces.
At an interior vertex $i$, list the three outgoing tangent vectors counterclockwise.
Each successive angular gap is less than $\pi$, since otherwise positive balance
would contradict noncollinearity. Rotating all three vectors by a right angle
gives the $w_{ij}$. Thus the cross product of two consecutive differences along
the triangular cycle is $\lambda_{ij}\lambda_{ik}\sin\theta\,n_i$, where
$\theta\in(0,\pi)$ is the corresponding angular gap.
This gives the leading term of the oriented area of the triangle formed by
three vertices of the split.

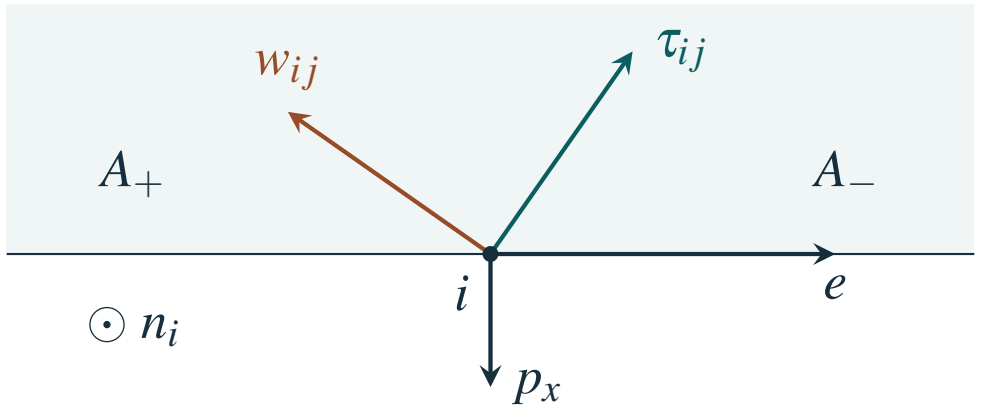
\begin{figure}[htbp]
\centering
\begin{tikzpicture}[x=1cm,y=1cm,>=stealth,thick,font=\small]
  \fill[teal!6] (-3.2,0) rectangle (3.2,1.65);
  \draw[thin,ink] (-3.2,0)--(3.2,0);
  \draw[->,ink] (0,0)--(2.28,0) node[below] {$e$};
  \draw[->,ink] (0,0)--(0,-.88) node[right] {$p_x$};
  \draw[->,teal] (0,0)--(.94,1.34) node[right] {$\tau_{ij}$};
  \draw[->,copper] (0,0)--(-1.34,.94) node[above] {$w_{ij}$};
  \fill[ink] (0,0) circle (1.5pt) node[below left] {$i$};
  \node[ink] at (-2.36,.53) {$A_+$};
  \node[ink] at (2.36,.53) {$A_-$};
  \node[ink] at (-2.36,-.48) {$\odot\ n_i$};
\end{tikzpicture}
\caption{The tangent plane at a leaf. The normal $n_i$ points out of
the page. The positive boundary tangent $e$ keeps the polygon on its
left, and $p_x$ points outwards. Moving along $e$ one passes from
$A_+$ to $A_-$. This order fixes the sign in~\eqref{loc:jump}.}
\label{fig:leaf-sign}
\end{figure}

Suppose that a leaf $i$ lies on the arc of normals of a genuine edge $xy$,
and let $p_x$ be the unit tangent pointing from $x$ to $y$.
For every $n$ in $K$ we have $p_x\cdot n\le0$, so $p_x$ is the outward
conormal to this arc in $K$. Let $e$ be the unit tangent along the positive
boundary orientation of $K$. Then $n_i\times e=-p_x$.
Orient the interior arc from $i$ into the disk as in
Figure~\ref{fig:leaf-sign} and write
$\tau_{ij}=\alpha e-\sigma p_x$. Transversality gives $\sigma>0$. Hence
\begin{equation}\label{loc:leaf-orientation}
 w_{ij}=-\alpha p_x-\sigma e,\qquad
 w_{ij}\times p_x=\sigma n_i .
\end{equation}
Taking the first edge from the right cell to the left cell and the third vertex
to be $y$, we obtain $\lambda_{ij}|P_y|\sigma n_i$ as the first-order coefficient
of the area vector. Here $P_y$ is the Klein position of $y$, and we use the
cross product of two edge vectors as the area vector.
This also fixes the sign of the derivative jump at a leaf below.

\subsection{Analytic equations with a signed scale}\label{sec:split-system}

Fix the vertex corresponding to the root cell at the Klein origin. To fix the
rotations, choose two exterior vertices whose directions from the root are
noncollinear. For example, require the first direction to lie on the positive
first coordinate axis and the second to lie in the plane spanned by the first
two coordinate axes with positive second coordinate. Fix the orientation of the frame.
This gives a local analytic slice for the isometry action.
Let $n'$ be the number of vertices of the reduced polyhedron and $f'=2n'-4$
its number of facets. The root and the exterior vertices together have
$3n'-6$ free position coordinates.

For each triangular face of the graph dual to the subdivision, retain an
independent unit spacelike normal variable $n_i=(a_i,N_i)$, with plane equation
$N_i\cdot P=a_i$. Here $P$ denotes a Klein position. For each oriented interior
arc put
\[
 \nu_{ij}=\frac{N_i\times N_j}{|N_i\times N_j|}.
\]
At the base configuration $\nu_{ij}=w_{ij}$, and the denominator stays nonzero
nearby. Introduce the signed scale $s$ and ratios $\mu_d$ for $d\in D$, with
$\mu_{d_0}=1$. We require the positions of the vertices of the split to satisfy
\begin{equation}\label{loc:scaled-edges}
 P_{A_+}-P_{A_-}=s\mu_{ij}\nu_{ij}.
\end{equation}
First place the vertices by~\eqref{loc:scaled-edges} along a fixed spanning
tree of the cell adjacency graph, writing $P_A=sU_A$. Each $U_A$ is an analytic
function obtained by summing along the tree and has base value $u_A$.
For each interior vertex impose the additional equation
\begin{equation}\label{loc:cycles}
 C_i=\sum_{j:\,ij\in D}\mu_{ij}\nu_{ij}=0.
\end{equation}
Here every arc is oriented away from $i$. Since $C_i$ always lies in $N_i^\perp$,
we need only take its two components in a local analytic frame of that plane.
By the cycle basis above, the residual in~\eqref{loc:scaled-edges} for any edge
outside the tree is $s$ times a linear combination of the $C_i$ with constant
coefficients. Thus the displacement constraints for all edges outside the tree
and their linearizations hold as well. At $s=0$ we use~\eqref{loc:cycles}
directly, without dividing by a vanishing scale.

For the three types of triangular faces corresponding to genuine facets of
the reduced polyhedron, leaves, and interior vertices, impose $3,2,1$
vertex--plane incidence equations, respectively. If several vertices of the
split lie in one triangle, use just one representative among them.
The remaining incidences follow from~\eqref{loc:scaled-edges} because the
displacements are parallel to the plane, and the same holds after linearization.
Finally impose $\langle n_i,n_j\rangle=\cos\beta_{ij}$ for every $ij\in J\cup D$.
All angles at the base configuration lie in $(0,\pi)$, so these equations are
equivalent to prescribing the angles themselves.
For $s=0$ and $\mu=\lambda$, the original reduced polyhedron and the normals
of the subdivision give a solution.

For clarity, the $n'+r-1$ vertices of the new graph give
$3(n'+r-1)-6$ angle equations. The full counts for fixed input angles are
\[
 \begin{aligned}
  \text{unknowns}\quad & (3n'-6)+3(f'+h+p)+d,\\
  \text{equations}\quad & (3f'+2h+p)+2p+3(n'+r-1)-6 .
 \end{aligned}
\]
Here $d$ counts the signed scale and the $d-1$ free ratios, while
$2p$ counts closure around the interior vertices. The difference is
$h+d-3(r-1)=0$ by~\eqref{loc:counts}.

\subsection{The geometry on the two sides of zero scale}

We first determine the geometry of any nearby solution, before
proving that the angle map has a local inverse. Let $i$ be a vertex
of the subdivision of $K$. If $C$ is a cell incident to $i$ and $A$
is a cell not incident to $i$, the slack in the supporting inequality is
\begin{equation}\label{loc:support-gap}
 a_i-N_i\cdot P_A=s\,N_i\cdot(U_C-U_A).
\end{equation}
By~\eqref{loc:strict-support}, the factor multiplying $s$ is strictly positive
at the base configuration. All these factors thus remain positive in a common
neighborhood. This identity does not require the changes in the other variables
to be of the same order as $|s|$.

At the base configuration the supporting plane of an interior vertex meets
the polyhedron only at $x$, that of a leaf meets it exactly along $xy$, and
that of a genuine corner meets it in the corresponding triangular facet.
Thus the nonincident exterior vertices already satisfy strict inequalities.
Genuine facets missing $x$ also satisfy strict inequalities against the whole
cluster at the base configuration. For $s>0$, equation~\eqref{loc:support-gap}
puts all nonincident vertices strictly on the inner side of each plane.
The original triangular facets remain nondegenerate. For a triangle with
three vertices of the split, divide the cross product of two edge vectors by
$s^2$. For a triangle with two vertices of the split, divide the corresponding
cross product by $s$. The computation at interior vertices and
equation~\eqref{loc:leaf-orientation}, respectively, give nonzero limits
pointing outwards. Thus all the specified triangles are genuine supporting facets.

The vertices of the split are distinct since the $U_A$ are pairwise distinct,
and the exterior vertices remain separated from them.
Every label occurs on a nondegenerate triangular supporting facet and therefore
gives a genuine vertex. The triangles are distinct facets, and their number
$f'+h+p=2(n'+r-1)-4$ attains the upper bound on the number of facets of a
three-dimensional convex polyhedron with this many vertices.
There are no additional facets. All vertices remain in the open ball, giving
the desired compact convex realization.

If $s<0$, take any genuine corner of $K$. Exactly one label of the split is
incident to it, and there are other, nonincident labels of the split.
By~\eqref{loc:support-gap} the latter lie on the outer side of the corresponding
triangle, while an exterior vertex outside the corresponding facet of the
reduced polyhedron remains strictly on the inner side. Thus even reversing
the orientation of the plane cannot make it a supporting plane.
If $s=0$, all vertices of the split coincide. The original strict inequalities
ensure that the genuine triangular facets of the reduced polyhedron remain
supporting. Each leaf normal is perpendicular to both endpoints of the
corresponding genuine edge, so the leaves remain on its short arc of normals
in the prescribed order. Trivalence, transversality, and embeddedness of the
subdivision persist locally. To check the last assertion, use central projection
and triangulate each cell by a fan from an interior point to its boundary.
The small triangles retain their strict orientation and the outer boundary
winds once. Equation~\eqref{loc:cycles} now expresses positive balance rotated
by a right angle in the tangent plane at each vertex. Conversely, a nearby
positively balanced subdivision of the same type gives a solution with $s=0$
once the weights are normalized at the reference arc.

\subsection{The variation pairing with fixed segment angles}

Linearize the analytic system at the base configuration, allowing the
input angles to vary. Write $g_i$ for the ambient velocity of the
normal $n_i$ and $v_A$ for the hyperboloid velocity of a vertex of
the split. At the root the Klein metric is Euclidean.
Equation~\eqref{loc:scaled-edges} gives
\[
 v_{A_+}-v_{A_-}=z_{ij}w_{ij},\qquad z_{ij}=\lambda_{ij}\dot s .
\]
We shall prove that
\begin{equation}\label{loc:strict-variation}
 \dot\beta_J=0,\quad \dot s\ne0
 \quad\Longrightarrow\quad
 \sum_{d\in D}z_d\dot\beta_d<0 .
\end{equation}
Assume $\dot\beta_J=0$ for the rest of this subsection.
The identity~\eqref{loc:variation-identity} below separates two
contributions. Interpolating the velocities at the genuine corners
gives a term $Q_{\mathrm{int}}$ that is nonpositive after summation
over the whole polyhedron. The difference between the actual and
interpolated velocities at the leaves gives a Dirichlet problem on
each genuine polar arc. Its contribution is strictly negative for
$\dot s\ne0$, even when $Q_{\mathrm{int}}=0$.

\subsubsection{Interpolation from the velocities at genuine corners}

For each genuine vertex $v$ of the reduced polyhedron, define on each cell of $K_v$
\[
 H_v(n)=\langle v_A,n\rangle .
\]
For $v\ne x$ there is only one cell and $v_A$ denotes the velocity of $v$.
The velocity difference across a common arc is perpendicular to the plane of
that arc, so $H_v$ is continuous. The first-order incidence equations give
\begin{equation}\label{loc:height}
 H_v(n_i)=-\langle v,g_i\rangle
 \qquad(n_i\in K_v).
\end{equation}
In differentiating the angles between normals, it suffices to project the
relevant $g_i$ orthogonally onto $v^\perp$, since the normals at the base
configuration all lie in that space. Write this projection as
$\Omega_i\times n_i$, where $\Omega_i$ is defined up to adding a multiple of $n_i$.
The rotation vectors are chosen separately for each polar face $K_v$.
Within one polar face, all arcs incident to $i$ use the same $\Omega_i$.
Adjacent polar faces use the same ambient velocity $g_i$ but different
projection spaces. For an interior arc $ij$, differentiating
$\cos\beta_{ij}=\langle n_i,n_j\rangle$ gives
\begin{equation}\label{loc:virtual-work}
 z_{ij}\dot\beta_{ij}
 =(v_{A_+}-v_{A_-})\cdot(\Omega_j-\Omega_i).
\end{equation}

Parametrize the polar arc of a genuine edge by arclength $\sigma\in[0,b]$,
where $0<b<\pi$. The sum of the derivatives of the segment angles equals the
derivative of the angle between the two endpoint normals. Indeed, the tangential
velocity of each subdivision point contributes opposite terms to the two adjacent
segments, and its component perpendicular to the plane of the arc does not
contribute to first order. Thus the angle between the endpoint normals is fixed
to first order. At each leaf temporarily replace the actual normal velocity by
\begin{equation}\label{loc:sine-interpolation}
 \widetilde g(\sigma)=
 \frac{\sin(b-\sigma)}{\sin b}\,g(0)
 +\frac{\sin\sigma}{\sin b}\,g(b)
\end{equation}
and leave the other velocities unchanged. The two endpoint normals are linearly
independent. Their velocities projected onto $v^\perp$ preserve their Gram
matrix to first order and hence arise from a common infinitesimal rotation.
Since $n(\sigma)$ itself is the sine interpolation of the endpoint normals
with the same coefficients, this rotation also gives the interpolated projected
velocity along the entire arc. Each segment angle therefore still has zero
derivative. We make the substitution only in the angle differentials, leaving
all $v_A$ and $H_v$ unchanged. The substituted velocities at the leaves need
no longer satisfy~\eqref{loc:height}.

Write $\dot{\widetilde\beta}_d$ for the angular velocities of the
interior arcs after the substitution. In each $K_v$, choose an
arbitrary triangulation on the genuine corners alone. Let $D'$ denote
the set of all the diagonals so added.

\Needspace{7\baselineskip}
Only the velocities at the genuine corners enter the boundary
contribution. We can therefore change the subdivision in each polar
face and apply Lemma~\ref{lem:hessian} to the whole polyhedron.

\begin{lemma}\label{lem:interpolation}
With the velocities above and the signed lengths of
\eqref{loc:signed-length}, one has
\begin{equation}\label{loc:interpolated-form}
 Q_{\mathrm{int}}
 :=\sum_{d\in D}z_d\dot{\widetilde\beta}_d
 =\sum_{d'\in D'}\dot s_{d'}\dot\beta_{d'}\le 0 .
\end{equation}
The right-hand side uses only the velocities of the genuine facet
normals of $R$.
\end{lemma}

\begin{proof}
Fix $v$. Use rotation vectors for the interpolated velocities in
$v^\perp$. Orient each cell $A$ positively and sum
$v_A\cdot(\Omega_j-\Omega_i)$ over its boundary segments $i\to j$.
This sum telescopes. Upon adding over the cells, the two occurrences
of each internal segment give its pairing by~\eqref{loc:virtual-work}.
The total interior pairing is therefore the negative of the outer
boundary contribution.

Along each genuine boundary arc let $\Omega_*$ be the common rotation
of its endpoints. Use $\Omega_*$ at all intermediate nodes on the arc.
Subtracting $\Omega_*$ at both ends of each segment leaves contributions
only at genuine corners. At such a corner $i$, write
$\Omega_-,\Omega_+$ for the common rotations on the incoming and
outgoing arcs. Denote the velocities of the cells at the two incident
boundary segments by $v_-,v_+$. The contribution at $i$ is
\[
 \begin{aligned}
 &v_-\cdot(\Omega_i-\Omega_-)+v_+\cdot(\Omega_+-\Omega_i)\\
 &\hspace{16mm}=H_v(n_i)\,n_i\cdot(\Omega_+-\Omega_-).
 \end{aligned}
\]
Indeed, each rotation difference is parallel to $n_i$ and
$v_-\cdot n_i=v_+\cdot n_i=H_v(n_i)$.
In particular the result is independent of the choice of $\Omega_i$
and of the subdivision in the interior.

On each triangle $f$ of the new triangulation of $K_v$, let
$v'_f\in v^\perp$ be given by
\[
       \langle v'_f,n_i\rangle=-\langle v,g_i\rangle
       \qquad(i\in f).
\]
The three corner vectors are linearly independent. Hence $v'_f$ is
the velocity of the triple intersection of the genuine facet planes
and has the same corner heights as before. Across an oriented diagonal
$ij$ the difference of these velocities, left minus right, is a
multiple of $w_{ij}=n_i\times n_j/\sin\beta_{ij}$ in the oriented space
$v^\perp$. The multiple equals $\dot s_{ij}$. Indeed, at coincident
endpoints the derivative in~\eqref{loc:signed-length} is the component
of the velocity difference along the oriented unit tangent. The
positive tangent points towards the half-space where the third normal
of the left triangle has positive pairing with it. This is exactly
the direction $w_{ij}$, by the positive orientation of that triangle.

Repeating the telescoping sum gives the same contribution at every
genuine corner. Summing the resulting identities over all $v$ proves
the equality in~\eqref{loc:interpolated-form}. The angle between the
endpoint normals of every genuine arc is stationary. We can therefore
apply Lemma~\ref{lem:hessian} to $R$ with all of these normal velocities
at once. This gives the inequality for the sum over the whole polyhedron.
\end{proof}

\subsubsection{The correction at the leaves}

Let $xy$ be a genuine edge of length $L$ and write $y=\cosh L\,x+\sinh L\,p_x$.
Orient its polar arc by the positive boundary orientation of $K$, and let
$a_x(\sigma)$ be $H_x(n(\sigma))$ minus the sine interpolation of its endpoint
values. This function vanishes at both ends and satisfies $a_x''+a_x=0$
between consecutive subdivision points. At a subdivision point $i$, orient
the incident interior arc $d=ij$ from $i$ into the disk.
As we pass through $i$ along the positive boundary, we encounter
$A_+$ first and $A_-$ next (Figure~\ref{fig:leaf-sign}).
By transversality the inward component $-p_x\cdot\tau_{ij}$ is
strictly positive. Using~\eqref{loc:leaf-orientation}, we obtain
the jump of $a_x'$ (right derivative minus left derivative)
\begin{equation}\label{loc:jump}
 q_i=(v_{A_-}-v_{A_+})\cdot e
     =-z_d\,p_x\cdot\tau_{ij}.
\end{equation}
If the subdivision points have arclength parameters $\sigma_i$, put
\[
 \mathcal G(\sigma,\rho)=
 \frac{\sin(\min\{\sigma,\rho\})\sin(b-\max\{\sigma,\rho\})}{\sin b},
 \qquad \mathcal G_{ij}=\mathcal G(\sigma_i,\sigma_j).
\]
The derivative of this function with respect to $\sigma$ has jump $-1$ at
$\sigma=\rho$. Since $b<\pi$, the corresponding homogeneous problem with zero
boundary values has only the zero solution. Thus
\[
 a_x(\sigma_i)=-(\mathcal G q)_i.
\]
Indeed the derivative of $-\mathcal G(\,\cdot\,,\sigma_i)q_i$ has
jump $q_i$, as required by~\eqref{loc:jump}. The matrix $\mathcal G$
is positive definite. To see this, set
$u(\sigma)=\sum_i q_i\mathcal G(\sigma,\sigma_i)$ and integrate by
parts on each segment to obtain
\[
 q^{\mathsf T}\mathcal G q=\int_0^b\bigl((u')^2-u^2\bigr)\,\dd\sigma .
\]
The Poincar\'e inequality on the interval with zero boundary values gives
$\int_0^b(u')^2\ge(\pi/b)^2\int_0^b u^2$.
If $u$ vanishes identically, the derivative jumps force $q=0$.

At a leaf $i$ let $R_i=g_i-\widetilde g(\sigma_i)$ be the difference between
the actual normal velocity and~\eqref{loc:sine-interpolation}.
It is perpendicular both to $n_i$ and to the tangent of the arc at that point.
Indeed, the two sets of velocities give the same segment angle differentials,
so the tangential component of the residual propagates segment by segment
from its zero value at the initial endpoint. Thus $R_i$ belongs to the Lorentz
orthogonal complement $\operatorname{span}\{x,y\}$ of the plane of the normal arc.
The other endpoint $y$ does not split, so $H_y$ is already the restriction of
a homogeneous linear function to the entire arc. By~\eqref{loc:height} and $y=\cosh L\,x+\sinh L\,p_x$,
\[
 \langle x,R_i\rangle=-a_x(\sigma_i),\qquad
 \langle y,R_i\rangle=0,\qquad
 R_i=a_x(\sigma_i)(x+\coth L\,p_x).
\]
Restoring the actual velocity adds $-z_d\langle\tau_{ij},R_i\rangle$ to the
weighted angle differential of the interior arc $d$ at its endpoint $i$.
Summing over the subdivision points of the present genuine polar arc
and using~\eqref{loc:jump} gives
\[
 \sum_i -z_d\langle\tau_{ij},R_i\rangle
 =\coth L\sum_i q_i a_x(\sigma_i)
 =-\coth L\,q^{\mathsf T}\mathcal G q ,
\]
where for each subdivision point $i$ we take $d=ij$ to be the unique incident
arc entering the disk. If an interior arc has two leaves as endpoints, each
endpoint is counted once. Write $\mathcal G_{xy},q_{xy}$ for the matrix and vector
associated with $xy$. Together with~\eqref{loc:interpolated-form} this gives
\begin{equation}\label{loc:variation-identity}
 \sum_{d\in D}z_d\dot\beta_d
 =Q_{\mathrm{int}}
  -\sum_{y\sim x}\coth d(x,y)\,
         q_{xy}^{\mathsf T}\mathcal G_{xy}q_{xy}.
\end{equation}
An arc without subdivision points contributes zero. For $\dot s\ne0$
each $z_d=\lambda_d\dot s$ is nonzero. The component has a leaf, so
transversality and~\eqref{loc:jump} give $q_{xy}\ne0$ for at least
one genuine edge. Since $\coth d(x,y)>0$ and $\mathcal G_{xy}$ is
positive definite, the correction is strictly negative. Together
with~\eqref{loc:interpolated-form} this proves~\eqref{loc:strict-variation}.

\subsection{The kernel of the angle differential}

Consider a solution of the linearized analytic system with $\dot\beta=0$.
By~\eqref{loc:strict-variation} we have $\dot s=0$, so all vertices in the
cluster have the same velocity. The total angle at each genuine edge has
zero derivative. Lemma~\ref{lem:local} and the choice of slice for the isometry
action imply that all vertex velocities of the reduced polyhedron vanish.
Each original triangular facet is fixed by three noncollinear points, so its
normal velocity vanishes. At a leaf the normal velocity is perpendicular to
both endpoints $x,y$ of the genuine edge. The unit norm condition leaves only
the tangential component along the arc. The segment angles all have zero
derivative, so these components vanish successively starting from the initial
endpoint. The only remaining variables are the spherical velocities $V_i$
of the interior vertices and the derivatives $\dot\mu_d$ of the ratios.
Set $V_i=0$ at the leaves and denote the collection of interior velocities by $V$.

The linearized angle equations give $B_\xi V=0$.
At this stage the root is fixed and the relevant normal velocities lie in
$x^\perp$. At each vertex, equation~\eqref{loc:cycles} differs from
$B_\xi^{\mathsf T}\mu=0$ only by an invertible change of tangent frame and a
sign, since the spherical gradient of the arc length at $i$ is $-\tau_{ij}$
and $\nu_{ij}=n_i\times\tau_{ij}$. The derivative of the change-of-frame
matrix multiplies the zero vector at the base configuration. We therefore have
\begin{equation}\label{loc:linear-balance}
 B_\xi^{\mathsf T}\dot\mu+
 D^2_{\xi\xi}(\lambda\cdot B)V=0 .
\end{equation}

We compute the associated quadratic form only in directions satisfying
$B_\xi V=0$. By balance, $\lambda\cdot B$ is stationary with respect to
the interior vertices, so we may move the vertices along spherical geodesics
with initial velocities $V_i$. Differentiating $n_i\cdot n_j=\cos b_{ij}$
twice and using $\dot b_{ij}=0$ yields
\[
 \ddot b_{ij}\sin b_{ij}
 =\cos b_{ij}\bigl(|V_i|^2+|V_j|^2\bigr)-2V_i\cdot V_j .
\]
Use the common positive heights $h_i=a\cdot n_i$ chosen above.
Taking the dot product of~\eqref{loc:equilibrium} with $a$ gives the following
identity for the diagonal coefficient at an interior vertex,
\begin{equation}\label{loc:diagonal}
 \sum_{j:\,ij\in D}\lambda_{ij}\cot b_{ij}
 =\sum_{j:\,ij\in D}\frac{\lambda_{ij}h_j}{h_i\sin b_{ij}} .
\end{equation}
Taking the weighted sum and using~\eqref{loc:diagonal} gives the
vector version of the square identity~\eqref{net:squares},
\[
 D^2_{\xi\xi}(\lambda\cdot B)[V,V]
 =\sum_{ij\in D}\frac{\lambda_{ij}h_ih_j}{\sin b_{ij}}
       \left|\frac{V_i}{h_i}-\frac{V_j}{h_j}\right|^2 .
\]
Each unoriented arc occurs once. Pairing~\eqref{loc:linear-balance}
with $V$ and using $B_\xi V=0$ shows that this sum of squares vanishes.
The values $V_i/h_i$ are constant along every arc and zero at the
leaves. Hence $V=0$. It remains to solve
$B_\xi^{\mathsf T}\dot\mu=0$. At an interior vertex the space of
relations among the three tangent directions is one-dimensional, so
the three incident entries of $\dot\mu$ are a common multiple of the
corresponding entries of $\lambda$. The multipliers agree across
every shared arc since its weight is positive. Thus
$\dot\mu\in\RR\lambda$. The normalization $\dot\mu_{d_0}=0$ forces
$\dot\mu=0$. In the single-arc case both $V$ and the list of free
ratios are empty.

The linearization in the unknowns with the input angles fixed is
therefore invertible. The analytic implicit function theorem gives a
unique local solution depending real analytically on $\beta$, including
the scale $s(\beta)$.

\subsection{The scale differential and the two sides of the split}

\begin{proof}[Proof of Theorem~\ref{thm:opening}]
We determine the differential of $s$ by identifying its kernel.
Let $\delta=(\delta_J,\delta_D)$
be any angle velocity with $\dd s(\delta)=0$. Then all vertices of the split
have the same velocity, and the motion of the reduced polyhedron is determined
by the sums of $\delta_J$ along the genuine edges. The motions of the leaves
are likewise determined by the normals of the two facets incident to each
genuine edge and the associated segment angles. More explicitly, take the
motion with the same $\delta_J$ given by the local inverse of the angle map
for the reduced polyhedron and by subdivision into segments of the prescribed
lengths. Keep the interior coordinates $\xi$ constant in the moving frame
and subtract this motion from the given one. The difference vanishes at the
genuine vertices and facet normals of the reduced polyhedron, and it vanishes
at each leaf by the zero derivatives of the segment angles.
Writing $V$ for the remaining velocities of the interior vertices in the
moving spherical frame, we have
\[
 \delta_D=B_\gamma\delta_J+B_\xi V,\qquad
 \lambda^{\mathsf T}(\delta_D-B_\gamma\delta_J)=0 .
\]
Thus $\ker\dd s$ is contained in the kernel of the nonzero linear functional
on the right. It follows first that $\dd s$ is nonzero and then that the two
functionals are proportional. Take $\delta_J=0$ and $\delta_D=\lambda/|\lambda|^2$,
and let $k$ be the scale derivative in this direction. We have $k\ne0$, and the
pairing in~\eqref{loc:strict-variation} is $\sum_d\lambda_d k\,\delta_d=k$,
so $k<0$. This proves~\eqref{loc:opening-differential}.
By the implicit function theorem and the geometric description of the
zero-scale solutions above, $s=0$ is precisely the hypersurface of angle
data of nearby positively balanced subdivisions of the same type.

\stage{Convergence of ordinary realizations}
The support properties of the solutions for positive and negative scales
were established using~\eqref{loc:support-gap}. Now consider a sequence of
ordinary polyhedra converging to the same labeled model. Normalize each term
by the root and the exterior vertices as above. For each interior arc $ij$,
choose a vertex $k$ of the left cell off the great circle containing the arc.
Such a vertex exists since the cell has positive area, and $n_k\cdot w_{ij}>0$.
In the sequence of ordinary polyhedra, the corresponding facet supports the
vertex of the left cell, so $N_k\cdot(P_{A_+}-P_{A_-})\ge0$.
Since the edge direction is parallel to $N_i\times N_j$ and
$N_k\cdot\nu_{ij}>0$ persists locally, the actual displacement must be a
positive multiple of $\nu_{ij}$. Take $s$ to be the positive Klein length of
the reference edge and $\mu_d$ to be the ratios of the other edge lengths
to this length. In each triangle with three vertices of the split, first
divide the three Klein edge lengths by the longest one in that triangle.
Any subsequential limit gives a nonzero nonnegative triple satisfying the
closure equation. Since the three directions are pairwise noncollinear,
the ratios are strictly positive and unique. By~\eqref{loc:equilibrium}
they are precisely the corresponding ratios of the $\lambda$'s. Propagating
through the single component gives $\mu\to\lambda$. No propagation is needed
for a single arc. Thus the sequence eventually enters the neighborhood of
the analytic inverse, proving the asserted geometric uniqueness.

\stage{Strict shortening on the opposite side}
Let $\mathbf 1_D$ be the vector of ones in the space of interior arc
angles. Equation~\eqref{loc:opening-differential} gives $\dd s(0,\mathbf 1_D)<0$.
After shrinking the neighborhood, we can write each angle vector uniquely as
\begin{equation}\label{loc:transverse}
 (\gamma,\beta_D)=(\gamma,b^*)+\eta(0,\mathbf 1_D),
 \qquad s(\gamma,b^*)=0 .
\end{equation}
The derivative of $s$ in this direction remains negative throughout the
neighborhood, so $s>0$ if and only if $\eta<0$.
For a given $\gamma$, the reduced polyhedron and all leaves are fixed.
If $\eta>0$, the positively balanced network corresponding to $(\gamma,b^*)$
makes each interior arc strictly shorter than its upper bound.

Conversely, apply Lemma~\ref{lem:stress} at $(\gamma,b^*)$.
The leaves are the fixed anchors, the network lies in an open
hemisphere and all interior arcs have positive weights. Every free
node belongs to the support. Thus any placement with distances at most
$b_d^*$ on all interior arcs agrees with the balanced placement there.
For $\eta=0$ this proves uniqueness of the weak realization. For
$\eta<0$ each bound is strictly smaller than $b_d^*$, so the same
comparison precludes even a weak realization. This also covers an arc
with both endpoints fixed. By~\eqref{loc:transverse} these are precisely
the alternatives in part~\textup{(3)}.
\end{proof}

For later comparison, choose an angle velocity with $\dot\gamma=0$
and $\dot s=1$. Such a velocity exists by~\eqref{loc:opening-differential}.
Equations~\eqref{loc:opening-differential} and~\eqref{loc:variation-identity}
then give the normalization
\begin{equation}\label{eq:inverse-k}
 \frac1k=Q_{\mathrm{int}}-\sum_{y\sim x}\coth d(x,y)\,
                q_{xy}^{\mathsf T}\mathcal G_{xy}q_{xy}.
\end{equation}
Appendix~\ref{app:ring} evaluates~\eqref{eq:inverse-k} for a network
with an interior cycle. Proposition~\ref{prop:ring} obtains the same
coefficient by differentiating a family of convex realizations.

\begin{remark}[Restoring the suppressed nodes]\label{loc:subdivided}
Suppose that a compressed interior arc $d$ originally consisted of several
segments of positive length. Its angle bound is the sum of the segment bounds,
$\beta_d=\sum_{e\subset d}\beta_e$. On the side $\eta>0$
of~\eqref{loc:transverse}, subdivide the balanced arc in proportion to these
bounds. The actual length of each segment is $\beta_e b_d^*/\beta_d<\beta_e$.
On the side $\eta\le0$, if the segments of every chain could all be strictly
shortened, the triangle inequality for the endpoint distances would yield a
strict shortening of the compressed network, contrary to Lemma~\ref{lem:stress}.
At the critical configuration, in any weak realization the endpoint distance
of a compressed arc equals the sum of the segment bounds, which is less than
$\pi$. Thus all subdivision points lie at their prescribed distances along the
unique short arc. Distinct compressed arcs use disjoint groups of original
segments, so the linear map from segment angles to total angles has full row rank.
\end{remark}

\section{Critical spherical networks and changes of partition}\label{sec:network}

Fix a triangulation $G$ of the sphere and write $m=|E(G)|$.
Throughout this section the original angles lie in $(0,\pi)$ and the quotient
polyhedron $R$ under consideration is an ordinary polyhedron.
For a set $A$ of original labels, let $E(A)$ denote the set of original edges
with both endpoints in $A$. For disjoint sets $A,B$, let $E(A,B)$ denote the
set of original edges joining them. We give each edge of an internal network
the label of the corresponding original edge.

Theorem~\ref{thm:opening} starts from an embedded subdivision with
positive weights. A critical network initially gives us only a weak
realization, possibly with crossings. Two sets of edges matter here.
An edge is \emph{tight} if its endpoints attain their distance bound
in the chosen placement. The \emph{positive support} of an equilibrium
stress supplied by Lemma~\ref{net:restrict} consists of those tight
edges carrying positive weight. We use the latter to recover a
subdivision or to identify a transfer of labels along a common arc.

\begin{proposition}\label{prop:network}
There is a semialgebraic set $\mathcal Z_G$ of dimension at most $m-2$
in the full space of original angles such that the following assertions
hold for every admissible partition $\mathcal P$ and every ordinary quotient
polyhedron $R$ for that partition. Here and below semialgebraicity refers
to the circle coordinates of the angles.

Suppose that the internal network of each block admits a weak realization
and at least one block is critical. The set of such angle values has
dimension at most $m-1$. If the current angle vector $\beta^0$ lies outside
$\mathcal Z_G$, there is exactly one critical block $U$. On a neighborhood
of $\beta^0$ there is a smooth function $t$ with $t(\beta^0)=0$ and
$\dd t\ne0$. Take the local inverse of the angle map through the ordinary
polyhedron $R$. For $t>0$ the original partition gives a continuation state,
for $t=0$ the block $U$ is critical, and for $t<0$ the network of $U$
admits no weak realization. On the side $t<0$, one of the following two operations yields a
continuation state.
\begin{enumerate}
\item Refine $U$ into two or more blocks. As $t$ tends to zero, the
corresponding vertices of the new quotient polyhedron coalesce at the
vertex $U$ of the original quotient polyhedron.
\item Write $U=A\cup B$ and transfer $A$ to a neighboring block $T$,
substituting $B,A\cup T$ for $U,T$. The two quotient graphs are naturally
isomorphic, and along $t=0$ the quotient polyhedra coincide under this
isomorphism.
\end{enumerate}
\end{proposition}

In the refinement case the transverse coordinate $t$ measures the
slack on the coarse side. Its sign is opposite to that of the scale
$s$ in Theorem~\ref{thm:opening}. Thus $t>0$ corresponds to $s<0$,
and $t<0$ to the convex split $s>0$. In the transfer case $t$ will
be the difference of two sums of segment angles.

We begin with the positive support in the abstract disk.
Lemmas~\ref{net:disk} and~\ref{net:embedding} relate the faces it
cuts out to their spherical images. Lemma~\ref{net:dimension} bounds
the exceptional set and gives strict slack inside the subblocks.
We then prove the two alternatives separately.

\subsection{An equilibrium stress at criticality}

We use the conventions of \sect{sec:anchors}. In particular two
edges meeting only at an anchor need not belong to the same component
of the positive support.

\Needspace{7\baselineskip}
We first show that restricting the free nodes to the polygon
preserves feasibility. The same minimization yields an equilibrium
stress at a critical configuration.

\begin{lemma}\label{net:restrict}
Let $K$ be a closed convex spherical polygon in an open hemisphere or a
closed short arc. Suppose all anchors belong to $K$ and each edge has a
positive length bound $b_e$. If a strict shortening exists when the free
nodes may be placed anywhere on the sphere, one also exists with the free
nodes restricted to $K$. The same holds for weak realizations. If the
internal network is critical, some weak realization in $K$ has a nonempty
positive support on which every edge attains its bound and
\eqref{net:equilibrium} holds.
\end{lemma}

\begin{proof}
The assertion is immediate if there are no edges. Otherwise, on a finite
product of copies of $K$, take
\[
 r=\min_{(q_i)}\ \max_e\frac{\ell_e}{b_e}.
\]
Suppose $r\ge1$. In a minimizing configuration consider only the edges
attaining the maximum ratio. Their endpoint distances all lie in $(0,\pi)$,
so these distances are differentiable.

No choice of tangent velocities at the free nodes, even unrestricted
velocities on the sphere, can strictly shorten all these edges to first order.
Indeed, project each velocity orthogonally onto the closed tangent cone of
$K$ at the corresponding point. The projection residual lies in the polar
cone, and the unit tangent directions toward the neighbors belong to the
tangent cone. Thus projection can only increase the scalar products of
the velocity with these directions, preserving strict first-order shortening.
After central projection, velocities in the tangent cone of a polygon or a
segment can be realized by short line segments and then pulled back to the
sphere. The finitely many edges below the maximum ratio still have slack,
contradicting minimality.

By the theorem of the alternative for linear inequalities, there are
nonnegative weights, not all zero and positive only on edges attaining
the maximum ratio, for which the weighted sum of the differentials of
the endpoint distances vanishes. Absorbing the constants $1/b_e$ into
the weights and writing the identity at each free node gives
\eqref{net:equilibrium}. If $r>1$, any weak realization on the sphere
would strictly shorten every edge of the positive support, contrary to
Lemma~\ref{lem:stress}. If $r=1$, the same argument rules out a strict
shortening on the sphere. Together with the case $r<1$, this proves both
equivalences. In the critical case $r=1$, so the support just obtained has
the required properties.
\end{proof}

In particular, strict shortening persists under sufficiently small
continuous changes of the anchors and bounds. One may first keep the free
nodes in place on a common unit sphere, using the positive slack on the
finitely many edges, and then apply Lemma~\ref{net:restrict} to restrict
the free nodes to their respective new polar faces. To compare the spheres
of normals at different vertices, choose continuous orthonormal frames
in the corresponding positive definite tangent spaces.

\subsection{The faces cut out in the disk by the positive support}

Suppose $U$ is critical and choose a weak realization and positive support
$S$ as in Lemma~\ref{net:restrict}. In the abstract polar disk of $U$, retain
the entire boundary and all edges of $S$, and remove isolated interior nodes.
Denote the resulting plane graph by $H$. The faces of $H$ always refer to
its original abstract embedding. For now we allow the segments of its drawing
in $K_U$ to cross or coincide.

\begin{lemma}\label{net:disk}
Each interior face of $H$ is a closed disk made up of a group of original
cells and bounded by a simple cycle. The omitted edges of the internal
network correspond precisely to the original edges within these groups.
In $K_U$, the boundary of each interior face either traverses the boundary
of a convex polygon exactly once or traverses a short arc once in each
direction. We call a face of the latter kind a flat face.
\end{lemma}

\begin{proof}
Every component of the positive support meets the outer cycle, so $H$ is
connected. No edge of the outer cycle is a bridge. If an interior edge
were a bridge, the component cut off from the outer cycle by its removal
would have just one external neighbor, the other endpoint of the bridge.
The weighted average identity after central projection would force all nodes
in this component to coincide with that neighbor, contradicting positivity
of the bridge length. Thus $H$ has no bridges. Since the maximum degree is
three, $H$ has no cut vertex either. Indeed, after removal of a cut vertex,
some component would have only one edge joining it to that vertex. Hence
each face boundary is a simple cycle, and the two sides of each retained
edge belong to different faces. The original cells in an interior face are
connected across omitted edges, as one sees by taking transverse paths in
the face that avoid the original nodes. Conversely, both sides of any
omitted edge lie in the same face. Since $S$ is nonempty, there are at
least two interior faces.

Centrally project the drawing in $K_U$ to the plane, drawing the edges as
straight segments. Take a generic line avoiding all nodes. The vertices in
each open half-plane that contains any vertices induce a connected subgraph.
Indeed, if a component on that side did not meet the outer cycle, maximize
the signed height above the line on this component, taking the height to
be positive on the chosen side. The positive weighted average identity
forces the maximum to propagate along all incident edges. It could neither
leave this side nor reach the outer cycle, a contradiction. The vertices
of the convex outer cycle on the same side are already connected in cyclic
order.

If both sides are nonempty, the edges crossed by the line therefore form
a minimal edge cut. In the plane dual of $H$ they form a simple cycle.
Indeed, each face boundary has an even number of crossed edges, so the dual
edges contain a simple cycle. By the Jordan curve theorem this cycle gives
a nonempty cut of the primal graph, and minimality forces it to use all
the crossed edges. Thus each abstract face boundary is crossed at most
twice, counting geometrically coincident edges with multiplicity.

Consider the closed polygonal path traced by one face boundary. Under
orthogonal projection onto a generic line, almost every value in the
interior of the projected interval is attained exactly twice. The total
variation of the projection is therefore twice the projected width.
If the path is collinear, it follows at once that it traverses the segment
once in each direction. Otherwise, this total variation agrees with that
of the projected boundary of its convex hull. Integrating over directions
from $0$ to $\pi$, each segment contributes twice its length, so the length
of the path equals the perimeter of the convex hull.

Retain a single occurrence of each extreme point of the convex hull and
join them by straight segments in the order in which they occur. This
cannot increase the length. A shortest closed tour of points in convex
position must follow their cyclic order, since any other order has
crossing edges and uncrossing them strictly shortens the tour. Thus equality
must hold each time a subpath is replaced by a segment, and the omitted
edges run monotonically along that segment. Returning to the sphere proves
the assertion.
\end{proof}

Every interior node of $H$ has degree two or three. At a node of degree two
the rays are opposite and the weights equal by \eqref{net:equilibrium}.
Thus a chain passing successively through interior nodes of degree two
advances strictly along a straight line under central projection. It cannot
reverse direction, close up, or revisit an endpoint. On the sphere the
whole chain lies in an open semicircle of a single great circle. The sum
of its original angles is the distance between its endpoints and is strictly
less than $\pi$. We call a maximal such chain a straight chain and allow
it to consist of a single edge.

\Needspace{7\baselineskip}
Lemma~\ref{net:disk} controls each face separately. We now show that
in the absence of flat faces the drawing is injective on the entire disk.

\begin{lemma}\label{net:embedding}
If $H$ has no flat face, its drawing gives an edge-to-edge convex
subdivision of $K_U$. After suppression of the subdivision points of
degree two, the rays at each trivalent interior node are pairwise
noncollinear, and every interior arc reaching the outer cycle meets it
transversely in the relative interior of a genuine edge. Replacing $U$
by the subblocks corresponding to the interior faces gives an admissible
partition.
\end{lemma}

\begin{proof}
If two rays at a trivalent interior node had the same direction, the face
between them would retrace its path, contrary to Lemma~\ref{net:disk}.
Two opposite rays would force all three to be collinear by positivity of
the equilibrium weights, which is also impossible. Hence the three angular
gaps between the rays are all less than $\pi$. An interior edge reaching
the outer cycle must end at an original triangle with exactly two labels
in $U$. Such an anchor lies in the relative interior of a genuine edge
because the angles of all segments of the outer cycle are positive.
An interior edge running along the outer cycle would again cause a face
to retrace its path. Thus it meets the cycle transversely from the inside.
No interior arc meets a genuine corner.

Orient the abstract disk and its interior faces consistently so that
the outer cycle maps positively onto $\partial K_U$. At a trivalent
interior node each convex face occupies the angular gap of size less
than $\pi$. The three gaps fill a full turn, so the three faces have
the same orientation sign. At a leaf on the outer cycle both incident
faces have positive sign by transversality and the order on the outer cycle.
The same pair of faces lies on either side throughout a straight chain.
Since every component of the positive support reaches the outer cycle,
the orientation propagates to all faces. Extend the boundary maps over
the faces onto their respective closed convex polygons, for instance by
triangulating each from an interior point. The sectors fill a full turn
at each interior point and the corresponding inward sector at the outer
cycle, giving a local homeomorphism. The oriented contributions on opposite
sides of the interior edges cancel, and the winding number of the outer
cycle is one. Thus a generic interior point has just one preimage. If two
distinct interior points had the same image, the local homeomorphism would
give multiple preimages for generic interior points. Nor can an interior
point map to the boundary. Hence the map of the whole disk is a homeomorphism.

Two faces of the subdivision have convex intersection and disjoint interiors,
so their common edges can form only a single segment. The intersection of
each face with an old genuine edge is likewise connected. In the old partition
$U$ shares at most one arc with any exterior block. Consequently, after
refinement the common edges of each pair of blocks still form a single
segment or are absent. At a trivalent node three distinct blocks meet,
and any two of them share an edge. After suppressing the subdivision points
of degree two, no pair of blocks can have two edges between them, and each
trivalent node gives a triangle with three distinct blocks. If two trivalent
nodes corresponded to the same three blocks, uniqueness of the common edge
of each pair would force all three edges to join these two nodes. This
would be the entire connected graph, with only three faces, whereas the
original quotient graph has at least four vertices. Together with the
closed disk and connectivity assertions of Lemma~\ref{net:disk}, this
proves admissibility of the refinement.
\end{proof}

\subsection{Dimension of the critical angle set and slack within the subblocks}

We estimate dimensions in the full $m$-dimensional space of original angles.
Fix the discrete data, including the partition, the positive support, and
the order of the segments corresponding to the original edges. For
$e\in E(U)$, the original exterior dihedral angle $\beta_e$ enters neither
the quotient angles nor the positions of the anchors on the boundary of
$K_U$. Once the remaining original angles are fixed, there are only finitely
many ordinary quotient polyhedra up to isometry, and all anchors are
determined on each representative.

All the conditions used here are semialgebraic in the circle coordinates
of the angles. For instance, in \eqref{net:equilibrium} we require positive
weights only on edges attaining their bounds, where $\ell_e=\beta_e$
and the sine is given by the positive square root. Ordering nodes along
oriented short arcs, specifying that a face is collinear, and recording
the directions of its segments require only scalar products, orientations,
and finitely many rotations of the circle. Strict shortening and weak
realization can be expressed by inequalities between scalar products
of unit vectors. We apply~\eqref{eq:forget} only to these angle
sets. The auxiliary minimization in Lemma~\ref{net:restrict} plays
no role in their semialgebraicity.

\Needspace{7\baselineskip}
The dimension estimate must also account for the constraints inside
each subblock once the nodes of the positive support have been fixed.

\begin{lemma}\label{net:dimension}
The set of angle values for which at least one block is critical has
dimension at most $m-1$. Outside a semialgebraic set of dimension at most
$m-2$, if all blocks admit weak realizations and some block is critical,
the following assertions hold.
\begin{enumerate}
\item The critical block is unique, and its positive support has just one
component.
\item If $H$ has a flat face, all positive-weight edges lie on the boundary
of that face and run in the same direction along the short arc as one
traverses the boundary.
\item Once all nodes of the positive support are fixed, the internal network
of the subblock corresponding to each interior face admits a strict
shortening. The free nodes may be restricted to the corresponding convex
polygon or, for a flat face, to the corresponding closed short arc.
\end{enumerate}
\end{lemma}

\begin{proof}
Choose any positive-weight edge and omit its original angle. Fix the
other original angles and choose one of the finitely many quotient
polyhedra. Lemma~\ref{lem:stress} recovers the omitted angle and all
nodes of the support. Thus criticality imposes at least one condition.
If the positive support has two components, omit one angle from each.
The equilibrium equations do not couple them at any free node, so the
two angles can be recovered separately with the same anchors. If two
blocks of the same quotient polyhedron are critical, one can again omit
one angle from each, since the original angles internal to either block
play no part in locating the nodes of either outer cycle.

Suppose an interior face $F$ is flat. Its boundary contains at least one
positive-weight edge, since otherwise the face would occupy the entire
disk bounded by the outer cycle. Summing signed increments of arc length
along its boundary gives
\begin{equation}\label{net:flat}
 \sum_{e\subset\partial F}\epsilon_e\beta_e=0,
 \qquad \epsilon_e\in\{-1,1\}.
\end{equation}
The sum includes the original segments on the outer cycle. The abstract
boundary is simple, so each edge occurs at most once. If some positive-weight
edge lies outside $\partial F$, omit the angles of two positive-weight
edges, one on the boundary and one off it. Recover the former angle from
\eqref{net:flat} and the latter from Lemma~\ref{lem:stress}. If all
positive-weight edges lie on $\partial F$ but two have opposite signs,
omit their two angles. For the same quotient polyhedron and the same
choice of signs, the increments in these two angles between any two
candidate solutions must be equal. If nonzero, take for $Q$ in
\eqref{net:trace} the solution in which both angles are larger. The
right-hand side would be strictly negative. Thus both angles can again
be recovered.

Finally, consider the subblock $A$ corresponding to an interior face.
Its internal network consists precisely of the omitted edges with both
endpoints in $A$. The anchors lie either on the original outer cycle
or on straight chains of the support. Indeed, at an interior node of
degree two the omitted third edge belongs to the subblock on one side
of the chain, while the three sectors at a trivalent interior node belong
to three different subblocks. Thus, once the nodes of the outer cycle
and the positive support have been fixed, the free nodes of the subblocks
can be chosen independently. Restricting the original weak realization
gives a weak realization of the subnetwork. Even if its free nodes lie
outside the face, Lemma~\ref{net:restrict} allows them to be placed in
the corresponding convex polygon or closed short arc.

If a subnetwork admits no strict shortening, it too has a nonempty
positive support. Omit one angle from the original support and one from
the support of the subnetwork. First recover the omitted angle of the
original support, without using any angle on $E(A)$. Then
\eqref{net:trace} fixes all nodes of the original support. The anchors
of the subnetwork are now determined, so Lemma~\ref{lem:stress}
recovers the second angle. In every case~\eqref{eq:forget} gives
codimension at least two for the specified discrete data. Taking the
finite union proves the lemma.
\end{proof}

Thus, once the positions of the positive-weight edges are fixed, one can
choose new realizations of the subnetworks so that the endpoint distance
of every omitted edge is strictly below its bound. By \eqref{net:trace},
each edge of any positive support for this same critical problem must
attain its bound in every weak realization. The new choice therefore
also rules out any other positive support using an omitted edge.

\begin{remark}[Tight edges and positive support]
Take arclength coordinates $a<u<b<c$ on a short arc. Place the free
node of a three-leaf star at $u$, with anchors $a,b,c$ and bounds
$u-a,b-u,c-u$. All three edges are tight. The weights $(2,1,1)$
give a positive equilibrium even though two rays coincide. The
weights $(1,1,0)$ also give an equilibrium, and the third edge
remains forced to be tight. Indeed, the first two bounds sum to
$b-a$, and the first and third sum to $c-a$. These are two
independent conditions on the bounds.
\end{remark}

\subsection{Refinement at a critical configuration without flat faces}

We now prove the two local assertions of Proposition~\ref{prop:network}.
Let $\mathcal Z_G$ be the union of the exceptional sets of
Lemma~\ref{net:dimension} over all admissible partitions.
First suppose that $\beta^0\notin\mathcal Z_G$ and $H$ has no flat face.
By Lemma~\ref{net:embedding}, subdividing $U$ into the subblocks associated
with the interior faces gives an admissible refinement $\mathcal P'$.
Compress each straight chain to a single interior arc. Denote the set of
these arcs by $D$ and the remaining edges of the refined quotient graph
by $J$. For $d\in D$, let $C_d$ be the corresponding chain of original
edges and put
\[
 g_d=\sum_{e\in C_d}\beta_e .
\]
At the critical configuration $g_d$ is the length of the corresponding arc.
All segments of a straight chain carry the same weight $\lambda_d>0$, and
\eqref{net:equilibrium} continues to hold at the trivalent interior nodes
after compression.

These arcs form one component under adjacency at interior nodes, possibly
consisting of a single arc. The rays at a trivalent interior node are
pairwise noncollinear, so the ratios of the equilibrium weights there are
unique. A common set of positive weights realizes these ratios consistently
at all nodes. Choose a reference interior arc and normalize its weight
to one. On the outer cycle retain only the genuine corners and the
subdivision points at which an interior arc meets the cycle transversely.
Subdivide the same genuine edges of the exterior polar faces accordingly.
For the moment, omit the points of degree two arising solely from original
labels in other blocks. The subdivision thus satisfies the geometric
hypotheses of Theorem~\ref{thm:opening}.

To check that the direction of splitting agrees with the orientation of
the subdivision, move the genuine vertex corresponding to $U$ to the
Klein origin. At a leaf $n$ on the outer cycle, let $\tau$ be the unit
tangent directed from the leaf into the interior arc, and let $v$ be
the Klein position vector of the other endpoint of the corresponding
genuine edge. Since $K_U$ lies on the side $q\cdot v\le0$, transversality
gives $\tau\cdot v<0$. The difference of the leading terms of the splitting
displacements, from the cell on the right of the arc to the cell on its
left, is $\lambda_d(n\times\tau)$. Hence
\[
 n\cdot\bigl((\lambda_d n\times\tau)\times v\bigr)
       =-\lambda_d\,\tau\cdot v>0 .
\]
At a trivalent interior node, the three corresponding displacement
differences are obtained by rotating the equilibrium vectors through
a right angle and close up in the positive order on the disk. This is
precisely the side of positive scale in Theorem~\ref{thm:opening}.

For the edges in $J$, sum the original segment angles separately for
each quotient edge. Denote the resulting vector by $g_J$ and put $g_D=(g_d)_{d\in D}$.
Here $g_J$ is precisely the vector $\gamma$ of Theorem~\ref{thm:opening}.
A further summation of the entries belonging to the same unsubdivided
genuine arc gives the quotient angles of the original partition in
\eqref{eq:groupangle}. Theorem~\ref{thm:opening} gives the signed
scale $s=s(g_J,g_D)$. The groups of original angles defining these
sums are nonempty and pairwise disjoint. To compare $s$ with the
coordinate $t$ of Proposition~\ref{prop:network}, increase each
$g_d$ at unit speed while fixing $g_J$. Use the direction
\[
 w_e=
 \begin{cases}
  1/|C_d|,& e\in C_d,\ d\in D,\\
  0,& e\notin S .
 \end{cases}
\]
By~\eqref{loc:opening-differential},
\begin{equation}\label{net:side}
 \dd s(w)=k\sum_{d\in D}\lambda_d<0 .
\end{equation}
Shrink the neighborhood so that the derivative of $s$ along $w$ is
everywhere negative. By the implicit function theorem, each point near
$\beta^0$ can be written uniquely as
\begin{equation}\label{net:coordinate}
 \beta=\beta^*+t w,\qquad s(\beta^*)=0 .
\end{equation}
Here $t$ is smooth with $\dd t(w)=1$. It equals the coordinate
$\eta$ in~\eqref{loc:transverse}, and $\beta^*$ varies with $\beta$.
Thus $s$ and $t$ have opposite signs off the hypersurface. The line
in~\eqref{net:coordinate} compares bounds for fixed exterior data.
The actual angle path is free to meet the hypersurface tangentially.

At $\beta^*$ the local inverse gives a positively balanced subdivision.
Reinsert all suppressed nodes at the partial sums prescribed by
$\beta^*$, as in Remark~\ref{loc:subdivided}. All edges of $S$ now
attain their bounds. The sums along the genuine arcs give the coarse
quotient angles. By Lemma~\ref{lem:local} the reduced polyhedron in
this construction is on the chosen branch through $R$.
Since $w$ is supported on $S$, the coarse quotient and all the
anchors on its outer cycle are identical at $\beta$ and $\beta^*$.
Lemma~\ref{net:dimension} gives strict slack on every omitted edge at
$\beta^0$. By continuity of the marked subdivision this slack persists
at nearby points $\beta^*$.

For $t>0$, simply retain the entire drawing at $\beta^*$, since the
bound on every original edge of positive weight strictly increases.
For $t=0$, equation~\eqref{net:trace} precludes strict shortening.
For $t<0$, any weak realization of the original block would strictly
shorten every positive-weight edge at $\beta^*$, again contradicting
\eqref{net:trace}.

On the side $t<0$, equation~\eqref{net:side} gives $s>0$, so the
refined quotient graph has an ordinary realization. We must still show
that it yields a continuation state. As $s\downarrow0$, in continuous
orthonormal frames the ordered facet normals show that the polar face
of each split vertex converges to the corresponding subface of positive
area. Along each new genuine arc, the subdivision points prescribed by
the original angles converge to the corresponding positions on the
original straight chain. For an exterior block, several adjacent genuine
arcs may concatenate into a single arc in the limit, but the original
labeled subdivision points are still determined by the same oriented
partial sums. Hence the anchors of every new block and every exterior
block converge continuously to positions at which positive slack is
available. By the continuity observation following
Lemma~\ref{net:restrict}, all the internal networks still admit simultaneous
strict shortening. This proves part~\textup{(1)} of
Proposition~\ref{prop:network} in the absence of flat faces.

\subsection{Transfer along a common arc in the presence of a flat face}

Finally, suppose $H$ has a flat face corresponding to a subblock $A$.
By Lemma~\ref{net:dimension}, every positive-weight edge is incident to
$A$. At a trivalent interior node the three sectors would belong to
three different faces, so some positive-weight edge would not be incident
to $A$, a contradiction. The positive support has just one component,
and a chain through nodes of degree two cannot close up. The support is
therefore a single straight chain $Y$ joining two anchors on the outer
cycle. It cuts the abstract disk into two blocks $A,B$. The rest of the
boundary of the flat face $A$ is an outer arc $X$. Since adjacent edges
at a genuine corner are noncollinear, $X$ lies on a single genuine edge
of $K_U$. Denote the block on the other side of this genuine edge by $T$.

\begin{figure}[htbp]
\centering
\begin{tikzpicture}[x=1cm,y=1cm,line join=round,line cap=round,font=\small]
 \foreach \k/\s in {0/0,1/5.0,2/10.0}{
   \begin{scope}[xshift=\s cm]
    \fill[teal!9] (-2.04,0) rectangle (2.04,-1.32);
    \fill[ink!6] (-2.04,0) rectangle (2.04,1.32);
    \coordinate(p)at(-1.13,0); \coordinate(q)at(1.13,0);
    \draw[ink,line width=.8pt](-2.04,0)--(p) (q)--(2.04,0);
    \ifnum\k=0
     \fill[copper!14](p)--(-.38,-.68)--(.47,-.59)--(q)--cycle;
     \draw[teal,dashed,line width=.95pt](p)--(-.38,-.68)--(.47,-.59)--(q);
     \draw[ink,line width=.8pt](p)--(q);
     \node at (0,-.30) {$A$};
     \node at (0,.88) {$T$};
     \node at (0,-1.05) {$B$};
     \node[above] at (0,0) {$X$};
     \node[teal] at (-.93,-.66) {$Y$};
     \node at (0,-1.68) {$c>d$};
    \else\ifnum\k=1
     \draw[copper,line width=1.2pt](p)--(q);
     \node[above] at (0,0) {$X=Y$};
     \node at (0,.88) {$T$};
     \node at (0,-.88) {$B$};
     \node at (0,-1.68) {$c=d$};
    \else
     \fill[copper!14](p)--(-.38,.68)--(.47,.59)--(q)--cycle;
     \draw[teal,dashed,line width=.95pt](p)--(-.38,.68)--(.47,.59)--(q);
     \draw[ink,line width=.8pt](p)--(q);
     \node at (0,.30) {$A$};
     \node at (0,1.05) {$T$};
     \node at (0,-.88) {$B$};
     \node[below] at (0,0) {$Y$};
     \node[teal] at (-.94,.65) {$X$};
     \node at (0,-1.68) {$c<d$};
    \fi\fi
    \fill[copper](p)circle(1.5pt) (q)circle(1.5pt);
    \node[above left] at (p) {$p$}; \node[above right] at (q) {$q$};
   \end{scope}
 }
\end{tikzpicture}
\caption{Transfer along the common arc. For $c>d$ the blocks are
$A\cup B$ and $T$. At $c=d$ the chains $X$ and $Y$ coincide, with
their segment labels recorded separately. For $c<d$ the blocks are
$B$ and $A\cup T$. The solid line is the common arc, and the dashed
chain is internal to a block. The outer panels show combinatorial
order only. For strict shortening the dashed chain may lie on the solid line.}
\label{fig:transfer}
\end{figure}
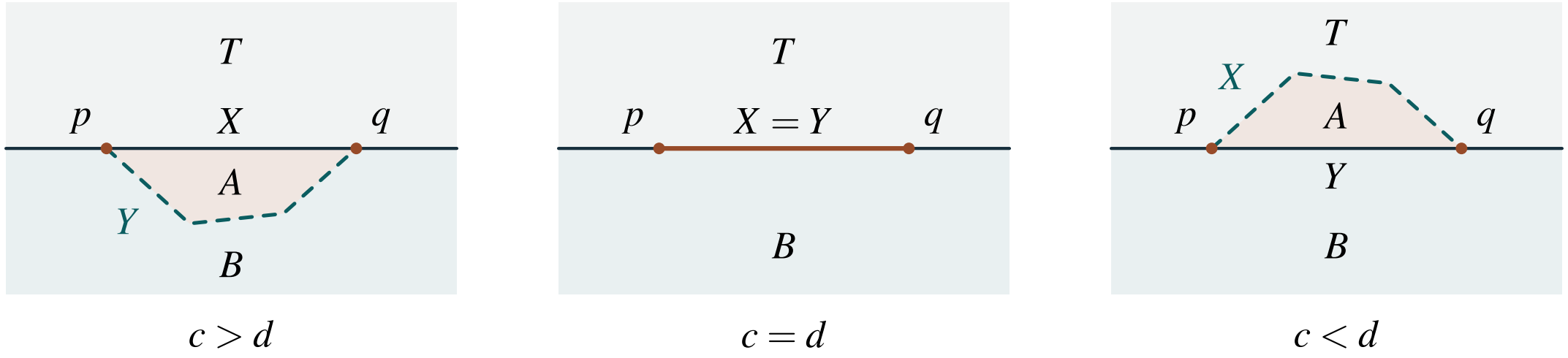

Write $p,q$ for the common endpoints of $X,Y$ and choose the direction
from $p$ to $q$. Both endpoints are in the relative interior of the
genuine edge, and each corresponds to an original triangle with block
labels $A,B,T$. All exterior neighbors of $A$ in the original graph
belong to $B$ or $T$, and
\[
 Y=E(A,B),\qquad X=E(A,T)
\]
with the order induced by the polar graph. The chain $Y$ advances
monotonically along a short arc on the sphere, so its image coincides
pointwise with that of $X$. Write
\[
 c=b(A,B),\qquad d=b(A,T).
\]
At the critical configuration $0<c=d<\pi$. The sequence of segments
of the entire genuine polar edge $UT$ is $L\,X\,M$, where $L,M$ are
both nonempty sequences of $BT$ segments. Indeed, there is a $BT$ edge
at each junction, and the part of the outer cycle outside $X$ belongs
to $B$. Figure~\ref{fig:transfer} illustrates the roles of the two chains
on either side of the critical configuration.

Substitute $B,C=A\cup T$ for $U=A\cup B,T$. The new block $C$ is obtained
by gluing two closed disks along the nontrivial closed boundary arc $X$.
It too is a closed disk, and its original labels induce a connected graph.
The only change to the block boundaries is to replace $L\,X\,M$ by
$L\,Y\,M$. Both junctions $p,q$ are subdivision points of degree two
on the old and new boundaries. After these points of degree two are
suppressed, the trivalent nodes and their cyclic orders are unchanged.
Thus the new partition is admissible, and the quotient graphs are
isomorphic under $U\mapsto B$, $T\mapsto C$. The only quotient angle
that may change satisfies
\[
 \gamma_{BC}-\gamma_{UT}=c-d .
\]
Consequently, the same ordinary quotient polyhedron serves on $c=d$,
and in a neighborhood we take the respective local inverses of the
angle map through it.

To compare anchors in the two partitions, always measure arc length
from the same original triangle $p$. The positive boundary orientations
of the two neighboring polar faces are opposite on their common arc,
so measuring from zero separately in these two orientations would not
give the desired identification. At the critical configuration, on $Y$
the positions of the $AAB,ABB$ triangles are determined by the oriented
partial sums of the original angles of the $AB$ segments. On $X$ the
positions of the $AAT,ATT$ triangles are determined by the oriented
partial sums for $AT$. Under the transfer, the first sequence changes
from free nodes on the old internal chain to subdivision points on a
genuine arc. The second sequence changes from subdivision points on a
genuine arc to free nodes on the new internal chain. As anchors of the
respective subnetworks, both sequences retain their original critical
positions. Coincidences between points of the two sequences do not
affect this identification.

By Lemma~\ref{net:dimension}, the internal network of $A$ admits a strict
shortening on the closed short arc $pq$. One may also send a point $x$
on the sphere directly to the point whose arc length coordinate,
measured from $p$, is
\[
 \min\{d,d_{\mathbb S^2}(p,x)\}.
\]
This map is nonexpanding by the triangle inequality
and fixes the short arc pointwise. The internal network of $B$ already
admits a strict shortening in $K_U$, and $T$ and the other old blocks
likewise have positive slack.

In the original partition, if $U$ admits a strict shortening, applying
the triangle inequality between $p,q$ along the internal chain $Y$ gives $c>d$.
For $c<d$ even a weak realization
is impossible. Conversely, near the critical value, if $c>d$ place the
original segments of $Y$ successively along the arc of length $d$ traced
by $X$, giving each segment $d/c$ times its prescribed bound. Every segment
is then strictly shortened. In the new partition the chains exchange
roles. If $d>c$, use the arc of length $c$ traced by $Y$ and place the
segments of $X$ successively on it, with lengths $c/d$ times their bounds.

In both placements every subdivision point approaches the critical
position specified above as the parameters approach the critical values.
The free nodes of $A$ can be transferred to the current arc by their
relative arc lengths on the critical arc. Under the quotient graph
isomorphism the polar faces of $B$ and $C$ approach $K_U$ and $K_T$,
respectively, and the remaining original segments concatenate in the
same order. Thus the internal networks of $B,T$ and the other blocks
still admit strict shortening. This gives the required continuation
states on both sides. Set $t=c-d$. Since the two groups of original
edges are nonempty and disjoint, $\dd t\ne0$. On $t=0$ the endpoint
distance conditions on the chains allow only weak realizations for
both merged blocks. Both partitions contain a nonsingleton block.
The transfer requires the quotient polyhedra to agree under the indicated
isomorphism, without requiring the original labels of $A$ to correspond
to the same genuine vertex on both sides.

This proves part~\textup{(2)} and completes the proof of
Proposition~\ref{prop:network}.

For either operation, continuation depends only on the signs of $t$
on the two adjacent open intervals. Equal signs retain the incoming
partition and opposite signs select the adjacent partition. Only
limiting data are needed at the critical time itself.

\section{Collapse of the quotient polyhedron at finite points}\label{sec:collapse}

In \sect{sec:network} a critical network determined a change of
partition. Here we start at the other end, with ordinary quotient
polyhedra whose vertices coalesce. To continue past the collapse we
need to recover both the splitting model and the branch on which
the polyhedra approach it.

We do this in two steps. Lemma~\ref{lem:finite-rank} bounds the
dimension of the limiting angle data and singles out the collapses
that can occur in codimension one. Proposition~\ref{prop:collapse}
then restores the original labels. It identifies the incoming
partition as the refinement in Proposition~\ref{prop:network}
and recovers strict feasibility inside its blocks.

\subsection{The dimension of the set of finite degenerations}

We first work with a fixed simple triangulation $H$ of the sphere, with
$m'$ edges and angle vector $\gamma$. Consider a sequence of ordinary
polyhedra with graph $H$ for which both the labeled positions and the
angles converge. Suppose that the limiting convex hull $R_0$ is
full-dimensional and lies entirely in the open ball, and that all the
$\gamma_e$ have positive limits. Since all limiting supporting planes
pass through points of the open ball, adjacent normals cannot be opposite,
as the convex hull would then lie in a plane. Thus all limiting angles
belong to $(0,\pi)$. We also write $\gamma$ for the limiting vector.

A \emph{cluster} is the set of all labels converging to the same
genuine vertex of $R_0$, provided there are at least two such labels.
A \emph{finite degeneration} occurs if some labels coincide in the
limit or some label ceases to be a genuine vertex.

\Needspace{7\baselineskip}
The dimension count must allow several clusters and several scales
of collapse within a cluster. We estimate the dimension in angle
space. Neither the relative rates of collapse nor the auxiliary
equilibrium stresses need to be determined by these angles.

\begin{lemma}\label{lem:finite-rank}
The limiting angle vectors of finite degenerations lie in a
semialgebraic set of dimension at most $m'-1$. Outside a semialgebraic
set of dimension at most $m'-2$, every finite degeneration has the
following properties, after passage to a subsequence.
\begin{enumerate}
 \item There is exactly one cluster, at a vertex $x$. The other labels
 give distinct genuine vertices.
 \item The old polar cells at $x$ form an embedded convex subdivision
 of $K_x$ satisfying the hypotheses of Theorem~\ref{thm:opening}.
 All collapsing edges have positive limiting length ratios when
 normalized by the longest one. These ratios give the equilibrium
 weights up to a common factor.
\end{enumerate}
\end{lemma}

\begin{proof}
The noncollapsing edges supply the first fixed normals. We then
recover one angle from each group of positive weights, successively
fixing the normals needed for the next group.

\stage{The genuine boundary}
By angle addition in cross sections, an edge of positive angle whose
endpoints have distinct limits lies on a genuine edge in the limit.
No label can lie in the relative interior of a genuine facet, since then
the set of all labels at that position would have no edge to the outside.
All three sides of a nondegenerate limiting triangle lie on genuine edges.
Thus its three vertices are genuine extreme points, and the triangle is
itself a genuine triangular facet. Radial projection from a common interior
point to the sphere of directions shows that the interior of every genuine
facet must be covered by nondegenerate limiting triangles. Two triangles
whose interiors overlapped in the limit would already overlap before the
limit. Hence each genuine facet comes from exactly one nondegenerate triangle.

There is at least one cluster. Otherwise, if there are labels in the
relative interior of a genuine edge, removal of the two labels at its
endpoints disconnects those interior labels from the rest of $H$.
This contradicts three-connectivity. Every cluster $U$ induces a
connected subgraph. Choose an affine functional exposing its limiting
vertex $x$ and a level separating $U$ from all the other labels.
On a sufficiently late polyhedron perturb the functional to have
distinct vertex values while keeping this separation. From every
nonmaximal vertex an incident edge leads to a higher value. Starting
in $U$ one reaches the same maximum without leaving $U$.

\stage{Initial anchors}
Let $D$ be the union of the sets of edges internal to the clusters and
$J=E(H)\setminus D$. The preceding argument shows that $D$ meets
every cluster. Labels in the interior of a genuine edge are still
allowed. Even an edge collapsing to a point in the interior of such
an edge belongs to $J$.

Record the incidences of the limiting hull, the order and coincidences
of the labels on its edges, and the ordered list of old edges in a
transverse section of each interval between successive distinct
positions. By Lemma~\ref{lem:section}, $\gamma_J$ determines all the
genuine angles. Hence there are only finitely many possible reduced
polyhedra $R_0$ up to marked isometry, by \sect{sec:dimension}.
Choose a representative of each. An old triangle having two distinct
limiting points contains a side with distinct limiting endpoints.
Its limiting normal is determined in the fan of that side by the
ordered partial sums of the angles in the transverse section.
In particular, this determination uses no position coordinate of a
label along a genuine edge.

\stage{One round of normalization}
Work separately at each cluster $U$ and move its genuine vertex $x$
to the Klein origin. Write $n_f\in K_x$ for the limiting normal of an
old triangle incident to the cluster. The endpoints of a polar edge
dual to an edge within $U$ are of two kinds. A triangle with exactly two
labels in $U$ gives a fixed normal by the preceding argument. A triangle with all three
labels in $U$ is initially free.

Divide the Klein lengths of the edges in $U$ by their maximum.
Pass to a subsequence on which the ratios converge to $z_e\ge0$,
with at least one $z_e=1$. At each free triangle $f$ we have
\begin{equation}\label{eq:collapse-stress}
        \sum_{e=fg} z_e\,
          \frac{n_g-\cos\gamma_e\,n_f}{\sin\gamma_e}=0 .
\end{equation}
Here $e=fg$ denotes a polar edge. To see the identity, sum the three
oriented edge displacements of the triangle and rotate them outwards
through a right angle in its Euclidean plane. The result is the
closure relation for its unit conormals weighted by the edge lengths.
At the Klein origin the metric is Euclidean and the limiting angles
belong to $(0,\pi)$. Thus the conormals converge to the vectors in
\eqref{eq:collapse-stress}, even when the leading displacements span
only a line.

Group the edges with $z_e>0$ by adjacency at free nodes as in
\sect{sec:anchors}. At a free node all incident positive weights
belong to one group. At a fixed node no equilibrium equation is
required. Each group therefore satisfies the hypotheses of
Lemma~\ref{lem:stress} in the open hemisphere containing $K_x$.
For fixed anchors, the angles of all but one edge in the group
determine both the missing angle and all its endpoint normals.
This includes a single edge with both ends fixed.

\stage{Successive scales}
Remove the positive-weight edges and fix every node incident to one
of them. If edges remain, normalize by the largest remaining length
and pass to a further subsequence. At the start of each round,
\emph{a triangle whose normal is still free retains all three edges}.
Indeed, removal of even one incident edge would have fixed its
normal. We can therefore divide the full closure relation of this
triangle by the new scale before taking the limit. At fixed nodes
no equation is required. This proves~\eqref{eq:collapse-stress} at
every free node in every round. At least one edge is removed in each
round, so the procedure terminates.

\stage{Finite fibers in angle space}
The order of recovery matters. Fix the discrete boundary data and
the ordered rounds and groups at every cluster. Denote this record
by $\mathcal D$, and let $\mathcal A_{\mathcal D}$ be the corresponding
set of limiting angle vectors. List the groups $S_1,\ldots,S_g$ in
any order respecting the rounds at each cluster. Forget one angle
from each group, say the angle at $e_j\in S_j$, and put
$I=\{e_1,\ldots,e_g\}$. We claim that
\begin{equation}\label{eq:finite-fiber}
 \pi_I|_{\mathcal A_{\mathcal D}}\ \text{has finite fibers},
 \qquad \dim\mathcal A_{\mathcal D}\le m'-g .
\end{equation}
Fix the retained angles. They determine $\gamma_J$, hence finitely
many possibilities for $R_0$ and the initial anchors. For each such
choice, proceed in the order of the list. When we reach $S_j$, its
anchors are initial anchors or nodes already fixed in earlier rounds.
Two groups in the same round share no free node. All angles in $S_j$
except $\gamma_{e_j}$ are known. Lemma~\ref{lem:stress} determines
that last angle together with the normals needed in subsequent rounds.
Thus each initial choice gives at most one completion of the angle
vector, regardless of the relative rates of collapse.

For the dimension assertion, use one joint semialgebraic closure of
the data before taking limits. Include Klein positions, unit normals,
angle pairs and, for each prescribed round, the ratios to the largest
length in its prescribed remaining set. These ratios are defined on
the approximating polyhedra, where every denominator is positive.
A change of frame sending $x$ to the origin can be chosen
semialgebraically in $x$, for instance by a Lorentz boost. One can
include the limiting configuration as a parameter and impose equality
with the position limit after taking the closure. The order data and
the zero and positive ratios select semialgebraic subsets of this
closure. Projection gives $\mathcal A_{\mathcal D}$, so
\eqref{eq:forget} applies. There are finitely many records.

Every degeneration has $g\ge1$. Two clusters, two first-round groups
in the same cluster, or any nonempty second round already give
$g\ge2$. Thus outside a set of dimension at most $m'-2$ there is just
one cluster and all its internal edges have positive first-round
weights in a single group.

\stage{Flat polar cells}
At any old label the limiting normals lie in an open hemisphere.
Indeed, the direction from the limiting position to an interior
point of $R_0$ has strictly negative pairing with every supporting
normal there.
If the polar cell of a label $v$ has zero area, its vertices lie on
a short great-circle arc. Summing signed arclength increments around
its boundary gives
\begin{equation}\label{eq:flat-star}
                  \sum_{e\ni v}\epsilon_e\gamma_e=0,\qquad
                   \epsilon_e\in\{-1,1\}.
\end{equation}
In particular this happens at any label in the relative interior
of a genuine edge. If $v$ is outside the unique cluster, its star
is disjoint from $D$. Omit one angle of the star and one angle
of $D$. Recover the first from~\eqref{eq:flat-star} and then the
second by the first-round argument. This removes another set of
codimension at least two and excludes, in particular, all labels in
the interiors of genuine edges.

Now suppose $v$ belongs to the cluster. With $x$ at the origin,
the limiting direction of any edge leaving the cluster at $v$ is
orthogonal to the two distinct normals at its sides. It is therefore
perpendicular to the plane of the same great circle. The tangent cone
at $x$ contains no line, and a ray from $x$ contains at most one other
extreme point. All other genuine vertices now have just one label.
Thus $v$ has at most one neighbor outside the cluster. Since the degree
of $v$ is at least three, two cyclically consecutive neighbors $i,j$
are in the cluster. The triangulation contains the edge $ij$.
This edge has positive weight and is absent from~\eqref{eq:flat-star}.
Omit one star angle and $\gamma_{ij}$. The signed sum first recovers
the star angle. The single group then recovers $\gamma_{ij}$.
For each of the finitely many choices of signs and edges the
projection forgetting these two angles has finite fibers.

\stage{Recovering the subdivision of the polar face}
All labeled polar cells now retain positive area. Take the ordinary
Euclidean polar body in a frame with a fixed ball centered at the origin
inside all the polyhedra. The point $p_i$ corresponds to the facet
$p_i\cdot y=1$ of the polar body. The vectors $y_f$ of the old supporting
planes are uniformly bounded and in the limit represent supporting planes
passing through points of the open ball. By positivity of the angles,
adjacent polar vertices have distinct limits. The limiting polygon
of each polar facet has positive area, since its projective image
is the corresponding spherical cell. Each limiting side lies on a
supporting line of the polygon. The mean of the vertices lies
strictly inside, for equality in a supporting inequality at the mean
would force equality at every vertex. Triangulate the approximating
facets from these means. Every fan triangle thus has a nondegenerate
limit, including those incident to collinear boundary segments.

Projecting from the origin inside the polar body onto the sphere of
directions gives a sequence of homeomorphisms from a fixed abstract
triangulated sphere to the unit sphere. They converge uniformly, and the
limit is surjective with connected fibers. Indeed, if a fiber were contained
in the union of two disjoint open sets and met both, the complement of
their union would be compact and its image a positive distance from the
target point. For all sufficiently late homeomorphisms, the connected
preimage of a small ball about that point would then be contained in
the two open sets and meet both, a contradiction. Nondegeneracy of the
triangles in the fans makes every fiber finite, so the limit is again
a homeomorphism. This gives an edge-to-edge convex subdivision of each
genuine polar face.

The interior nodes are trivalent. If two rays were opposite, positivity
of the equilibrium weights would force the third to be collinear as well,
contradicting the absence of backtracking within a face. Interior arcs
at boundary subdivision points must meet the boundary transversely.
Genuine corners already have degree at least three and cannot have an
additional incident interior arc. Thus the subdivision satisfies the
local hypotheses of Theorem~\ref{thm:opening}. At a noncollinear trivalent
node the equilibrium ratios are unique, and connectivity then determines
the relative lengths of all internal edges. The assertion also holds
for a single interior arc.
\end{proof}

\subsection{Recovering the incoming partition and its internal networks}

We now apply Lemma~\ref{lem:finite-rank} to a quotient graph.
To reverse the refinement of Proposition~\ref{prop:network}, we must
identify the cells of the limiting subdivision with the old blocks
in the cluster and show that their internal networks still admit
strict shortenings.

\begin{proposition}\label{prop:collapse}
Fix an admissible partition $\mathcal P$ for $G$. In the full angle space,
the positive angle vectors at which an ordinary quotient polyhedron
undergoes a full-dimensional finite degeneration lie in a
semialgebraic set of dimension at most $m-1$. Outside a semialgebraic set
of dimension at most $m-2$, if the quotient polyhedra of a sequence of
continuation states undergo such a degeneration, the limiting data are
precisely the critical data of the refinement without flat faces in
Proposition~\ref{prop:network}, approached from the refined side.
\end{proposition}

\begin{proof}
Since the angle groups in~\eqref{eq:groupangle} are disjoint,
the dimension bounds of Lemma~\ref{lem:finite-rank} pull back with
unchanged codimension. Exclude its exceptional set and the exceptional
sets of Lemma~\ref{net:dimension} for all admissible partitions.

Merge the old blocks tending to $x$ into a block $U$, giving
$\overline{\mathcal P}$. In the quotient dual graph the polar cells
of these blocks tile the disk $K_x$. Restoring the original cell
decompositions inside the old blocks only subdivides that disk and
its boundary. The labels of $U$ induce a connected subgraph since
each old block is connected and the cluster is connected. Each exterior
block meets $U$ along a single subdivided arc or has no common edge
with it. Suppression of bivalent boundary nodes gives the dual of the
triangular boundary of $R_0$. Thus $\overline{\mathcal P}$ is admissible.
The angles of its quotient are the required sums by Lemma~\ref{lem:section}.

Each interior arc in $K_U$ corresponding to a collapsing quotient edge
can be subdivided in order according to the original angle bounds of
its segments. Give each segment the same positive weight as the quotient
edge. The new subdivision points are nodes of degree two on straight chains.
This gives a nonzero equilibrium on a support in the internal network.
Taking limits of the original strict realizations yields at least weak
realizations of the internal networks of the old blocks. The original
anchors on the subfaces of $K_U$ are located by the original oriented
segment lengths. Combining these realizations with the positive support
just constructed gives a weak realization of the merged block. Any strict
shortening would strictly decrease the distance between the endpoints
of every chain in the support, contrary to Lemma~\ref{lem:stress}.
Thus the new block is critical.

\stage{Strict feasibility in the old blocks}
For this particular positive support, the faces of the graph $H$ of
Lemma~\ref{net:disk} are exactly the old blocks inside $U$.
Indeed, its retained interior edges are all the original segments
between distinct old blocks of the cluster, and its omitted edges are
precisely the edges internal to those blocks. The boundary anchors of
each such face are the limits of its old anchors, since their order
and segment lengths have been retained. Part~\textup{(3)} of
Lemma~\ref{net:dimension} gives a strict shortening in every one of
these faces. The exterior blocks are weakly feasible by passage to the
limit. None can be critical, by part~\textup{(1)} of the same lemma
applied to $\overline{\mathcal P}$, since $U$ is already critical.
This proves strict feasibility for all the old blocks.

\stage{Identification of the incoming branch}
Keep the supported nodes fixed and use these strict shortenings on
the old blocks. By~\eqref{net:trace}, no positive equilibrium support
for the critical problem can contain an edge made slack in this way.
Conversely, every edge in the support obtained from the collapse is
tight in every weak realization. At each bivalent node a nonzero
equilibrium propagates with equal weights, and at each noncollinear
trivalent node it propagates with the unique ratios. Connectedness shows
that the support and its normalized weights are uniquely determined.

Compressing the straight chains recovers the splitting model with
refined partition $\mathcal P$. The vertices and all designated
normals converge in a common frame. Theorem~\ref{thm:opening}%
\textup{(2)} therefore places the incoming polyhedra on the branch
$s>0$ for all sufficiently large indices. On the other side, $s<0$,
Proposition~\ref{prop:network} gives the state with merged partition
$\overline{\mathcal P}$.
\end{proof}

\section{Excluding ideal vertices by comparison with a compact realization}\label{sec:ideal}

Even a positive volume lower bound and positive limiting exterior
angles allow vertices to approach the sphere at infinity. For example,
expand a regular tetrahedron centered at the Klein origin along its
four vertex rays. The tetrahedra are nested, and the limit is ideal.
By symmetry and the angle sum at an ideal vertex, every exterior
angle tends to $2\pi/3$. No compact tetrahedron realizes these
limiting angles, since their sum at each vertex is $2\pi$. We now
use the existence of a compact realization on the original graph
to exclude ideal vertices in a quotient limit.

\begin{theorem}[Comparison at a finite parameter]\label{thm:noescape}
Let $G=(V,E)$ be a marked triangulation of the sphere and let $\mathcal P$
be a fixed admissible partition of its vertex set.
Suppose $\beta^{(k)}\in(0,\pi)^E$ converges to $\beta\in(0,\pi)^E$,
where $\beta$ is realized on $G$ as the vector of exterior dihedral
angles of an ordinary polyhedron $P$ with triangular facets.
For each $k$, let $R_k$ be an ordinary quotient polyhedron for $\mathcal P$,
with exterior angle
\[
 \gamma^{(k)}_{AB}
 =\sum_{\substack{ij\in E\\i\in A,\ j\in B}}\beta^{(k)}_{ij}
\]
between adjacent blocks $A,B$. Suppose that the internal network of each
block admits a weak realization with the prescribed segment markings and
upper bounds $\beta^{(k)}$. If, after applying isometries, all quotient
vertices converge in the closed Klein ball and the convex hull of their
limits is full-dimensional, then all their limits lie in the open ball.
\end{theorem}

We require a compact realization on $G$ only for the limiting angles.
Several quotient vertices may have the same limit, and we impose no
restriction on their relative rates of approach.

\begin{figure}[htbp]
\centering
\begin{tikzpicture}[x=1cm,y=1cm,line join=round,line cap=round,
                    font=\small,ink]
  \begin{scope}[xshift=-3.05cm]
    \coordinate (v1) at (-1.82,.44);
    \coordinate (v2) at (-.36,1.52);
    \coordinate (v3) at (1.33,.92);
    \coordinate (v4) at (1.84,-.56);
    \coordinate (v5) at (.08,-1.42);
    \coordinate (v6) at (-1.27,-.91);
    \fill[teal!5] (v1)--(v2)--(v3)--(v4)--(v5)--(v6)--cycle;
    \draw[line width=.85pt] (v3)--(v4)--(v5)--(v6)--(v1);
    \draw[teal,line width=1.35pt] (v1)--(v2)--(v3);
    \draw[copper,densely dashed,line width=.95pt]
       ($(v2)!.55!(v1)$) to[bend right=9] ($(v2)!.55!(v3)$);
    \foreach \j/\pos in {1/left,2/above,3/above right,4/right,5/below,6/below left}
      \fill (v\j) circle (1.55pt) node[\pos] {$f_{\j}$};
    \node at (0,-.12) {$\Sigma_P$};
    \node at (0,-2.20) {Reference cycle $\Gamma$};
  \end{scope}
  \begin{scope}[xshift=3.05cm]
    \fill[teal!5] (0,0) circle (1.5);
    \draw[line width=.85pt] (0,0) circle (1.5);
    \draw[teal,line width=1.35pt] (157:1.5) arc (157:37:1.5);
    \foreach \j/\ang in {1/157,2/97,3/37,4/-23,5/-83,6/-143}{
       \fill (\ang:1.5) circle (1.55pt);
       \node at (\ang:1.86) {$q_{f_{\j}}$};
    }
    \node at (0,0) {$\mathbb T$};
    \node at (0,-2.20) {Limiting equator};
  \end{scope}
\end{tikzpicture}
\caption{The same cyclic order and successive arclengths in two
metrics. On the reference surface a path through $f_2$ can be
shortened near the corner (dashed arc). On the equator the highlighted
shorter arc realizes the distance between its endpoints. The drawings
are schematic.}
\label{fig:two-metrics}
\end{figure}
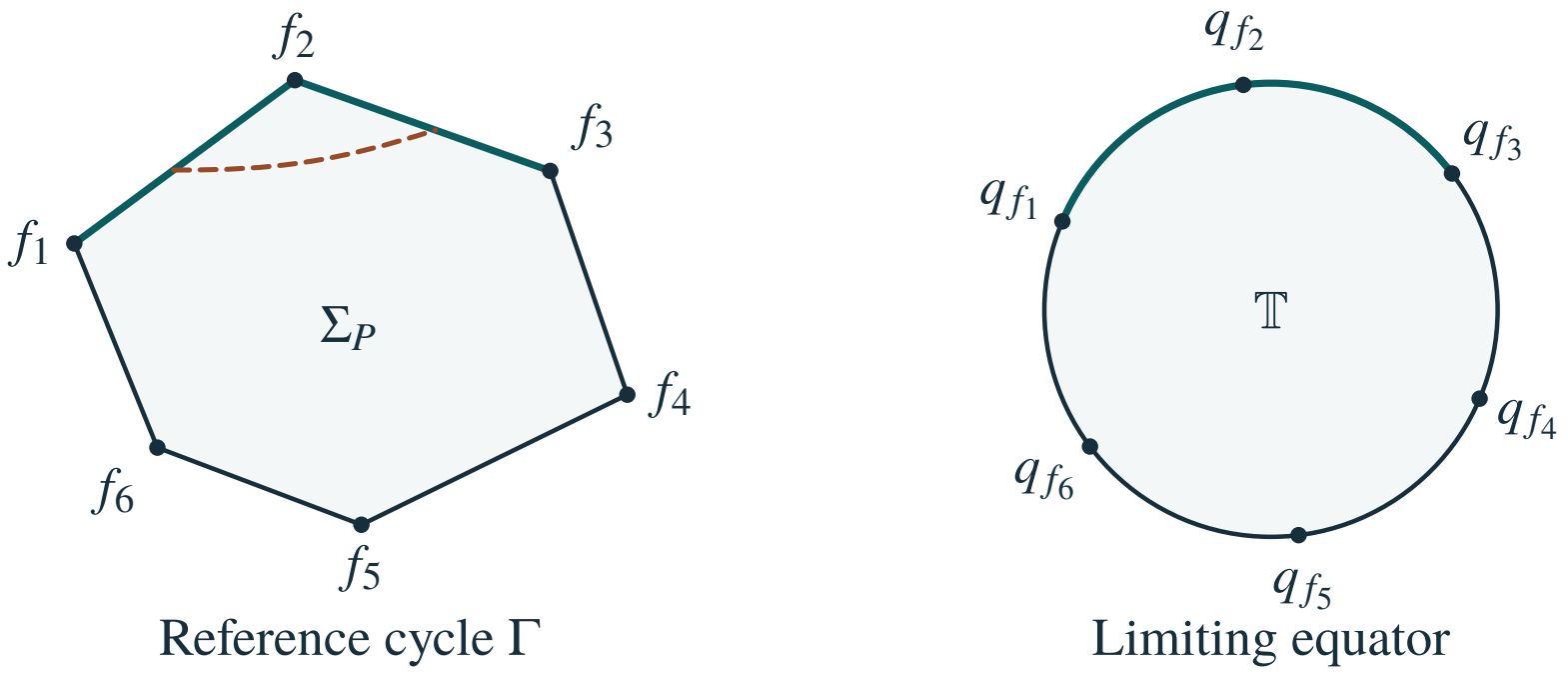

\stage{Two metrics on a marked cycle}
Suppose that a group of quotient vertices approaches an ideal point.
The corresponding cut gives a simple cycle $\Gamma$ of length $2\pi$
in the original polar graph. On the reference polar surface $\Sigma_P$
this cycle turns at every vertex. On the degenerating quotients the
distances between its marked points tend to the shorter arc distances
of a unit circle (Lemma~\ref{id:circle}). Thus the length of the cycle
alone cannot detect the difference between the two configurations
(Figure~\ref{fig:two-metrics}).

The metric cone construction in Lemma~\ref{id:hemisphere} places
the nodes in a closed hemisphere with $\Gamma$ on its equator and
preserves the upper bounds on edge lengths. On $\Sigma_P$ the turns
instead allow us to enclose one of the two disks bounded by $\Gamma$
in a ball of radius less than $\pi/2$ (Lemma~\ref{id:ball}).

Let $B$ consist of the nodes of $\Gamma$ incident to exactly one
polar face of this disk. On these nodes $C_{BB}$ records the cosines
of the reference distances and $M_{BB}$ is the Gram matrix of the
equatorial images. Eliminating the other variables in a weighted
form $L$ on the disk gives a Schur complement $S$ on $B$. The
contradiction will be
\[
  0<\tr(SC_{BB})\le\tr(SM_{BB})\le\tr(LM)\le0 .
\]
The strict lower bound comes from the row comparison of
Lemma~\ref{id:row} via~\eqref{id:positive-trace}. The next inequality
uses the shorter arc bound on $\Gamma$ and the off-diagonal signs of
$S$. Completing the square gives the third inequality. The last
follows edge by edge from~\eqref{id:gram}. Only the matrix $M$
requires a Gram representation.

\subsection{Vertices approaching an ideal point and the associated polar cycle}

Let $\mathcal F$ be the set of triangular faces of $G$, which also labels
the vertices of the original polar graph. If $f,g\in\mathcal F$ share an
edge $e$, denote the corresponding polar edge by $fg$ and write
$\beta_{fg}=\beta_e$ and $\beta^{(k)}_{fg}=\beta^{(k)}_e$.
On $\Sigma_k=\Sigma_{R_k}$, write $d_k$ for the intrinsic distance.
For each $f\in\mathcal F$, choose a point $u_{f,k}\in\Sigma_k$ as follows.
If its three labels belong to three distinct blocks, take the corresponding
genuine polar vertex of the quotient polyhedron. If they belong to two
blocks, take the corresponding subdivision point on their common polar
edge. If they all belong to one block, take the point assigned by a weak
realization of its internal network. The two blocks read the same
subdivision from opposite ends of their common arc, so these choices are
compatible and
\begin{equation}\label{id:weak}
 d_k(u_{f,k},u_{g,k})\le \beta^{(k)}_{fg}\qquad(fg\text{ an original polar edge}).
\end{equation}
The polar edges dual to original edges joining distinct blocks occur in
order along the genuine polar edges of the quotient polyhedron. Each
segment has arclength equal to the prescribed exterior angle.

Suppose, to the contrary, that some quotient vertex converges to a point
$y$ on the sphere at infinity. Let $\mathcal A$ consist of all quotient
labels with limit $y$, and put $U=\bigcup_{A\in\mathcal A} A$ and
$U^c=V\setminus U$. Write $b_k$ for the cut sum defined by $\beta^{(k)}$.

\Needspace{7\baselineskip}
The key point is to control distances measured on the whole polar
surface between points of the cut cycle, including pairs that become
antipodal in the limit.

\begin{lemma}\label{id:circle}
The subgraphs induced by the two sides $U,U^c$ of the cut are connected,
$|U|\ge2$, $|U^c|\ge3$, and $b(U)=2\pi$.
The cut defines a simple cycle $\Gamma$ in the original polar graph.
On $\Sigma_k$ its original segments trace, in order, a simple cycle
of length $p_k=b_k(U)$, denoted by $\Gamma_k$.
Equip $\mathbb T=\RR/(2\pi\mathbb Z)$ with the shorter arc distance
$d_{\mathbb T}$ on the unit circle. Fix an orientation and a marked initial
point, and use the parametrization of constant speed $p_k/(2\pi)$
given by $\tau_k\colon\mathbb T\to\Gamma_k$. Then, uniformly in both parameters,
\begin{equation}\label{id:circle-distance}
 d_k\bigl(\tau_k(t),\tau_k(t')\bigr)\longrightarrow d_{\mathbb T}(t,t')
 \qquad(t,t'\in\mathbb T).
\end{equation}
\end{lemma}

\begin{proof}
On the closed Klein ball the linear functional $p\mapsto y\cdot p$ has
the unique maximizer $y$, with maximum value $1$. Choose a fixed level
strictly between all the other limiting values and $1$. For all
sufficiently large $k$ this level separates $\mathcal A$ from its
complement. Perturb the functional slightly to make its vertex
values distinct while preserving this separation. At every vertex of a
convex polyhedron other than the maximizer, the functional increases
strictly along some incident edge, since the outgoing edge directions
generate the tangent cone. Following increasing and decreasing edges to the
respective extrema shows that each side of the cut in the quotient graph is
connected. Each block is connected in the original graph, so both sides of
the original cut are connected as well. Thus both cuts are minimal edge
cuts and are dual to simple cycles. Each subdivision point on the cut
corresponds to a triangle with exactly two block labels, and the two polar
edges dual to the cut edges of that triangle meet on the same quotient arc.
By the common arc condition for an admissible partition, the original
cycle is precisely the subdivision of the quotient cycle edge by edge.

The point $y$ is a genuine vertex of the limiting convex hull.
Apply the transverse angle addition formula of Lemma~\ref{lem:section}
on the first segment of each incident genuine edge, starting from $y$.
This gives
\[
 p_k=\sum_{\substack{A\in\mathcal A,\ B\notin\mathcal A\\
                         AB\text{ a quotient edge}}}\gamma^{(k)}_{AB}
 \longrightarrow 2\pi ,
\]
where the limit is the sum of the exterior angles at an ideal vertex.
Hence $b(U)=2\pi$. Since the sum at every vertex of $P$ is strictly less
than $2\pi$, we have $|U|\ge2$. The limiting convex hull is full-dimensional
and has at least three vertices besides $y$, so $|U^c|\ge3$.

Consider any triangular facet of the quotient polyhedron with vertices on
both sides of the cut. Denote the common endpoint of its two cut edges by
$a$ and the other vertices by $b,c$. The same letters denote their Klein
coordinates, which depend on $k$. Put $Q_{ab}=1-a\cdot b$, and similarly
for the other pairs of indices. The hyperbolic law of cosines gives
\[
 \cos\angle bac
 =\frac{Q_{ab}Q_{ac}-Q_{aa}Q_{bc}}
 {\sqrt{Q_{ab}^2-Q_{aa}Q_{bb}}\sqrt{Q_{ac}^2-Q_{aa}Q_{cc}}}.
\]
If $a\to y$, then $Q_{aa}\to0$, while $Q_{ab},Q_{ac}$ are bounded away
from zero. If $b,c\to y$, then $Q_{bb},Q_{cc},Q_{bc}\to0$, and these
positive lower bounds still hold. In both cases $\angle bac\to0$,
even if there are other ideal points on the opposite side of the cut.
At the corresponding polar vertex, the angle subtended by the cycle in
the polar face of $a$ is $\pi-\angle bac\to\pi$. On the other side the angle
is the sum of the supplements of the other two face angles and is strictly
greater than $\pi$. The angle between the two outgoing directions is the
minimum of these two sector angles and $\pi$, and hence tends to $\pi$.
At subdivision points in the interior of a polar edge of the quotient this
angle is identically $\pi$.

By the polar metric theorem for compact convex polyhedra
\cite[Theorem~9.9]{BLP}, $\Sigma_k$ is a $\CAT(1)$ space.
Since $p_k\to2\pi$ and $\beta^{(k)}_{fg}\to\beta_{fg}>0$, the parameters
of the marked vertices on the cycle have pairwise distinct limits.
First take $0<d_{\mathbb T}(t,t')<\pi$, with both endpoints avoiding
these limiting parameters. The corresponding shorter arc of the cycle
is a concatenation of finitely many geodesic segments. Each has positive
limiting length, and the total limiting length is less than $\pi$.
As we traverse the arc, replace the part already traversed by the shortest
arc between its endpoints. We maintain two properties by induction.
The difference between the endpoint distance and the length traversed
tends to zero, and at the current endpoint the angle between the directions
back to the starting point and back to the preceding subdivision point
tends to zero.

Both properties are clear for the first segment. When we append the next
segment, the triangle inequality for angles shows that the angle at the
junction tends to $\pi$. Let $a_k$ be the endpoint distance for the part
already traversed, $b_k$ the length of the next segment, and $c_k$ the new
endpoint distance. Since the limit of $a_k+b_k$ is less than $\pi$, the
perimeter of the triangle is eventually less than $2\pi$.
The angle at the junction in the spherical comparison triangle is at least
the actual angle and hence also tends to $\pi$. The spherical law of
cosines gives $c_k-a_k-b_k\to0$. The cosine of the comparison angle at
the new endpoint is
\[
 \frac{\cos a_k-\cos b_k\cos c_k}{\sin b_k\sin c_k}\longrightarrow1 .
\]
The actual angle at the new endpoint is at most this comparison angle,
which completes the induction. If the two segments already form a shortest
arc, both properties follow directly from uniqueness of that arc.
Finally, the maps $\tau_k$ have uniformly bounded Lipschitz constants, so
the distance functions on $\mathbb T^2$ are equicontinuous. Convergence on
a dense set of pairs gives the uniform convergence in
\eqref{id:circle-distance}, including subdivision points and antipodal
parameters.
\end{proof}

\subsection{Projection onto the limiting plane and realization in a hemisphere}

\begin{lemma}\label{id:hemisphere}
Under the above assumption of ideal degeneration, there are points
$q_f$, $f\in\mathcal F$, in the closed upper hemisphere of the unit sphere
such that
\begin{equation}\label{id:gram}
 q_f\cdot q_g\ge\cos\beta_{fg}\qquad(fg\text{ an original polar edge}).
\end{equation}
The vertices of $\Gamma$ lie on the equator in their original cyclic
order, traversing it once with successive arclengths equal to the
corresponding $\beta_{fg}$.
\end{lemma}

\begin{proof}
Let $Z_k=C(\Sigma_k)$ be the Euclidean metric cone, with distance
$\delta_k$ given by
\[
 \delta_k\big((r,u),(s,v)\big)^2
 =r^2+s^2-2rs\cos\big(\min\{\pi,d_k(u,v)\}\big).
\]
By the cone theorem~\cite[Theorem~11.7(a) in version~6]{AKP}, $Z_k$ is a $\CAT(0)$
space. Write $x_{f,k}=(1,u_{f,k})$. For $a\in\RR^2$ with polar coordinates
$(r,t)$, put $a^{(k)}=(r,\tau_k(t))\in Z_k$, taking the origin to the cone
point. By \eqref{id:circle-distance}, uniformly for pairs of points in
any bounded disk,
\begin{equation}\label{id:plane}
 \delta_k(a^{(k)},b^{(k)})\longrightarrow |a-b|.
\end{equation}
To construct the desired projection onto the limiting Euclidean plane,
it therefore suffices to retain the distance functions from the vertices
to this plane.

Pass to a common subsequence for all $f$ along which the limits
\[
 D_f(a)=\lim_k\delta_k(x_{f,k},a^{(k)})^2
\]
exist locally uniformly on $\RR^2$. Indeed, on the disk of radius $M$ the
distances are at most $1+M$, and those for the pair $a,b$ differ by
at most $\delta_k(a^{(k)},b^{(k)})$. In view of \eqref{id:plane}, we may
first take a diagonal subsequence on a countable dense set and then
approximate each disk by finite nets. The resulting $D_f$ is continuous
and satisfies $D_f(a)\ge (|a|-1)^2$.

Put $w=(a+b)/2$ and let $m_k$ be the midpoint of $a^{(k)},b^{(k)}$
in $Z_k$. The $\CAT(0)$ midpoint inequality gives
\[
 \delta_k(w^{(k)},m_k)^2
 \le \frac{\delta_k(w^{(k)},a^{(k)})^2+\delta_k(w^{(k)},b^{(k)})^2}{2}
     -\frac{\delta_k(a^{(k)},b^{(k)})^2}{4}
 \longrightarrow 0 .
\]
Apply the same inequality to $x_{f,k}$ and pass to the limit. Repeated
bisection and continuity give
\[
 D_f((1-t)a+tb)
 \le (1-t)D_f(a)+tD_f(b)-t(1-t)|a-b|^2,\qquad 0\le t\le1 .
\]
Together with coercivity of $D_f$, this gives a unique minimizer $p_f$.
Set $a=p_f$ and bound the left-hand side below by $D_f(p_f)$. Dividing
by $t>0$ and letting $t\downarrow0$ yields
\begin{equation}\label{id:pythagoras}
 D_f(b)\ge D_f(p_f)+|b-p_f|^2 .
\end{equation}
As $D_f(0)=1$, we have $|p_f|\le1$. If $f$ lies on the cycle, the
parameter of $u_{f,k}$ tends to the parameter $t_f$ determined by the
original segment angles. In this case $D_f$ vanishes at
$(\cos t_f,\sin t_f)$, which is therefore $p_f$.

Radial dilation by a factor $r>0$ in the cone sends $x_{f,k}$ to
$r x_{f,k}$. The corresponding limiting squared distance function is
$r^2D_f(\,\cdot\,/r)$. Its minimizer is $rp_f$, and it satisfies the
analogue of \eqref{id:pythagoras}. Apply the quadrilateral inequality in
$Z_k$ to the four points, in order,
\[
 r x_{f,k},\qquad s x_{g,k},\qquad (sp_g)^{(k)},\qquad (rp_f)^{(k)} .
\]
This inequality bounds the sum of the squares of the diagonals by the
sum of the squares of the four sides. It follows by applying midpoint
comparison twice at the midpoint of one diagonal and then using the
triangle inequality for the other diagonal. Take the lower limit.
By \eqref{id:pythagoras}, the limit of the sum of the squares of the
diagonals is at least
\[
 r^2D_f(p_f)+s^2D_g(p_g)+2|rp_f-sp_g|^2 .
\]
On the right-hand side, the three terms other than the square of the first
side have sum tending to
$r^2D_f(p_f)+s^2D_g(p_g)+|rp_f-sp_g|^2$.
Thus for every original polar edge $fg$, we obtain from \eqref{id:weak}
\begin{equation}\label{id:projection}
 \begin{aligned}
 |rp_f-sp_g|^2
 &\le \liminf_k\delta_k(r x_{f,k},s x_{g,k})^2\\
 &\le r^2+s^2-2rs\cos\beta_{fg}\qquad(r,s>0).
 \end{aligned}
\end{equation}
Set $h_f=\sqrt{1-|p_f|^2}$. Rearranging \eqref{id:projection} gives
\[
 \cos\beta_{fg}-p_f\cdot p_g
 \le \frac12\left(\frac{r}{s}h_f^2+\frac{s}{r}h_g^2\right).
\]
The infimum of the right-hand side over $r/s>0$ is $h_fh_g$.
The same infimum is obtained by letting the ratio tend to infinity if
$h_f=0$ and to zero if $h_g=0$.
Thus $q_f=(p_f,h_f)$ satisfies \eqref{id:gram}. The points of the cycle
all have height zero, and their positions along the equator are already
determined.
\end{proof}

\subsection{A radius bound on one side of the reference polar cycle}

We return to the reference polyhedron $P$ and consider the original polar
graph on its polar surface $\Sigma=\Sigma_P$. Write $d$ for the
intrinsic distance and use $f$ also for the corresponding polar vertex.
The cycle $\Gamma$ in $\Sigma$ has length $2\pi$, as does the limiting
circle in Lemma~\ref{id:circle}. The turns of $\Gamma$ on $\Sigma$ give
the strict radius bound below.

\begin{lemma}\label{id:ball}
There exist $m\in\Sigma$ and $r_0<\pi/2$ such that $\Gamma$ and the
entire closed disk on one side of it lie in $\overline B(m,r_0)$.
\end{lemma}

\begin{proof}
At each vertex of $\Gamma$, the common endpoint of the two cut edges
corresponds to a polar face. The angle subtended by the cycle in this face
is $\pi$ minus the corresponding angle of the triangle, hence strictly
less than $\pi$. Every arc of the cycle containing this vertex in its
interior can therefore be strictly shortened near the vertex.
The cycle has at least four vertices. Indeed, on either side of the cut
the number $a$ of vertices is at least two, and the induced subgraph
has at most $3a-5$ edges. This
is immediate for $a=2$ and follows from the edge bound for simple planar
graphs for $a\ge3$. The two upper bounds sum to four less than the
$3|V|-6$ edges of the original graph.

Choose two points at arclength $\pi$ apart on the cycle, denoted by
$a,b$, neither a vertex, so that each open half contains at least two
vertices. To see that this is possible, slide the pair along the cycle
and count the vertices in the open arc from $a$ to $b$ in the positive
direction. Each time an endpoint passes a vertex, the counts on the open
intervals immediately before and after the event differ by at most one.
If both endpoints meet vertices simultaneously, one vertex enters and
one leaves. After half a turn the count equals the original count on the
complementary arc, so there is a position at which the two counts differ
by at most one.

Each half of the cycle can be strictly shortened, so $D=d(a,b)<\pi$.
For any $z\in\Gamma$, the half containing $z$ has an interior vertex
distinct from $z$. At least one of the two arcs obtained by cutting this
half at $z$ can therefore be strictly shortened. Thus
\[
 X=d(a,z),\qquad Y=d(z,b),\qquad X+Y<\pi .
\]
Denote the midpoint of the shortest arc with endpoints $a,b$ by $m$.
Since $X+Y+D<2\pi$, the $\CAT(1)$ comparison gives
\[
 \cos d(m,z)\ge\frac{\cos X+\cos Y}{2\cos(D/2)}>0 .
\]
The expression on the right is the cosine of the corresponding distance
in the spherical comparison triangle, obtained by normalizing the sum
of the two unit vectors representing the endpoints.
By compactness, there is a radius $r_0<\pi/2$ for which the entire cycle
lies in $\overline B(m,r_0)$. This ball contracts continuously along the unique
short geodesics to $m$. If each side of the cycle contained a point outside
the ball, the cycle would be contractible on the sphere with these two
points removed. This contradicts the nonzero winding number in that annulus
of a Jordan curve separating the two points. Hence the ball contains the
entire closed disk on one side.
\end{proof}

\subsection{A rowwise comparison on the reference polyhedron}

Let $W$ be the side of the cut corresponding to the closed disk in
Lemma~\ref{id:ball}. It may be either $U$ or $U^c$.
Index the variables to be eliminated by $I$ and those to be retained
by $B$, where
\[
 I=\{f\in\mathcal F:|f\cap W|\ge2\},\qquad
 B=\{f\in\mathcal F:|f\cap W|=1\}.
\]
Here a triangle is identified with its three vertices. The closed disk
is the union of the closed polar faces corresponding to vertices in
$W$. Both sets of nodes lie in this disk. The set $B$ consists
exactly of the nodes on $\Gamma$ incident to one such face. A node
on $\Gamma$ incident to two such faces belongs to $I$.
Retain all polar edges with at least one endpoint in $I$. All three
neighbors of each $f\in I$ belong to $I\cup B$, since every triangle
sharing an edge with $f$ contains at least one vertex of $W$.
Each side of the cut is connected and contains at least two vertices,
so each contains an edge. The triangles incident to these two edges show
that $I$ is nonempty and does not contain all polar vertices.
Since the original polar graph is connected and no neighbor of $I$
lies outside $I\cup B$, every connected component of the induced
graph on $I$ has an edge to $B$. In particular $B\ne\varnothing$.
Retaining all three edges at the nodes of $I\cap\Gamma$ allows us
to apply the same row comparison there as in the interior. This
includes the case in which no triangle lies entirely in $W$.

Let $\ell_{fg}$ be the hyperbolic length in $P$ of the edge dual to the
polar edge $fg$. On $I\cup B$, define a symmetric matrix $L$ by summing
over the retained polar edges. The contribution of $fg$ in rows and
columns $f,g$ is
\[
 \frac{\ell_{fg}}{\sin\beta_{fg}}
 \begin{pmatrix}
 \cos\beta_{fg}&-1\\
 -1&\cos\beta_{fg}
 \end{pmatrix}.
\]
For $z\in\Sigma$, define a column vector $H(z)$ with entries
\[
 H_f(z)=\cos\big(\min\{\pi,d(f,z)\}\big),\qquad f\in I\cup B .
\]

\Needspace{7\baselineskip}
In eliminating the variables indexed by $I$, we will use the strict
inequality below with $f\in I$ and $z\in B$.

\begin{lemma}\label{id:row}
For every $f\in I$ and every $z\in\Sigma$,
\[
 (LH(z))_f\ge0 .
\]
The inequality is strict when $0<d(f,z)<\pi$.
\end{lemma}

\begin{proof}
Suppose $r=d(f,z)\in(0,\pi)$. The shortest arc from $f$ to $z$ has a
unique initial direction. For each neighbor $g$, let $\phi_g$ be the
distance between this direction and the outgoing direction of $fg$,
measured along the shorter arc of the circle of directions at $f$ and
truncated at $\pi$.
Write $\eta=\beta_{fg}$ and $c=d(g,z)$. We claim that
\begin{equation}\label{id:hinge}
 H_g(z)\le \cos r\cos\eta+\sin r\sin\eta\cos\phi_g .
\end{equation}
When $r+\eta+c<2\pi$, the polar edge is a shortest arc of length
$\eta<\pi$, so the claim follows from $\CAT(1)$ angle comparison and
the spherical law of cosines. If $c\ge\pi$, the left-hand side is $-1$
and the right-hand side is at least $\cos(r+\eta)$.
In the remaining case, $c<\pi$ and $r+\eta+c\ge2\pi$, whence
$\pi<r+\eta<2\pi$ and
\[
 \cos c\le \cos(2\pi-r-\eta)=\cos(r+\eta).
\]
This again gives \eqref{id:hinge}.

Denote the three interior angles of the triangular facet $f$ by
$\alpha_j$, $j=1,2,3$. Construct a Euclidean triangle with the same three side lengths
and denote its corresponding angles by $\widetilde\alpha_j$.
Then $\alpha_j<\widetilde\alpha_j$ for each angle.
Indeed, fix the two adjacent side lengths and their nondegenerate included
angle, and take polar coordinates about their common vertex. The geodesic
segment forming the opposite side in the hyperbolic metric
$\dd r^2+\sinh^2 r\,\dd\theta^2$ becomes strictly shorter in Euclidean
polar coordinates because its angular coordinate is nonconstant.
Thus the Euclidean opposite side for the same included angle is shorter,
and the angle must be increased to recover the prescribed side length.

The intervals between successive outgoing directions on the circle of
directions have lengths $\pi-\alpha_j$. Contract each interval linearly
to length $\pi-\widetilde\alpha_j$. This maps the circle of directions
onto the standard circle of circumference $2\pi$, preserving cyclic order
and strictly shortening each interval. The images of the three outgoing
directions can be taken to be the outward unit normals to the corresponding
sides of the Euclidean comparison triangle. Rotating the oriented side
vectors of this triangle outwards through a right angle shows that these
unit normals have weighted sum zero with weights $\ell_{fg}$.
Let $\psi_g$ be the shorter arc distance between the images of the outgoing
direction towards $g$ and the direction towards $z$. Then
$\psi_g\le\phi_g$, with at least one strict inequality. Indeed, the three
outgoing directions have distinct images, so at least one image neither
coincides with nor is antipodal to the image of the target direction.
For this term, if the original shorter arc distance is at least $\pi$,
then $\psi_g<\pi=\phi_g$. If it is less than $\pi$, the corresponding
arc has positive length and its image is strictly shorter. Consequently,
\[
 \sum_{g\sim f}\ell_{fg}\cos\phi_g
 <\sum_{g\sim f}\ell_{fg}\cos\psi_g=0 .
\]
Substituting \eqref{id:hinge} term by term gives
\[
 (LH(z))_f\ge -\sin r\sum_{g\sim f}\ell_{fg}\cos\phi_g>0 .
\]
If $r=0$, then $H_g(z)=\cos\beta_{fg}$ and the row gives zero.
If $r\ge\pi$, then $H_f(z)=-1$ and $d(g,z)\ge\pi-\beta_{fg}$.
Thus $H_g(z)\le-\cos\beta_{fg}$ and each edge contributes a nonnegative
term.
\end{proof}

\subsection{Elimination and the strict boundary inequality}

\begin{proof}[Proof of Theorem~\ref{thm:noescape}]
We first justify elimination of the variables indexed by $I$.
Retain the notation introduced under the assumption of ideal degeneration,
and put $A=L_{II}$ and $h=H(m)$. By Lemma~\ref{id:ball}, every entry
of $h$ is strictly positive. Lemma~\ref{id:row} gives
\[
 A h_I=(Lh)_I-L_{IB}h_B\ge -L_{IB}h_B\ge0 .
\]
In each row corresponding to a vertex adjacent to $B$, the entry of
$-L_{IB}h_B$ is strictly positive. Set $D=\operatorname{diag}(h_I)$.
The off-diagonal entries of $DAD$ are nonpositive, its row sums are
nonnegative, and at least one row sum in each connected component is
positive. Write $N=DAD$. The identity
\[
 v^{\mathsf T}Nv
 =\sum_{f<g}(-N_{fg})(v_f-v_g)^2
   +\sum_f\Bigl(\sum_g N_{fg}\Bigr)v_f^2
\]
shows that if the quadratic form vanishes, then $v$ is constant on each
component and each such constant is zero. Hence $A$ is positive definite.
Moreover, $A^{-1}$ is entrywise nonnegative. Indeed, for $c$ greater than
the largest eigenvalue of $A$, the matrix $\mathrm{Id}-A/c$ is entrywise
nonnegative and has spectral radius less than one. The assertion follows
by summing its geometric series.

Let
\[
 T=-A^{-1}L_{IB},\qquad S=L_{BB}+L_{BI}T .
\]
Then $T$ is entrywise nonnegative and the Schur complement $S$ has
nonpositive off-diagonal entries.

\stage{The strict lower bound on the reference surface}
Put $C_{fg}=H_f(g)$ for
$f,g\in I\cup B$. For $f\in I$ and $b\in B$ we have
$0<d(f,b)\le 2r_0<\pi$. Thus Lemma~\ref{id:row} shows that
$(LC)_{IB}$ is entrywise strictly positive. Since the diagonal entries of
$A^{-1}$ are strictly positive, we have entrywise
\begin{equation}\label{id:strict}
 C_{IB}-TC_{BB}=A^{-1}(LC)_{IB}>0 .
\end{equation}
The distance in $\Sigma$ between the endpoints of each retained polar edge
equals its length. Hence $(LC)_{bb}=0$ for every $b\in B$.
At least one polar edge joins $I$ to $B$, so $L_{BI}$ has a strictly
negative entry. By \eqref{id:strict},
\begin{equation}\label{id:positive-trace}
 \begin{aligned}
 \tr(S C_{BB})
 &=\tr\big((LC)_{BB}\big)
   -\tr\big(L_{BI}(C_{IB}-TC_{BB})\big)\\
 &>0 .
 \end{aligned}
\end{equation}
This step uses only the entrywise comparison supplied by the actual
distances. It requires no positive semidefiniteness of $C$.

\stage{The upper bound from the hemisphere}
Take the points of Lemma~\ref{id:hemisphere} and let $q_f^{\mathsf T}$
be the rows of a matrix $Q$. Put $M=QQ^{\mathsf T}$, restricting the
rows and columns to $I\cup B$.
The contribution of each retained edge to $\tr(LM)$ is
\[
 \frac{2\ell_{fg}}{\sin\beta_{fg}}(\cos\beta_{fg}-q_f\cdot q_g)\le0 .
\]
Completing the square in the variables indexed by $I$ gives
\[
 0\ge\tr(LM)
 =\tr(SM_{BB})
  +\tr\big((Q_I-TQ_B)^{\mathsf T}A(Q_I-TQ_B)\big).
\]
The last term is nonnegative, so $\tr(SM_{BB})\leq0$.

\stage{Comparison on the boundary}
The two metrics now enter the same quadratic form. For $b,b'\in B$
the distance $d(b,b')$ on the reference polar surface is at most
the length of the shorter arc of $\Gamma$ between them. By
Lemma~\ref{id:hemisphere} this length equals
$d_{\mathbb S^2}(q_b,q_{b'})$. Hence $C_{BB}\ge M_{BB}$ entrywise,
with equality on the diagonal. Since $S_{bb'}\le0$ for $b\ne b'$,
\[
 \tr(SC_{BB})-\tr(SM_{BB})
 =\sum_{b\ne b'} S_{bb'}(C_{bb'}-M_{bb'})\le0.
\]
Combining this with~\eqref{id:positive-trace} and the upper bound
just proved gives
\[
 0<\tr(SC_{BB})\le\tr(SM_{BB})\le\tr(LM)\le0 .
\]
This contradiction excludes every ideal vertex of the limiting hull.
\end{proof}

\section{A single zero angle and a change of diagonal}\label{sec:flip}

A single \emph{original} exterior angle may vanish while all quotient
angles remain positive. For instance, the disappearing segment may
be only part of a genuine quotient arc. Theorem~\ref{thm:noescape}
then no longer applies. We work in the hyperplane of the vanishing
angle and show that any further obstruction imposes at least one
additional condition there.

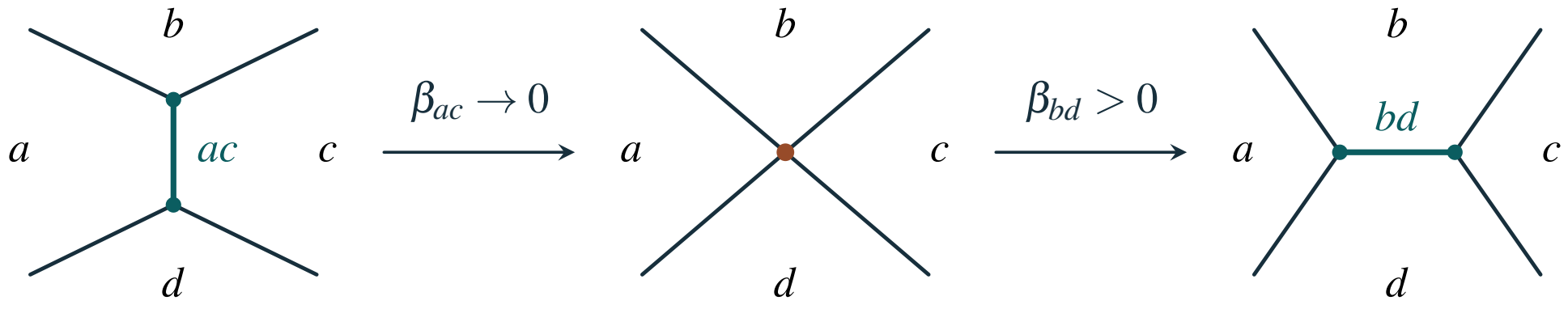
\begin{figure}[htbp]
 \centering
 \begin{tikzpicture}[x=1cm,y=1cm,line join=round,line cap=round,font=\small,>=stealth]
 \foreach \k/\s in {0/0,1/5,2/10}{
  \begin{scope}[xshift=\s cm]
    \coordinate (ne) at (1.17,1); \coordinate (nw) at (-1.17,1);
    \coordinate (sw) at (-1.17,-1); \coordinate (se) at (1.17,-1);
    \node at (-1.26,0) {$a$};\node at (0,1.06) {$b$};
    \node at (1.26,0) {$c$};\node at (0,-1.06) {$d$};
    \ifnum\k=0
     \draw[ink,line width=.9pt](nw)--(0,.43)--(ne) (sw)--(0,-.43)--(se);
     \draw[teal,line width=1.35pt](0,-.43)--(0,.43);
     \fill[teal](0,-.43)circle(1.8pt) (0,.43)circle(1.8pt);
     \node[right,text=teal] at (.06,0) {$ac$};
    \else\ifnum\k=1
     \draw[ink,line width=.9pt](nw)--(se) (ne)--(sw);
     \fill[copper](0,0)circle(2.05pt);
    \else
     \draw[ink,line width=.9pt](nw)--(-.47,0)--(sw) (ne)--(.47,0)--(se);
     \draw[teal,line width=1.35pt](-.47,0)--(.47,0);
     \fill[teal](-.47,0)circle(1.8pt) (.47,0)circle(1.8pt);
     \node[above,text=teal] at (0,.04) {$bd$};
    \fi\fi
  \end{scope}
 }
 \draw[->,line width=.7pt,ink] (1.72,0)--(3.28,0) node[midway,above=3pt] {$\beta_{ac}\to0$};
 \draw[->,line width=.7pt,ink] (6.72,0)--(8.28,0) node[midway,above=3pt] {$\beta_{bd}>0$};
\end{tikzpicture}
 \caption{The dual graph of a diagonal flip. The letters $a,b,c,d$ denote
 the four sectors corresponding to the original vertices. Only the
 decomposition near the four-valent node changes during the flip.
 If the angle merely touches zero, the node may split again in the
 original direction.}
 \label{fig:flip}
\end{figure}

Suppose the reference path of Proposition~\ref{prop:radial} has a
single quadrilateral facet at $u_*$, with consecutive vertices
$a,b,c,d$, and is triangulated on both adjacent open intervals.
Let $G$ be the incoming triangulation, $m=|E(G)|$ and $ac$ its
diagonal. Assume all original angles except $\beta_{ac}$ have limits
in $(0,\pi)$. Write
\[
 H_0=\{\beta_{ac}=0,\quad 0<\beta_e<\pi\text{ for }e\ne ac\}.
\]
In the dual graph the edge of $ac$ contracts to a four-valent node.
The outgoing diagonal can be $bd$ or again $ac$
(Figure~\ref{fig:flip}).

\begin{proposition}\label{prop:flip}
There is a semialgebraic set $Z_0\subset H_0$ of dimension at most
$m-2$ with the following property. If the limiting angle vector lies
outside $Z_0$, every incoming continuous family of states with fixed
partition $\mathcal P$ admits a continuation on a right neighborhood
of $u_*$ with the same partition of the original labels. The two
quotients have a common limit after the zero segment is contracted.
\end{proposition}

\subsection{A dimension estimate in the zero-angle hyperplane}

Fix $\mathcal P$ on the incoming side. Restrict the quotient summation
map to $H_0$, delete the coordinate $ac$ from its group if present,
and discard an empty group. The remaining groups are disjoint and
nonempty. The resulting map to the remaining quotient angles is a
submersion by \sect{sec:dimension}. Write $J_+$ for their index set.
A quotient angle vanishes precisely when $ac$ alone constitutes
a quotient edge. In either case, a condition of codimension one
on $\gamma_{J_+}$ pulls back to a set of codimension at least one
in $H_0$, hence at least two in the original angle space.

\begin{lemma}\label{flip:limit}
Outside a semialgebraic subset of $H_0$ of dimension at most $m-2$,
every full-dimensional limit of the incoming quotient polyhedra has
distinct finite vertices with the original quotient labels.
Its only possible change of face lattice is the joining of the two
triangles incident to a zero quotient angle into a quadrilateral.
\end{lemma}

\begin{proof}
A quotient angle tending to $\pi$ gives a nontrivial equality in
$\gamma_{J_+}$. If some vertices tend to the same ideal point, the
cut of their full preimage has limiting weight $2\pi$ by
Lemma~\ref{lem:section}. Deleting at most one edge leaves the
quotient graph connected, so this equality involves at least one
coordinate of $\gamma_{J_+}$. There are only finitely many choices of
such a cut. We may thus assume all vertices are finite and all the
angles indexed by $J_+$ lie in $(0,\pi)$. If there is no zero quotient
angle, Lemma~\ref{lem:finite-rank} gives the assertion.

Suppose there is one zero quotient angle. Its two incident triangles
have the same limiting outward normal. We call their union, with the
common edge removed, the glued face. A limiting polar cell of zero
area gives the signed relation~\eqref{eq:flat-star} with the zero
term omitted. A star has at least three distinct edges, so this is
a nontrivial relation on $\gamma_{J_+}$. Exclude these relations.
Every polar cell now has positive area. In particular no label can
lie in the relative interior of a genuine facet or edge.

\stage{A positive-angle edge in the cluster}
Suppose several labels converge to a genuine vertex $x$, and let $U$
be their full preimage in the quotient graph. If there were no
positive-angle edge within $U$, every nonconstant side of each
limiting polar cell at $x$ would lie in $\partial K_x$. Indeed, the
corresponding edge would have distinct limiting endpoints and hence
would lie on a genuine edge by Lemma~\ref{lem:section}.
A convex polygon of positive area contained in $K_x$ with boundary in
$\partial K_x$ equals $K_x$, since its intersection with
$\operatorname{int} K_x$ is both open and closed there. Thus the sum
of the limiting side lengths of each cell is at least
$\operatorname{length}(\partial K_x)$. On the other
hand, writing $b_\gamma(U)$ for the sum on the quotient cut, we have
\[
 \sum_{i\in U}\ \sum_{e\ni i}\gamma_e
   =b_\gamma(U)+2\!\sum_{\substack{ij\text{ an edge}\\ i,j\in U}}\gamma_{ij}
   =\operatorname{length}(\partial K_x).
\]
The last equality uses transverse angle addition and the assumed
vanishing of the exterior angles on all edges within $U$. This contradicts
$|U|\ge2$.

\stage{The normal of the glued face}
For the rest of this argument move $x$ to the Klein origin.
Fix the positive angles of the edges with distinct limiting endpoints.
The zero angle, if present in a transverse section, contributes nothing.
The genuine hull has finitely many possibilities by
Lemma~\ref{lem:section} and \sect{sec:dimension}. As in
Lemma~\ref{lem:finite-rank}, fix a representative and the orders
in the transverse sections. An unglued triangle meeting the cluster
is treated exactly as in that lemma. We only need to examine the glued
face if it meets the cluster. There are then two cases.
\begin{enumerate}
 \item If the glued face has at least two distinct limiting points, its boundary
 contains a positive-angle edge with distinct limiting endpoints.
 The ordered partial sums in a section through this edge determine the
 common normal. It is an anchor, even if one of the two constituent
 triangles has collapsed to a point.
 \item If the glued face tends to $x$, its common normal is a
 free node of valence four. Before normalization, add the two
 oriented triangle closure equations. The displacements along the
 diagonal cancel exactly.
\end{enumerate}
To make the second case explicit, orient both triangles by their
outward normals. Write $D_{ij}=P_j-P_i$ for the Klein displacements
and number the four boundary labels cyclically so that $13$ is the
diagonal. On every approximating polyhedron one has
\[
 (D_{12}+D_{23}+D_{31})+(D_{13}+D_{34}+D_{41})=0 .
\]
The two face planes may differ, so we cancel $D_{31}+D_{13}$ before
any rotation. Let $\ell$ be the largest Klein length among the edges
in the cluster with \emph{positive limiting} angle. Every remaining displacement has norm at most $\ell$.
Pass to a subsequence for which their quotients by $\ell$ converge.
Write $n$ for the common limiting normal and $n_{g(e)}$ for the
normal across a boundary edge $e$. The four limit vectors lie in
$n^\perp$. Rotating their sum outwards by a right angle in this
single plane gives
\[
 \sum_{e\in\{12,23,34,41\}}
       z_e\,\frac{n_{g(e)}-\cos\gamma_e\,n}{\sin\gamma_e}=0,\qquad
 z_e=\lim\frac{|D_e|}{\ell}.
\]
Indeed, on each of the two triangles the outward conormal at its
boundary edge has this limit, since $\gamma_e\in(0,\pi)$ and the
metric at the origin is Euclidean. The equation is precisely
\eqref{eq:collapse-stress} at the four-valent node. It involves no
conormal or sine factor at the diagonal.

\stage{Recovery of a positive angle}
Normalize also the closures of all unglued triangles collapsing
to $x$ by the longest edge in this cluster with positive limiting
angle. All edges used now have positive limiting angle,
and at least one has positive normalized weight. Choose a component
of the positive support and omit one of its angles in $J_+$.
The fixed normals above require none of the omitted data.
Lemma~\ref{lem:stress} recovers the missing coordinate, including
the case of two fixed endpoints. Thus for each choice of incidences,
orders and support there are only finitely many completions in
$\gamma_{J_+}$. The semialgebraic description in
\eqref{eq:finite-fiber} applies with the two normals identified.
By~\eqref{eq:forget} and the restricted summation map, the exceptional
set has dimension at most $m-2$ in $H_0$.

All quotient labels consequently remain distinct genuine vertices.
Every limiting triangle is nondegenerate, and two adjacent triangles
are coplanar precisely at the zero angle. The limiting facets have
the stated form.
\end{proof}

\subsection{The four sectors and their marked arcs}

\Needspace{7\baselineskip}
The remaining question is whether a block can occupy two separated
sectors at the contracted node. The zero angle and the simplicity of
the quotient graph rule this out.

\begin{lemma}\label{flip:order}
Assume the conclusion of Lemma~\ref{flip:limit} and weak feasibility in
the limit of the incoming networks. Each block occupies one cyclic
interval among the four sectors $a,b,c,d$. The partition remains
admissible after either resolution of the four-valent node.
A whole quotient edge vanishes precisely when the sectors are in
four different blocks.
\end{lemma}

\begin{proof}
Put $A=[a]$, $B=[b]$, $C=[c]$, $D=[d]$. If $A=C$ and both $B,D$
differ from $A$, the polar edge of $ac$ in the network of $A$ has
two fixed endpoints. They are interior points of genuine arcs, with
positive segments on either side. If $B\ne D$ these arcs are distinct.
If $B=D$ the two endpoints have distinct positions along the same
genuine arc, separated by at least one positive segment. In either
case their limiting distance is positive, contradicting the zero bound.
If $B=D$ and $A,C$ are distinct and both differ from $B$, the two
incoming triangles induce two triangular facets on the same three
blocks. This is impossible in the simple quotient triangulation.
These alternatives exhaust the failures of cyclic contiguity.

Table~\ref{tab:sectors} lists the remaining partitions. Name the
blocks in order of first occurrence, keeping the starting sector
and the orientation. Of the fifteen possible words the argument
above excludes $\mathrm{ABAB}$, $\mathrm{ABAC}$ and $\mathrm{ABCB}$.

\begin{table}[htbp]
\centering
\caption{The quotient near the contracted polar edge. A word gives the
block labels of $a,b,c,d$ in that order.}\label{tab:sectors}
\small
\begin{tabular}{@{}c l l@{}}
\toprule
Blocks & Cyclic words & Local quotient dual graph\\
\midrule
1 & $\mathrm{AAAA}$ & Empty\\
2 & $\mathrm{AAAB},\ \mathrm{AABA},\ \mathrm{AABB}$ & One arc\\
  & $\mathrm{ABAA},\ \mathrm{ABBA},\ \mathrm{ABBB}$ & \\
3 & $\mathrm{AABC},\ \mathrm{ABBC},\ \mathrm{ABCA},\ \mathrm{ABCC}$ & A tripod\\
4 & $\mathrm{ABCD}$ & A four-valent node\\
\bottomrule
\end{tabular}
\end{table}

The segment of $ac$ is a whole quotient edge if and only if neither
endpoint is suppressed. Both triangles must then involve three
distinct blocks and their third blocks must differ. This is precisely
the four-block case. The limiting quotient has a genuine quadrilateral
facet by Lemma~\ref{flip:limit}. The opposite diagonal cannot already
be an edge elsewhere, since its relative interior lies inside this
facet. Either triangulation therefore gives a simple quotient graph.

For fewer than four blocks, remove the internal edges and suppress
bivalent nodes in a small disk about the contraction. One obtains
the same empty graph, arc or tripod from either resolution, with the
same incidences on the boundary of the disk. Each block meets the
disk in a single sector or fills it. Replacing one resolution by the
other preserves the disks of the blocks and the common boundary arcs.
In the four-block case the disappearing common arc is the entire
one for its two blocks, and the new pair had no common arc. Finally,
if the diagonal deleted from the original graph is internal to a block,
at least one of the two paths of length two along the quadrilateral
remains in that block by contiguity. This proves connectivity as well.
\end{proof}

\subsection{Strict feasibility after the change of diagonal}

The word $\mathrm{AABA}$ in Table~\ref{tab:sectors} illustrates how to
recover strict inequalities. Suppose the outgoing diagonal is $bd$.
The triangle $abd$ has all three labels in $A$, so its polar node
is free. The triangle $bcd$ has two labels in $A$ and one in $B$,
so its node is an anchor on the common arc. Place the free node at
this anchor. The distance between the endpoints of the new internal
edge is then zero, strictly less than $\beta_{bd}$. The proof below
shows that all other inequalities can be kept strict.

\begin{proof}[Proof of Proposition~\ref{prop:flip}]
Lemma~\ref{lem:inball} gives a subsequence with a full-dimensional
limit on the incoming interval. Exclude the exceptional set of
Lemma~\ref{flip:limit}. Take limits of the network placements,
using continuous orthonormal frames at the quotient vertices. The
endpoints of the zero segment coincide. For an internal edge this
follows from its bound, and for an edge between blocks it follows
from its prescribed length. We obtain a weak realization on the
contracted graph. Lemma~\ref{flip:order} applies.

In the contracted networks the four-valent node is free if all four
labels are in one block.
For a block occupying two or three consecutive sectors it is fixed
on the boundary, possibly at a genuine corner. When two blocks occupy
two sectors each, they read the same marked point on their common arc.
In every case the anchors are determined by the quotient and the
remaining segment lengths.

Suppose a contracted network has no strict shortening. All its remaining
edge bounds are positive. By Lemma~\ref{net:restrict} it has a nonempty
positive support. Choose one edge of that support. Its original angle
is internal to the block and occurs neither in the quotient angles nor
in the boundary markings. The remaining data determine finitely many
limiting quotient polyhedra by \sect{sec:dimension}, using the face
lattice with the quadrilateral when appropriate. For each choice,
Lemma~\ref{lem:stress} determines the omitted angle. Neither network
lemma requires trivalence of the free nodes. This gives one more
condition within $H_0$ by~\eqref{eq:forget}. Take the union of these
exceptions and those of Lemma~\ref{flip:limit} over the finitely many
partitions, incidences and supports to obtain $Z_0$.

It remains to construct the outgoing state. With the partition fixed,
the sums of the segment angles on the persisting arcs agree at the
event for the two triangulations. If the quotient has a quadrilateral,
use the signed coordinates of Lemma~\ref{lem:local} for the outgoing
diagonal at the limiting quotient. The new angle is positive on the
outgoing interval, so the local inverse is convex there. In the other
cases use the ordinary local inverse on the unchanged quotient graph.
In both cases the same lemma for the incoming triangulation identifies
the incoming branch on a terminal subinterval. Indeed, a sufficiently
late member of the chosen subsequence lies in the inverse neighborhood
and the remaining angle path stays in its domain. Local uniqueness
then gives agreement up to $u_*$.

Choose strict placements on the contracted networks. When the new
edge joins different blocks, both of its polar endpoints are determined
by corners or partial sums on the outgoing arcs and tend to the old
common point. When it is internal to a block, at least one of its
two endpoints is free. Two fixed endpoints would separate the two
occurrences of that block on the boundary, contrary to
Lemma~\ref{flip:order}. Place two free endpoints at the same point,
or a single free endpoint at the prescribed anchor. The new positive
bound is then strict. All other inequalities retain their positive
slack by continuity. Lemma~\ref{net:restrict} allows the free nodes
to be placed in the required polygons. This construction works also
when the outgoing diagonal is $ac$ again.
\end{proof}

\section{Continuation along the reference deformation}\label{sec:continuation}

The local results describe one quotient at a time. We must select
the reference deformation before we know which partitions and
quotients will occur. The open family in Corollary~\ref{cor:open}
allows a single choice of initial data to serve throughout the
construction.

\begin{theorem}[Piecewise continuation from a second realization]\label{thm:continuation}
Suppose the Main Theorem fails. Then there exist an ordinary polyhedron
$P(1)$ with triangular facets, a reference deformation $P(u)$ as in
Proposition~\ref{prop:radial}, and a finite set $T\subset(1,\infty)$
with the following properties.
\begin{enumerate}
\item The limit $P_\infty$ of $P(u)$ as $u\to\infty$ is an ideal
polyhedron with triangular facets.
\item On each connected component of $[1,\infty)\setminus T$ there
is a fixed admissible partition $\mathcal P$ and a continuous family
of continuation states $(\mathcal P,R(u))$ for the angles of $P(u)$.
Whenever all blocks are singletons, $R(u)$ and $P(u)$ are incongruent
as marked polyhedra.
\item On the final unbounded component, for each $u_0$ in that
component we have
\[
                  \inf_{u\ge u_0}\Vol R(u)>0 .
\]
\end{enumerate}
\end{theorem}

The set $T$ consists of candidate times. A candidate time may pass
without a change of partition. On each component of its complement
we have a continuous lift for a fixed partition and quotient graph.
At a candidate time we match the limiting quotient and the marked
arcs. This allows a transfer of labels and requires no continuous
choice of the free nodes of a network.

\begin{proof}
Choose the open set $\Omega\subset\RR^{3n}$ of Corollary~\ref{cor:open}.
After shrinking it to a ball, fix a common interior point and the
integer $K_0$ of Proposition~\ref{prop:radial}. Exclude the null set
of initial configurations for which four ideal endpoints of the rays
are coplanar.

\stage{Two exceptional sets}
For each possible compatible triangulation $G$, put $m=3n-6$.
In its angle space we specify semialgebraic sets
\[
 Z_G\subset Y_G,\qquad \dim Z_G\le m-2,\qquad \dim Y_G\le m-1.
\]
We choose the initial positions so that for every compatible $G$
the reference angles avoid $Z_G$ at \emph{all} finite times and
meet $Y_G$ at only finitely many times. The estimates serve different
purposes. Avoidance uses projection in the time variable. Finiteness
will follow by first excluding rational times and then using
semialgebraicity.

Include the following exceptions in $Z_G$.
\begin{enumerate}
 \item Two distinct original edges have zero angle simultaneously, or one
 angle vanishes and an additional degeneration as in
 Proposition~\ref{prop:flip} occurs.
 \item For a single ordinary quotient polyhedron, an exceptional case of
 Proposition~\ref{prop:network} occurs. These cases include two blocks
 becoming critical simultaneously, a positive support with several
 components, any flattening other than the case of a chain lying along
 a boundary arc, and failure of strict shortening for the remaining
 internal network of a subblock.
 \item An exceptional case of Proposition~\ref{prop:collapse} occurs.
 These include two or more clusters of collapsing vertices, a second
 independent set of equilibrium constraints in an actual collapse, a flat
 vertex star, and a collapse coinciding with criticality of the internal
 network of an old block.
\end{enumerate}
These exclusions concern simultaneous constraints on a \emph{single}
limiting configuration. For instance, the two coordinates recovered
in~\eqref{eq:finite-fiber} may come from successive scales in the
same cluster. We take the union over the finitely many records.
Distinct quotient realizations of the same angle data may encounter
different critical networks at the same time. The argument below
uses only the realization reached by the incoming branch.

Take $Y_G$ to contain $Z_G$, the locus of a single vanishing original
angle, the positive angle data admitting a critical block or a finite
degeneration of a quotient, and the loci $b(U)=2\pi$ for all nonempty
proper subsets $U$ of the vertex set. Each of these sets has dimension
at most $m-1$.
The dimension bounds for criticality and finite degeneration follow from
Lemma~\ref{net:dimension} and Proposition~\ref{prop:collapse}, respectively.
For actual limits it suffices to project the sets of data witnessing the
degenerations for which the dimension bounds have been proved. We need
not decide whether each angle value is attained as a limit. More precisely,
limits of marked positions and normals can be described by semialgebraic
closure. We normalize lengths using Euclidean lengths in the Klein model
and compare spherical endpoint distances using inner products. These
conditions involve neither volume integrals nor logarithmic expressions
for hyperbolic edge lengths. The discrete choices, including the
rounds of normalization and the signs in~\eqref{eq:flat-star}, range
over finite sets. Both exceptional sets can therefore be taken
semialgebraic. We may take their relative closures in the signed
angle space without increasing their dimensions.

\stage{A single choice of initial configuration}
Near each compatible configuration, write $F_G(p,u)$ for the map that
assigns to the initial marked positions $p\in\Omega$ and parameter $u$
the corresponding signed angle vector for $G$.
Proposition~\ref{prop:radial} and Lemma~\ref{lem:local} give
\[
                    \rank D_pF_G(p,u)=m
\]
at every finite parameter value, including the thresholds at which the
motion slows down and configurations with compatible flat diagonals.
Use the signed angle map in an open neighborhood of each compatible
configuration. For each smooth stratum of $Z_G$ its preimage there
has codimension at least two by the submersion theorem. Consequently
\[
 \dim\{(p,u): G\text{ is compatible at }(p,u),\
                     F_G(p,u)\in Z_G\}\le (3n+1)-2=3n-1 .
\]
This incidence set is semialgebraic in the circle coordinates. Its
projection to $\Omega$ has measure zero. Exclude the union of these
projections over the finitely many $G$.

\stage{Finiteness of the candidate times}
For $Y_G$ the same projection could exhaust $\Omega$. Fix instead
a rational $u\ge1$. The rank in the $p$ variables gives
\[
 \dim\{p\in\Omega:G\text{ is compatible at }(p,u),\
                    F_G(p,u)\in Y_G\}\le 3n-1 .
\]
Remove the countable union of these null sets for all $G$ and all
such $u$, and choose one of the remaining initial configurations $p$.
For this fixed $p$ put
\[
 T=\bigcup_G\{u\ge1:G\text{ is compatible at }(p,u),\
                                  F_G(p,u)\in Y_G\}.
\]
The integer $K_0$ in Proposition~\ref{prop:radial} makes the positions
piecewise semialgebraic in $u$. Compatibility and membership in $Y_G$
are semialgebraic conditions as well. Thus $T$ is a finite union of
intervals and points, even on the unbounded parameter range. It
contains no rational number, so it is finite and excludes $1$. Only
the reference path and the exceptional sets enter this argument.
No definability assumption on the chosen lifts is needed.

\stage{Continuation between candidate times}
Take as the initial state on the first interval the second ordinary
polyhedron of Corollary~\ref{cor:open} and the partition into singletons.
On an interval disjoint from $T$, take the maximal forward continuation
using the local inverse of the angle map for ordinary quotient polyhedra.
An ordinary lift with a prescribed initial value is unique on its interval
of existence. Indeed, the set of parameter values where two such lifts
agree is both open and closed. Openness follows from the local inverse of
the angle map and closedness from continuity of all pairwise distances
between marked vertices.

Suppose that continuation stops at a finite parameter before the
next candidate time. By Lemma~\ref{lem:inball} a normalized subsequence
has a full-dimensional limit. The reference polyhedron is ordinary
there, with positive exterior angles. Theorem~\ref{thm:noescape}
excludes ideal vertices. If two quotient labels coincide in the limit,
or if a label ceases to be a genuine vertex, Proposition~\ref{prop:collapse}
places this parameter in $T$. Otherwise positivity and
Lemma~\ref{lem:section} preserve the quotient graph. Each internal
network admits a weak realization. If any network is critical,
Proposition~\ref{prop:network} again puts the parameter in $T$.
It remains to consider an ordinary limit with strict shortenings.
The local inverse and openness of the strict conditions then supply
a continuation.

It suffices here that a subsequence enter the neighborhood of the limiting
configuration on which the inverse is defined. Choose a parameter value
from this subsequence so close to the endpoint that the angle path from
then on up to the endpoint lies in the local angle domain. The branch
given by the local inverse and the original branch agree at this value,
so they agree throughout their common interval. Thus continuation cannot
stop at a finite parameter value outside the event set.

\stage{Continuation at a candidate time}
Take a subsequence approaching from the left with a full-dimensional
limit. Table~\ref{tab:events} lists the possibilities for this incoming
branch. A zero angle takes precedence, since the comparison of
Theorem~\ref{thm:noescape} requires positive limiting angles.

\begin{table}[htbp]
\centering
\caption{The incoming state at a finite candidate time after avoidance of
$Z_G$. The last four rows concern strictly positive limiting angles.}
\label{tab:events}
\begingroup
\small
\renewcommand{\arraystretch}{1.13}
\setlength{\tabcolsep}{5pt}
\begin{tabular}{@{}L{.25\linewidth}L{.458\linewidth}L{.23\linewidth}@{}}
\toprule
\textit{Limiting data} & \textit{Conclusion} & \textit{Local result}\\
\midrule
One original angle vanishes &
Keep the partition. Use the outgoing triangulation, possibly the original one. &
Proposition~\ref{prop:flip}\\[4pt]
An ideal vertex &
Exclude this limit by comparison on the reference polar surface. &
Lemma~\ref{lem:inball} and Theorem~\ref{thm:noescape}\\[4pt]
Ordinary quotient with strict shortening &
Continue the same local inverse. &
Lemma~\ref{lem:local} and Remark~\ref{rem:openness}\\[4pt]
Ordinary quotient with a critical block &
Refine or transfer on a change of side. Otherwise retain the partition. &
Proposition~\ref{prop:network}\\[4pt]
A finite collapse of the quotient &
Identify the incoming refined branch. Merge the blocks if the path
moves to the coarse side. &
Proposition~\ref{prop:collapse} and Theorem~\ref{thm:opening}\\
\bottomrule
\end{tabular}
\endgroup
\end{table}

If one original angle vanishes, Proposition~\ref{prop:flip} gives the
outgoing state with the same partition. Otherwise
Theorem~\ref{thm:noescape} again excludes ideal points. For an ordinary
quotient the limiting network placements are weakly feasible. If the
strict conditions hold, the original branch continues. If a network
becomes critical, Proposition~\ref{prop:network} describes both sides.
In a finite collapse, Proposition~\ref{prop:collapse} and part~\textup{(2)}
of Theorem~\ref{thm:opening} place the subsequence in the domain of the
local inverse with signed scale.

\stage{From a subsequence to the incoming interval}
Write $u_*$ for the candidate time. In the positive-angle cases
with a critical network or a collapse, restrict the local description
in Proposition~\ref{prop:network} to a neighborhood of the limiting
data. In the collapse case this is the description on the merged
partition furnished by Proposition~\ref{prop:collapse}.
Every nearby value on the separating hypersurface is critical for
that partition and hence lies in $Y_G$. In particular, when the
signed scale is used, a further zero of $s$ on either punctured
interval would give another time in $T$. This follows from the
balanced subdivision at $s=0$ and strict feasibility on the
complementary subblocks.

Choose a sufficiently short interval about $u_*$ containing no other
time of $T$, with the angle path in the domain of the local model.
On each punctured half of this interval the defining function of the
hypersurface has constant sign. On the left the local realization
with that sign agrees with the incoming quotient at a sufficiently
late time of the subsequence. It agrees throughout the remaining
interval by the open and closed argument above. In particular the
whole incoming branch has the asserted limit. In the zero-angle
case this last assertion was proved in Proposition~\ref{prop:flip}.

On the right use the realization prescribed by the sign there. Equal
signs keep the same partition and opposite signs select the adjacent
one. The transversality required in Theorem~\ref{thm:opening} concerns
the ends of the polar arcs. The path of angle data may be tangent to
the critical hypersurface. During a transfer it is the quotient and
the marked arcs that agree at the event. A transferred label may
change its position discontinuously.

\stage{Separation on singleton intervals}
We prove by induction over the intervals that whenever the partition
consists of singletons the two marked realizations are incongruent.
On the first interval this follows from the initial choice and
uniqueness of ordinary lifts. Suppose the outgoing interval has
singleton blocks. If the incoming state has an ordinary limit with
all labels distinct, a meeting at the event would force agreement
backwards by local inversion. This applies also when two facets
merge, using the signed coordinates of the incoming triangulation
in Lemma~\ref{lem:local}.

It remains to consider a split. A transfer leaves a nonsingleton
block on each side, so only a split can restore the singleton
partition. Choose labels $i,j$ that separate in this split. On
the outgoing interval
\[
 \lim_{u\downarrow u_*}d_{R(u)}(i,j)=0,\qquad
 \lim_{u\downarrow u_*}d_{P(u)}(i,j)=d_{P(u_*)}(i,j)>0 .
\]
The strict inequality follows from Proposition~\ref{prop:radial}.
The same argument covers a tangency at which the incoming and
outgoing partitions both consist of singletons but two labels
coalesce at $u_*$. In each case the marked realizations are distinct
just after the event and hence throughout the outgoing interval by
uniqueness of ordinary lifts. The pair $i,j$ may be chosen afresh
at each split. This completes the induction.

After the finitely many times in $T$, the argument between candidate
times continues the last branch to every finite $u$ in the unbounded
component. Lemma~\ref{lem:inball} supplies the positive lower bound
for its volume starting at any $u_0$ in this component.
\end{proof}

\section{The ideal endpoint and the proof of the Main Theorem}\label{sec:endpoint}

Three facts about ideal polyhedra enter the proof. The strict cut
inequalities force the final partition to consist of singletons.
Marked uniqueness identifies the two ideal limits. Local injectivity
with the vertices free to move off the sphere at infinity then gives
congruence at finite times.

The cut inequalities follow from the circuit conditions in Rivin's
characterization of ideal polyhedra~\cite{Rivin}, which also gives
uniqueness. Both results were announced in~\cite[Theorems~1 and~2]{HRS}.
Local injectivity follows from the infinitesimal rigidity theorem of
Bao and Bonahon~\cite[Proposition~10]{BB}. We give the arguments in the form
needed here, including the normal derivative in~\eqref{eq:horosphere-area}.
The application to the continued branch in \sect{sec:conclusion}
requires one further step. We must show that every original label
survives as a distinct vertex of the second limit before we can
invoke either uniqueness or local injectivity.

Throughout the ideal arguments the polyhedra are full-dimensional
with distinct vertices and triangular genuine facets. A cut is
nonsingleton when both sides contain at least two labels.

\subsection{Strict inequalities for nonsingleton cuts}

\begin{lemma}\label{lem:ideal-cuts}
Every nonsingleton cut of an ideal polyhedron satisfies $b(S)>2\pi$.
\end{lemma}
\begin{proof}
First suppose that both sides of the cut induce connected subgraphs.
Color the vertices of $S$ blue and those of its complement red.
Cone from a red vertex $o_*$ to each boundary triangle that does not
contain it. The plane of each base triangle has all the remaining
vertices strictly on one side, so the cones form a subdivision into
nondegenerate ideal tetrahedra. The base triangles form a triangulated
disk containing all the other vertices.

Let $E_S$ be the set of edges with two blue endpoints and $f_S$ the
number of all-blue base triangles. The complement in the sphere of the
subgraph induced by the blue vertices consists of the interiors of the
all-blue triangles and a single region containing the red vertices.
Indeed, the interior of any triangle with a red vertex can be joined to
such a vertex without crossing the blue subgraph, and the red subgraph
connects all the red vertices. Euler's formula gives
$|S|-|E_S|+f_S=1$. Adding the star sums at the blue vertices gives
\[
                 b(S)=2\pi(|S|-|E_S|)+2\sum_{e\in E_S}\theta_e.
\]
The interior dihedral angle at each edge with two blue endpoints is the
sum of the angles at that edge in the incident ideal tetrahedra.
In an ideal tetrahedron, opposite edges have equal dihedral angles and
the three angles at each vertex sum to $\pi$. Both facts follow from the
four horospherical sections being Euclidean triangles. Thus each all-blue
base triangle contributes $\pi$ to the sum of the interior angles, each base
triangle $f$ with exactly two blue vertices contributes a positive angle
$\alpha_f$, and the remaining base triangles contribute nothing. Hence
\[
                 b(S)=2\pi+2\sum_{\substack{f\text{ a base triangle}\\|f\cap S|=2}}\alpha_f .
\]
If both sides have at least two vertices, some edge has two blue
endpoints. It belongs to at least one base triangle since at most one
of its two incident facets contains $o_*$. If the sum were empty, there
would therefore be an all-blue base triangle. Propagating across adjacent
triangles in the base disk would force every base triangle to be
all-blue, contradicting the existence of a red vertex other than $o_*$.

For a general cut, the dual edges form a subgraph of even degrees, which
decomposes into edge-disjoint simple cycles. Each cycle corresponds in
the original graph to a minimal nonempty cut whose two sides induce
connected subgraphs. If there are at least two cycles, each contributes
at least $2\pi$. A single cycle gives the case already considered.
\end{proof}

\subsection{The angle functional and tangential rigidity}

\Needspace{7\baselineskip}
Following Rivin's variational approach~\cite{RivinVol}, we consider
the volume functional on the angle assignments of the cone subdivision.
Strict concavity gives marked uniqueness, and the same Hessian detects
infinitesimal motions tangent to the sphere at infinity.

\begin{lemma}\label{lem:ideal-unique}
For a given marked triangulation of the sphere and prescribed angles at
its edges, there is at most one ideal convex realization up to isometry,
allowing reflections. At such a realization, if all vertex velocities
are tangent to the sphere at infinity and the first variations of all
angles vanish, then the motion is induced by an infinitesimal isometry.
\end{lemma}
\begin{proof}
Cone from the same marked vertex in every realization, as in the
proof of Lemma~\ref{lem:ideal-cuts}. Each tetrahedron has three
interior dihedral angles $A,B,C$, one for each pair of opposite
edges. They lie in the open simplex $A+B+C=\pi$ with positive
coordinates. On the product of these simplices let $J$ be the
linear map forming the angle sums at the edges of the subdivision.
We prescribe $2\pi$ at each interior edge and the given interior
dihedral angle at each boundary edge. Define the Lobachevsky
function and the associated functional by
\[
 \Lambda(x)=-\int_0^x\log(2\sin v)\,\dd v,\qquad
 \Phi=\sum_{\text{tetrahedra}}\bigl(\Lambda(A)+\Lambda(B)+\Lambda(C)\bigr).
\]
For a single tetrahedron, the negative of the Hessian in the coordinates
$A,B$ is
\[
 \begin{pmatrix}\cot A+\cot C&\cot C\\ \cot C&\cot B+\cot C\end{pmatrix}.
\]
The upper left entry is $\sin B/(\sin A\sin C)>0$ and the determinant is
one. Thus the Hessian of $\Phi$ is negative definite.

Choose a horosphere centered at each ideal vertex. For each edge of the
subdivision, let $l_{ij}$ be its signed truncated length between the
horospheres at its endpoints, and put $\lambda_{ij}=\exp(l_{ij}/2)$.
Take one tetrahedron and send vertex $4$ to infinity in the upper
half-space model. Let $z_i$ be the coordinates of the other three
vertices and $d_i$ the diameters of the corresponding horospheres
tangent to the boundary plane. The horosphere at infinity is a horizontal
plane at height $H$. The length formula along a vertical geodesic and
inversion centered at an endpoint give
\[
           \lambda_{i4}=\sqrt{H/d_i},
           \qquad \lambda_{jk}=\frac{|z_j-z_k|}{\sqrt{d_jd_k}} .
\]
The interior dihedral angle at edge $i4$ equals the angle of the Euclidean
triangle $z_1z_2z_3$ at $z_i$. By the law of sines, the product of the
two factors for each pair of opposite edges equals the sine of the
corresponding angle times a constant common to the three pairs in that
tetrahedron. Taking logarithms and using the fact that the three angle
variations in each tetrahedron sum to zero gives
\begin{equation}\label{eq:lob}
       D\Phi[a]=-\frac12\sum_e l_e(Ja)_e
\end{equation}
for every tangent vector $a$ to the product of simplices. Each edge has
the same truncated length in every tetrahedron containing it, since the
horospheres were chosen by vertex label.

\stage{Marked uniqueness}
By~\eqref{eq:lob}, realizations with the same angles are stationary
points on the same affine slice of the product of simplices.
If their tetrahedral angle assignments differed, the derivative
along the segment joining them would be strictly decreasing and
could not vanish at both ends. Thus the assignments agree on each
tetrahedron. With one vertex at infinity the angles determine the
similarity class of the Euclidean triangle, hence the tetrahedron
up to isometry. Fix a label-preserving isometry
on the first tetrahedron. Across each common face there is a unique
way to attach the next tetrahedron on the opposite side. Propagating
through face adjacencies gives a global label-preserving isometry.

\stage{Tangential rigidity}
For a tangential infinitesimal motion, choose a curve of vertex
configurations on the sphere realizing the given velocities. The
subdivision remains nondegenerate in a small neighborhood, and we choose
the horospheres to vary smoothly. Let $a$ be the velocity of the
tetrahedral angle assignment at the given configuration. The interior
edge sums remain constant, and the first variations of the boundary edge
sums vanish by hypothesis, so $Ja=0$. Holding $a$ fixed as a test vector
and differentiating \eqref{eq:lob} along the curve gives
$D^2\Phi[a,a]=0$. Negative definiteness implies $a=0$.
After normalizing three ideal vertices to $\infty,0,1$, the fourth
depends smoothly on the base angles of the planar triangle. Thus the
velocities on each tetrahedron are induced by an infinitesimal isometry,
and those on adjacent tetrahedra agree at the three ideal vertices of
their common face. An infinitesimal isometry vanishing at three distinct
ideal points vanishes identically. Hence all the velocities are induced
by a single infinitesimal isometry.
\end{proof}

\subsection{A local inverse allowing motion off the sphere at infinity}

Agreement of the ideal limits does not yet yield congruence at a
finite time. We need an inverse that also applies to nearby ordinary
polyhedra. Bao and Bonahon~\cite[Proposition~10]{BB} compute the
kernel of the angle differential at the ideal configuration for a
map defined on an open set of projective vertex positions. Their
definition includes ideal polyhedra~\cite[p.~459]{BB}. Here all
facets are triangles, so
there are no added diagonals. The kernel is the tangent space to
the isometry orbit, and the dimension of a transverse slice is
$3n-6$, the number of angles. The inverse function theorem therefore
gives the following lemma. We include a direct computation to
identify the coefficient of the normal variation with the area of
a normalized horospherical section.

\begin{lemma}\label{lem:fullideal}
Let the vertices of an ideal polyhedron with triangular facets vary
freely across the sphere at infinity. On a local real-analytic slice
transverse to the isometry orbit at this configuration, the marked
angle map is a local real-analytic diffeomorphism.
\end{lemma}
\begin{proof}
When the vertices move slightly outside the ball, the planes of the
triangles and the projective lines through their common edges still
intersect the open ball, since at the base configuration the relative
interior of each ideal chord lies in the open ball. Thus all outward
unit normals and all original angles are defined analytically on an
open neighborhood in the space of unconstrained vertex positions.

Near a given vertex, write its Klein coordinates as $\rho z$, with
$|z|=1$, and set $\sigma=1-\rho^2$. After positive rescaling, write the
outward normals to the incident facets as
\[
                (\rho h_i,w_i+h_i z),\qquad w_i\perp z,\quad |w_i|=1 .
\]
This is possible because at the ideal position the transverse component
of a spacelike normal is nonzero. When $\sigma=0$, the half-planes in
$z^\perp$ given by $q\cdot w_i\le h_i$ bound a convex polygon $H$ of positive
area. Indeed, on the horosphere $-\langle X,(1,z)\rangle=\delta$, project
the spatial part of $X$ orthogonally onto $z^\perp$ and divide by
$\delta$ to obtain the coordinate $q$. The incident half-spaces give
precisely these inequalities. For $\delta$ sufficiently small, no
nonincident facet cuts off any part of this section. On sending the
vertex to infinity in the upper half-space model, the section is similar
to the convex hull of the horizontal projections of the remaining ideal
vertices. It is therefore bounded and nondegenerate.

Let $\alpha_i$ be the exterior turning angle between consecutive
$w_i,w_{i+1}$. With a consistent choice of orientation in the neighborhood,
we have $\sum_i\alpha_i=2\pi$ throughout. Taking inner products of normals
gives
\[
       \cos\beta_i=\frac{\cos\alpha_i+\sigma h_ih_{i+1}}
        {\sqrt{(1+\sigma h_i^2)(1+\sigma h_{i+1}^2)}}.
\]
Since $\beta_i=\alpha_i$ at $\sigma=0$, differentiation there gives
\[
 \dd\beta_i=\dd\alpha_i-
 \frac{h_ih_{i+1}-\tfrac12(h_i^2+h_{i+1}^2)\cos\alpha_i}
      {\sin\alpha_i}\,\dd\sigma .
\]
All terms containing $\dd h_i$ or $\dd h_{i+1}$ vanish because
they carry a factor $\sigma$. The turning identity gives
$\sum_i\dd\alpha_i=0$ even when $z$ and the incident planes vary.
Thus, for arbitrary variations of the marked points,
\begin{equation}\label{eq:horosphere-area}
 \dd\left(2\pi-\sum_i\beta_i\right)=\Area(H)\,\dd\sigma .
\end{equation}
Indeed the length of the side with normal $w_i$ is
\[
 L_i=\frac{h_{i-1}-h_i\cos\alpha_{i-1}}{\sin\alpha_{i-1}}
     +\frac{h_{i+1}-h_i\cos\alpha_i}{\sin\alpha_i}.
\]
Collecting the coefficients of $\dd\sigma$ in the negative sum of
the angle differentials gives $\frac12\sum_i h_iL_i=\Area(H)$
by the planar divergence theorem. This computation allows signed
support numbers.

Since $\Area(H)>0$, equation~\eqref{eq:horosphere-area} gives
$\dd\sigma=0$ at every vertex for any vector in the kernel of the
angle differential. All velocities are therefore tangent to the
sphere at infinity.
By Lemma~\ref{lem:ideal-unique}, the kernel consists precisely of the
infinitesimal isometries. The isometry orbit of a full-dimensional
configuration of marked ideal points has dimension six. The transverse
slice therefore has dimension $3n-6$, exactly the number of angle
coordinates. The inverse function theorem gives the assertion.
\end{proof}

For the application, fix a slice $S$ through the ideal configuration
$p_\infty$. In homogeneous coordinates the isometries act by projective
transformations whose denominators stay nonzero near
$(\mathrm{Id},p_\infty)$. Transversality makes the differential of
$(g,p)\mapsto gp$ on the product of the isometry group and $S$
invertible there. Thus every sufficiently close configuration has
a representative on $S$ near $p_\infty$, obtained by an isometry
near the identity. Two such configurations with equal marked angles
are congruent by Lemma~\ref{lem:fullideal}.

\subsection{The second limit and the conclusion of the proof}\label{sec:conclusion}

\begin{proof}[Proof of the Main Theorem]
Assume the Main Theorem fails. Take the reference deformation,
the states and the finite set $T$ supplied by
Theorem~\ref{thm:continuation}. We work on the unbounded component
of $[1,\infty)\setminus T$, where the partition is fixed.

\stage{All blocks become singletons}
Write $P_\infty$ for the ideal limit of the reference deformation.
Since its genuine facets are triangular, their strict supporting
inequalities persist for all sufficiently large $u$. Thus the graph
is eventually fixed, with all its exterior angles tending to positive
limits. There are only finitely many cuts. By
Lemma~\ref{lem:ideal-cuts}, some $\epsilon>0$ satisfies
\[
        b(S)>2\pi+\epsilon
        \quad\text{for every nonsingleton cut and all large }u.
\]
If a block $A$ contained at least two labels, its complement would
contain at least three by Definition~\ref{def:valid}. Its cut would
therefore be nonsingleton. Yet $b(A)$ is the perimeter of the polar
face at a finite quotient vertex by Definition~\ref{def:state}, so
$b(A)<2\pi$. Since the partition is fixed, it consists of singletons
throughout this component. Write $Q(u)=R(u)$. At every finite time
on this interval $Q(u)$ is an ordinary marked realization with the
angles of $P(u)$, incongruent to $P(u)$ by Theorem~\ref{thm:continuation}.

\stage{No label is lost in the limit}
Choose $u_j\to\infty$ in this component. By the volume bound in
Theorem~\ref{thm:continuation} and~\eqref{eq:volume-ball}, we may
apply isometries to $Q(u_j)$ and pass to a subsequence for which
all labeled positions converge in the closed Klein ball and the
limiting hull $Q_\infty$ is full-dimensional. We first check the
preimages of its genuine vertices and then exclude labels in the
relative interiors of its facets and edges.

For each genuine vertex the cut of its preimage has limiting weight
at most $2\pi$ by Lemma~\ref{lem:section}. Its complement contains
labels of at least three other genuine vertices. The strict cut
inequality therefore forces this preimage to be a singleton.

No label can lie in the relative interior of a genuine facet. The
labels at such a position would have no outgoing edge of positive
limiting angle, whereas every edge of the fixed graph has a positive
limiting angle.

Now suppose that some labels lie in the relative interior of a
genuine edge, and group all of them together.
The only possible endpoints of positive-angle edges leaving this group
are the two endpoints of the genuine edge. Applying Lemma~\ref{lem:section}
near each endpoint shows that the cut weight of the group is at most
twice the exterior angle of the genuine edge, hence less than $2\pi$.
The complement of the group contains at least the two endpoints.
The strict cut inequality thus allows at most one label in the group.
That label would have at most two neighbors, contradicting the minimum
degree of a triangulation of the sphere. All labels therefore remain
distinct genuine vertices.

Positivity of every limiting angle now places every edge of the
fixed graph on a genuine edge of $Q_\infty$. Conversely, transverse
angle addition recovers each genuine edge and its angle. Thus
$Q_\infty$ has the marked triangulation and angles of $P_\infty$.
The angle sum at every vertex is $2\pi$, so all its vertices are
ideal.

\stage{Congruence at finite times}
By Lemma~\ref{lem:ideal-unique} a fixed isometry identifies
$Q_\infty$ with $P_\infty$ respecting all labels. After applying
it to the normalized subsequence, we have
\[
 P(u_j)\longrightarrow P_\infty,\qquad
 Q(u_j)\longrightarrow P_\infty
\]
in the space of marked vertex positions. For every sufficiently
large $j$, both configurations have representatives in the same
neighborhood on the slice of Lemma~\ref{lem:fullideal}. Their
marked angles agree, so the representatives coincide. Each $u_j$
is finite and lies in the last component of $[1,\infty)\setminus T$.
This contradicts the incongruence asserted there by
Theorem~\ref{thm:continuation}.
\end{proof}

\clearpage
\appendix

\section{The second variation for the regular octahedron}\label{app:oct}

The example below shows why the $t^2$ term in
\eqref{loc:kernel-expansion} is needed even for a simplicial
polyhedron. We compute $Q_t$ for the regular octahedron and check
that it is independent of the choice of diagonal in each polar square.

Let $P$ be the regular octahedron $\sum_{i=1}^3|X_i|\le r$ in the
Klein ball, where $0<r<1$. Its facets have equations $y_u\cdot X=1$,
with $y_u=u/r$ and $u\in\{-1,1\}^3$. Write $z(u)$ for the row
velocity in~\eqref{loc:basic-differentials}. On an edge of the polar
cube parallel to $e_i$, the equation $D_{uv}(Z)=0$ says exactly
that $z_i(u)=z_i(v)$. Thus $z_i$ is a function of the other two
signs $u_j,u_k$. Expand this function in $1,u_j,u_k,u_ju_k$.
Removing the constant part and the skew-symmetric part of the
linear term gives a unique representative of each class in
$\mathcal U$ of the form
\begin{equation}\label{eq:oct-rep}
 z_i(u)=A_{ij}u_j+A_{ik}u_k+b_i u_ju_k,\qquad
 A_{ij}=A_{ji},\qquad \{i,j,k\}=\{1,2,3\}.
\end{equation}

\begin{proposition}\label{prop:oct-form}
Set $B=b_1+b_2+b_3$ and $q=t^2r^2$. For every choice of a diagonal
in each of the six polar squares, the form in~\eqref{loc:scaled-form}
is given by
\begin{equation}\label{eq:oct-form}
 Q_t=-\frac{8r}{1-q}
 \left(4\sum_{j<k}A_{jk}^2+(2-q)B^2+q\sum_{i=1}^3 b_i^2\right).
\end{equation}
In particular $\ker Q_0$ has dimension two, and $Q_t$ is negative
definite for $0<t\le1$.
\end{proposition}

\begin{proof}
Fix $X=\varepsilon r e_i$, where $\varepsilon=\pm1$. Let $u,v$
be the endpoints of the chosen diagonal. Then $u_i=v_i=\varepsilon$,
$v_j=-u_j$ and $v_k=-u_k$. Put $\eta=u_ju_k$. From~\eqref{eq:oct-rep},
\begin{equation}\label{eq:oct-D}
 D_{uv}=(y_u-y_v)\cdot(z(u)-z(v))
 =\frac{4\eta}{r}\bigl(2A_{jk}+\varepsilon(B-b_i)\bigr).
\end{equation}
Label the other two corners $w,w'$ so that
$y_w\cdot(y_u\times y_v)=4/r^3$. In the notation of
\eqref{loc:signed-length}, put $f=(u,v,w)$, $g=(v,u,w')$ and
$\dot X_f-\dot X_g=c_{uv}(t)(y_u\times y_v)$. For any of the four
corners $\omega$, set
\[
 H_\omega=y_\omega\cdot z(\omega)-t^2X\cdot z(\omega).
\]
Taking the scalar product of the velocity difference with $y_w$ and
using $y_w+y_{w'}=y_u+y_v$ in~\eqref{loc:basic-differentials} gives
\[
 \frac4{r^3}c_{uv}(t)=H_w+H_{w'}-H_u-H_v .
\]
On the square $\omega_i=\varepsilon$ this alternating sum is
$-4\eta$ times the coefficient of $\omega_j\omega_k$ in $H_\omega$.
The two terms of $H_\omega$ contribute
$(2A_{jk}+\varepsilon B)/r$ and $-\varepsilon q b_i/r$,
respectively. Consequently
\[
 c_{uv}(t)=-r^2\eta\bigl(2A_{jk}+\varepsilon(B-qb_i)\bigr).
\]
The product with~\eqref{eq:oct-D} is independent of $\eta$. Summing
over $\varepsilon$ eliminates the mixed terms in $A_{jk}$ and $b$.
Now~\eqref{loc:scaled-form} and
\[
 \sum_i(B-b_i)(B-qb_i)=(2-q)B^2+q\sum_i b_i^2
\]
give~\eqref{eq:oct-form}. At $t=0$ the kernel is cut out by
$A_{12}=A_{13}=A_{23}=B=0$. On it the coefficient of $t^2$ is
$-8r^3\sum_i b_i^2$, as required by~\eqref{loc:kernel-expansion}.
\end{proof}

\clearpage
\section{A vertex splitting with an interior cycle}\label{app:ring}

Here the collapsing edges surround a new vertex. We compute the
coefficient $k$ in~\eqref{loc:opening-differential} first from the
support planes of the split polyhedron and then from the two terms
of~\eqref{eq:inverse-k} on the reduced tetrahedron. The second
calculation uses only the leaves of the balanced subdivision, since
the polar faces of a tetrahedron have no diagonals.

\begin{figure}[htbp]
\centering
\begin{tikzpicture}[scale=1.08,line cap=round,line join=round,font=\small]
  \coordinate (e1) at (0,3.6373);
  \coordinate (e2) at (-2.1,0);
  \coordinate (e3) at (2.1,0);
  \coordinate (z) at (0,1.21243);
  \coordinate (a1) at ($(e2)!.5!(e3)$);
  \coordinate (a2) at ($(e1)!.5!(e3)$);
  \coordinate (a3) at ($(e1)!.5!(e2)$);
  \foreach \i in {1,2,3} {
    \coordinate (n\i) at ($(z)!.57!(a\i)$);
  }
  \fill[teal!9] (n1)--(n2)--(n3)--cycle;
  \draw[ink,line width=.8pt] (e1)--(e2)--(e3)--cycle;
  \draw[teal,line width=1.1pt] (n1)--(n2)--(n3)--cycle;
  \foreach \i in {1,2,3} {
    \draw[copper,line width=1.1pt] (a\i)--(n\i);
    \fill[ink] (e\i) circle (1.45pt);
    \fill[teal] (n\i) circle (1.6pt);
    \fill[copper] (a\i) circle (1.6pt);
  }
  \node[above] at (e1) {$e_1$};
  \node[below left] at (e2) {$e_2$};
  \node[below right] at (e3) {$e_3$};
  \node[below] at (a1) {$a_1$};
  \node[above right] at (a2) {$a_2$};
  \node[above left] at (a3) {$a_3$};
  \node[right=2pt] at (n1) {$n_1$};
  \node[below right=1pt] at (n2) {$n_2$};
  \node[below left=1pt] at (n3) {$n_3$};
\end{tikzpicture}
\caption{The subdivision in central projection. The three arcs
$a_i n_i$ have weight one. The three sides of the inner triangle
have the common weight in~\eqref{eq:ring-weight}.}
\label{fig:ring}
\end{figure}
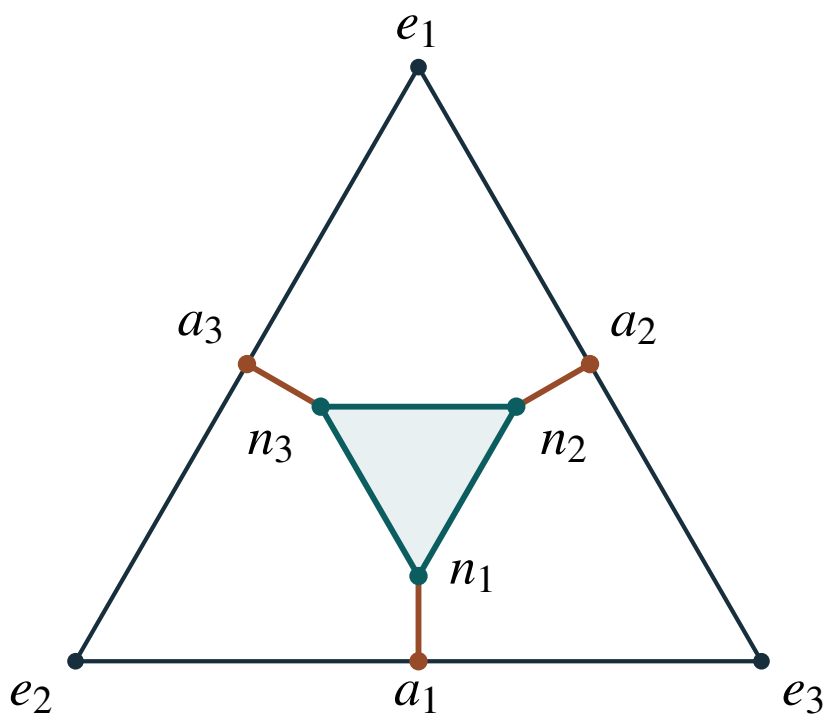

Let $x=0$ and $Y_i=-r e_i$ for $1\le i\le3$, with $0<r<1$.
The polar face $K_x$ of the tetrahedron $xY_1Y_2Y_3$ is the spherical
triangle in the positive octant. For $0<\alpha<1$, write
$\mathbf 1=(1,1,1)$ and set
\[
 a_i=\frac{\mathbf 1-e_i}{\sqrt2},\qquad
 n_i=\frac{\mathbf 1+(\alpha-1)e_i}{\sqrt{2+\alpha^2}}.
\]
Join each leaf $a_i$ to $n_i$, and join the three interior points
pairwise by shorter great-circle arcs. Central projection onto
$\sum X_i=1$ sends the $a_i$ to the side midpoints and the $n_i$
to their images under the homothety about the centroid of ratio
$2(1-\alpha)/(2+\alpha)$. Thus the arcs cut out a central triangle
and three corner cells (Figure~\ref{fig:ring}).

\begin{proposition}\label{prop:ring}
The subdivision is positively balanced. With any $a_i n_i$ as the
reference arc, its weights and splitting coefficient are
\begin{equation}\label{eq:ring-weight}
 \lambda_{a_i n_i}=1,\qquad
 \lambda_{n_i n_j}=\frac{\sqrt{\alpha^2+2\alpha+3}}{\sqrt2(\alpha+2)}
 \quad(i\ne j),\qquad k=-\frac{2r}{3}.
\end{equation}
In particular, the coefficient is independent of the size of the
interior triangle.
\end{proposition}

\begin{proof}
\stage{A family of convex realizations}
Keep the $Y_i$ fixed. For $h>0$ small replace $x$ by the four points
\[
 P_i=hc(\mathbf 1-e_i)\quad(1\le i\le3),\qquad
 P_0=hc\,\frac{1+\alpha}{2+\alpha}\mathbf 1,\qquad
 c=-\frac1{\sqrt2}.
\]
Take $h$ so small that all seven points lie in the open ball and
\[
 \xi=\frac{h}{2(r+hc)}\quad\text{satisfies}\quad
 0<\xi<\frac{\alpha}{\sqrt2}.
\]
In what follows $\{i,j,k\}=\{1,2,3\}$. The old planes
$\sum X_i=-r$ and $X_i=0$ support $Y_1Y_2Y_3$ and $P_iY_jY_k$,
respectively, with strict inequalities at all other points.
The six remaining supporting planes are
\begin{equation}\label{eq:ring-planes}
 \begin{aligned}
 P_jP_kY_i&:\quad (a_i+\xi e_i)\cdot X=-r\xi,\\
 P_0P_jP_k&:\quad n_i\cdot X=\frac{hc(1+\alpha)}{\sqrt{2+\alpha^2}} .
 \end{aligned}
\end{equation}
In the first equation the value at $Y_i$ is $-r\xi$ and the common
value at $P_j,P_k$ is $-h/2+hc\xi$. Equating the two gives the
stated formula for $\xi$. For $F_i(X)=-r\xi-(a_i+\xi e_i)\cdot X$
the remaining gaps are
\[
 \begin{aligned}
 F_i(P_i)&=h\left(\frac12-\frac{\xi}{\sqrt2}\right),&
 F_i(P_0)&=\frac{h}{2+\alpha}
                  \left(\frac{\alpha}{2}-\frac{\xi}{\sqrt2}\right),\\
 F_i(Y_j)&=F_i(Y_k)=r\left(\frac1{\sqrt2}-\xi\right).
 \end{aligned}
\]
They are all strictly positive. In the second equation direct
substitution gives equality at $P_0,P_j,P_k$. After multiplication
by $\sqrt{2+\alpha^2}$ the left side at $P_i$ is $2hc<hc(1+\alpha)$,
and at any $Y_\ell$ it is at most $-r\alpha<hc(1+\alpha)$. The
last inequality is equivalent to $\xi<\alpha/\sqrt2$. Each listed
triple is noncollinear. We have found ten triangular facets, the
upper bound $2\cdot7-4$ for a convex polyhedron on seven vertices.

The edges dual to $a_i n_i$ and $n_i n_j$ are $P_jP_k$ and $P_0P_k$,
respectively. Their Euclidean lengths are $h$ and
$h\sqrt{\alpha^2+2\alpha+3}/(\sqrt2(\alpha+2))$. Divide the oriented
edge closure of each triangle $P_0P_jP_k$ by $h$ and let $h$ tend
to zero. The resulting relations are~\eqref{loc:cycles} at the
$n_i$. Rotating in $n_i^\perp$ gives~\eqref{loc:equilibrium} with
the asserted weights. Moving the root vertex to the origin by a
smooth family of isometries equal to the identity at $h=0$ preserves
the velocity differences of the four coincident points at zero.
Thus $\dot s=1$, where dots in this proof denote derivatives at
$h=0$.

\stage{Differentiation of the angles}
The outward spacelike normals in~\eqref{eq:ring-planes}, before
normalization, are
\[
 \left(-r\xi,a_i+\xi e_i\right),\qquad
 \left(\frac{hc(1+\alpha)}{\sqrt{2+\alpha^2}},n_i\right).
\]
We have $\xi(0)=0$ and $\xi'(0)=1/(2r)$. Both Lorentz normalization
factors are $1+O(h^2)$, so their derivatives do not enter the
angle calculation. The old planes are fixed.
The spatial derivative $e_i/(2r)$ of the first normal is orthogonal
to $e_j,e_k$, and the second normal has zero spatial derivative.
It follows that $\dot\gamma=0$ and $\dot\beta_{n_i n_j}=0$.
For the other three angles we have
\[
 \left.\frac{\dd}{\dd h}\cos\beta_{a_i n_i}\right|_{h=0}
   =\frac{\alpha}{2r\sqrt{2+\alpha^2}},\qquad
 \sin\beta_{a_i n_i}(0)=\frac{\alpha}{\sqrt{2+\alpha^2}} .
\]
Hence $\dot\beta_{a_i n_i}=-1/(2r)$ and
$\sum_{d\in D}\lambda_d\dot\beta_d=-3/(2r)$.
Equation~\eqref{loc:opening-differential} gives $k=-2r/3$.

\stage{Computation on the reduced tetrahedron}
Each polar face of the tetrahedron is triangular, so
$Q_{\mathrm{int}}=0$ by~\eqref{loc:interpolated-form}.
The polar arc dual to $xY_i$ has length $\pi/2$, with its only leaf
at $\pi/4$. Thus $\mathcal G_{xY_i}=(1/2)$. At that leaf the inward
tangent to $a_i n_i$ is $e_i$, whereas the unit tangent from $x$
to $Y_i$ is $-e_i$. Equation~\eqref{loc:jump} gives $q_{xY_i}=(1)$.
Since $\tanh d(x,Y_i)=r$, the three boundary terms
in~\eqref{eq:inverse-k} give $1/k=-3/(2r)$ as well.
\end{proof}

\begingroup
\interlinepenalty=10000
\phantomsection
\addcontentsline{toc}{section}{Declaration of AI assistance}

\smallskip\noindent\textbf{Declaration of AI assistance}.
OpenAI's ChatGPT assisted in checking the single-arc example in \sect{sec:states},
the comparison with fixed anchors in Lemma~\ref{lem:stress} and the
interpolation argument of Lemma~\ref{lem:interpolation}. 
Further assistance concerned the computations in Appendices~\ref{app:oct}
and~\ref{app:ring} and assisted with the organization and English editing of
the manuscript.

\smallskip\noindent\textbf{Data availability}.
No datasets were generated or analysed in this theoretical study.

\smallskip\noindent\textbf{Conflicts of interest}.
The authors declare that they have no conflict of interest.

\par\endgroup

\clearpage
\phantomsection
\addcontentsline{toc}{section}{References}
\begingroup
\small
\raggedright

\endgroup

\bigskip
\noindent\begin{minipage}{\linewidth}
  \small\raggedright
  \paperaddress\par
  \smallskip
  \begin{tabular}{@{}l@{\quad}l@{}}
    \textit{Shengyu Li}    & \authoremail{lishengyu@hnu.edu.cn}\\
    \textit{Xingran Xiang} & \authoremail{xiangxingran325@163.com}
  \end{tabular}
\end{minipage}


\begin{thebibliography}{99}
\setlength{\itemsep}{5pt plus 1pt minus 1pt}
\setlength{\parsep}{0pt}

\bibitem{AKP}
S. Alexander, V. Kapovitch and A. Petrunin.
\emph{Alexandrov Geometry: Foundations}.
Graduate Studies in Mathematics, vol.~236.
American Mathematical Society, Providence, RI, 2024.
Theorem numbering follows \arx{1903.08539v6}.

\bibitem{Andreev}
E. M. Andreev.
On convex polyhedra in Lobachevskii spaces.
\emph{Math. USSR-Sb.} \textbf{10} (1970), 413--440.
Russian original in \emph{Mat. Sb. (N.S.)} \textbf{81(123)} (1970), 445--478.
\href{https://www.mathnet.ru/eng/sm3382}{Math-Net.Ru sm3382}.

\bibitem{BB}
X. Bao and F. Bonahon.
Hyperideal polyhedra in hyperbolic 3-space.
\emph{Bull. Soc. Math. France} \textbf{130} (2002), 457--491.
\doi{10.24033/bsmf.2426}.

\bibitem{Belletti}
G. Belletti.
The volume conjecture for polyhedra implies the Stoker conjecture.
\emph{Geom. Dedicata} \textbf{217} (2023), Paper No.~77.
\doi{10.1007/s10711-023-00813-y}. \arx{2209.13439v1}.

\bibitem{BCR}
J. Bochnak, M. Coste and M.-F. Roy.
\emph{Real Algebraic Geometry}.
Ergebnisse der Mathematik und ihrer Grenzgebiete, 3.~Folge, vol.~36.
Springer, Berlin, 1998.
\doi{10.1007/978-3-662-03718-8}.

\bibitem{BLP}
M. Boileau, B. Leeb and J. Porti.
Geometrization of 3-dimensional orbifolds.
\emph{Ann. of Math.} (2) \textbf{162} (2005), 195--290.
\doi{10.4007/annals.2005.162.195}.

\bibitem{Diaz}
R. D\'iaz.
Non-convexity of the space of dihedral angles of hyperbolic polyhedra.
\emph{C. R. Acad. Sci. Paris S\'er. I Math.} \textbf{325} (1997), 993--998.
\doi{10.1016/S0764-4442(97)89092-1}.

\bibitem{RH}
C. D. Hodgson and I. Rivin.
A characterization of compact convex polyhedra in hyperbolic 3-space.
\emph{Invent. Math.} \textbf{111} (1993), 77--111.
\doi{10.1007/BF01231281}.
Corrigendum by I. Rivin and C. D. Hodgson, \emph{ibid.} \textbf{117} (1994), 359.

\bibitem{HRS}
C. D. Hodgson, I. Rivin and W. D. Smith.
A characterization of convex hyperbolic polyhedra and of convex polyhedra inscribed in the sphere.
\emph{Bull. Amer. Math. Soc.} (N.S.) \textbf{27} (1992), 246--251.
\doi{10.1090/S0273-0979-1992-00303-8}. \arx{math/9210218}.

\bibitem{Izmestiev}
I. Izmestiev.
The Colin de Verdi\`ere number and graphs of polytopes.
\emph{Israel J. Math.} \textbf{178} (2010), 427--444.
\doi{10.1007/s11856-010-0070-5}. \arx{0704.0349v3}.

\bibitem{MM}
R. Mazzeo and G. Montcouquiol.
Infinitesimal rigidity of cone-manifolds and the Stoker problem for hyperbolic and Euclidean polyhedra.
\emph{J. Differential Geom.} \textbf{87} (2011), 525--576.
\doi{10.4310/jdg/1312998235}. \arx{0908.2981v3}.

\bibitem{Mont}
G. Montcouquiol.
Deformations of hyperbolic convex polyhedra and cone-3-manifolds.
\emph{Geom. Dedicata} \textbf{166} (2013), 163--183.
\doi{10.1007/s10711-012-9790-5}. \arx{0903.4743}.

\bibitem{MW}
G. Montcouquiol and H. Wei{\ss}.
Complex twist flows on surface group representations and the local shape of the deformation space of hyperbolic cone-$3$-manifolds.
\emph{Geom. Topol.} \textbf{17} (2013), 369--412.
\doi{10.2140/gt.2013.17.369}. \arx{1006.5582}.

\bibitem{RivinVol}
I. Rivin.
Euclidean structures on simplicial surfaces and hyperbolic volume.
\emph{Ann. of Math.} (2) \textbf{139} (1994), 553--580.
\doi{10.2307/2118572}.

\bibitem{Rivin}
I. Rivin.
A characterization of ideal polyhedra in hyperbolic 3-space.
\emph{Ann. of Math.} (2) \textbf{143} (1996), 51--70.
\doi{10.2307/2118652}.

\bibitem{RHD}
R. K. W. Roeder, J. H. Hubbard and W. D. Dunbar.
Andreev's theorem on hyperbolic polyhedra.
\emph{Ann. Inst. Fourier} \textbf{57} (2007), 825--882.
\doi{10.5802/aif.2279}.

\bibitem{Schlenker}
J.-M. Schlenker.
Dihedral angles of convex polyhedra.
\emph{Discrete Comput. Geom.} \textbf{23} (2000), 409--417.
\doi{10.1007/PL00009509}.

\bibitem{Stoker}
J. J. Stoker.
Geometrical problems concerning polyhedra in the large.
\emph{Comm. Pure Appl. Math.} \textbf{21} (1968), 119--168.
\doi{10.1002/cpa.3160210203}.

\bibitem{Winter}
M. Winter.
A short polyhedral proof of the infinitesimal Stoker conjecture.
Preprint, 2026. \arx{2609.14645v1}.
\end{thebibliography}
\end{document}